\documentclass[12pt,a4paper]{amsart}

\usepackage[T1]{fontenc}
\usepackage{lmodern}
\usepackage[utf8]{inputenc}
\usepackage[english]{babel}
\usepackage[hmargin=1.1in,vmargin=1.09in]{geometry}
\usepackage{microtype}
\DeclareMicrotypeSet*[expansion]{body}{
  encoding=T1,series=md*,size={normalsize,footnotesize,small,large},font=OT1/*/*/*/*}
\usepackage{mathrsfs}
\AtBeginDocument{%
  \addtolength{\abovedisplayskip}{0pt minus 1.25pt}%
  \addtolength{\belowdisplayskip}{0pt minus 1.25pt}%
}
\usepackage{amssymb,mathtools}
\usepackage[hidelinks]{hyperref}
\hypersetup{pdftitle={Sharp global Hessian estimates in optimal transport},
  pdfauthor={Xiaotian Wu},
  linktoc=all,pdfstartview=Fit}
\numberwithin{equation}{section}
\theoremstyle{plain}
\newtheorem{theorem}{Theorem}[section]
\newtheorem{proposition}[theorem]{Proposition}
\newtheorem{lemma}[theorem]{Lemma}
\newtheorem{corollary}[theorem]{Corollary}
\theoremstyle{definition}
\newtheorem{definition}[theorem]{Definition}
\theoremstyle{remark}

\AddToHook{env/theorem/begin}{\samepage}
\AddToHook{env/proposition/begin}{\samepage}
\AddToHook{env/lemma/begin}{\samepage}
\AddToHook{env/definition/begin}{\samepage}
\AddToHook{env/corollary/begin}{\samepage}

\newcommand{\R}{\mathbb R}
\newcommand{\cS}{\mathcal S}
\newcommand{\cD}{\mathcal D}
\newcommand{\cE}{\mathcal E}
\newcommand{\cF}{\mathcal F}
\newcommand{\cK}{\mathcal K}
\newcommand{\la}{\lambda}
\newcommand{\dd}{\,d}
\newcommand{\tu}{\widetilde u}
\newcommand{\tx}{\widetilde x}
\newcommand{\ty}{\widetilde y}
\DeclareMathOperator{\tr}{tr}
\DeclareMathOperator{\cof}{cof}
\DeclareMathOperator{\dist}{dist}
\DeclareMathOperator{\supp}{supp}
\DeclareMathOperator{\diver}{div}
\DeclareMathOperator{\intt}{int}

\title[]{Sharp global Hessian estimates \\ in optimal transport}
\author[]{Xiaotian Wu}
\address{Institute for Theoretical Sciences, Westlake University, Hangzhou, 310030, China}
\email{wuxiaotian@westlake.edu.cn}
\date{}

\begin{document}
\begin{abstract}
Let~$u$ be the Brenier potential between two bounded, smooth, uniformly convex domains in~$\R^n$, $n\ge2$. If both densities lie between~$\la$ and~$\Lambda$, where~$0<\la<\Lambda$, we prove that~$D^2u$ belongs to weak~$L^{p_*}$ up to the boundary for~$p_*=(\Lambda+\la)/(\Lambda-\la)$. We use an example of Liu and Lu to show that the exponent is sharp. To sum the interior estimates near the boundary, we track a second derivative in a fixed direction through successive affine normalizations of sections. When the limiting source contains lines in the resulting direction, we compare transport maps on neighboring slices by imposing an upper bound on the target density.
\end{abstract}
\maketitle
\vspace{-1.25\baselineskip}

\section{Introduction}\label{sec:intro}

\subsection{Main result}
Let~$\Omega,\Omega^*\subset\R^n$, $n\ge2$, be bounded uniformly convex domains with smooth boundaries. Suppose that~$f$ and~$g$ are densities on~$\Omega$ and~$\Omega^*$, respectively, and that for some~$0<\la<\Lambda<\infty$,
\begin{equation}\label{eq:density}
 \la\le f,g\le\Lambda\quad\text{a.e.},\qquad
 \int_\Omega f\dd x=\int_{\Omega^*}g\dd y\,.
\end{equation}
The optimal transport problem asks for the cheapest way to move mass from~$\Omega$ to~$\Omega^*$. For the quadratic cost, we seek a measurable map~$T\colon\Omega\to\Omega^*$ attaining the infimum
\[
 \inf_{T_\#(f\dd x)=g\dd y}\int_\Omega \frac12|x-T(x)|^2 f(x)\dd x.
\]
Normalizing~$f$ and~$g$ to be probability densities preserves the minimizers and the ratio~$\la/\Lambda$. By Brenier's theorem~\cite{B}, there is a unique optimal map~$T$ up to sets of measure zero. Moreover, $T=Du$ almost everywhere for some convex function~$u$. Hence
\begin{equation}\label{eq:second}
 (Du)_\#(f\dd x)=g\dd y\,.
\end{equation}

In one dimension, monotonicity and conservation of mass give~$\la/\Lambda\le u''\le\Lambda/\la$ almost everywhere. In higher dimensions the Monge--Amp\`ere equation controls the product of the eigenvalues of~$D^2u$. Expansion in one direction can be offset by contraction in another. In Wang's example~\cite{W} for the planar Dirichlet problem, the largest eigenvalue of the Hessian is unbounded near an interior point even though the determinant stays between fixed positive bounds.

For~\eqref{eq:second} with~$\la/\Lambda$ fixed, how fast must~$|\{\|D^2u\|>\tau\}|$ decay as~$\tau\to\infty$?

Our main result gives the sharp global estimate for the Hessian.

\begin{theorem}\label{thm:main}
Under~\eqref{eq:density} and~\eqref{eq:second}, the distributional Hessian of~$u$ satisfies
\begin{equation}\label{eq:main}
 \sup_{\tau>0}\tau^{p_*}
 \big|\{x\in\Omega:\|D^2u(x)\|>\tau\}\big|
 \le C(n,\la/\Lambda,\Omega,\Omega^*),
\end{equation}
where $p_*:=(\Lambda+\lambda)/(\Lambda-\lambda)$.
Consequently~$u\in W^{2,p}(\Omega)$ for every~$1\le p<p_*$.
\end{theorem}

\pagebreak[2]
The exponent~$p_*$ in~\eqref{eq:main} is sharp even when~$\Omega=\Omega^*$ is a ball. In Lemma~\ref{lem:sharp} we use the example of Liu and Lu~\cite{LL} to obtain densities satisfying~\eqref{eq:density} for which~$D^2u\notin L^{p_*}_{\mathrm{loc}}(\Omega)$.

In Wang's family of strictly convex solutions~\cite{W}, the Monge--Amp\`ere density lies between two positive constants depending on a parameter~$\alpha>2$. The Hessian fails to belong locally to~$L^p$ for~$p>\alpha/(\alpha-2)$, and this threshold tends to one as~$\alpha\to\infty$. For the transport problem~\eqref{eq:second} and a fixed~$p>1$, the sharp condition for a global~$W^{2,p}$ estimate in Theorem~\ref{thm:main} can be written as
\[
 p<p_*\quad\Longleftrightarrow\quad
 \frac{\Lambda-\la}{\Lambda+\la}<\frac1p
 \quad\Longleftrightarrow\quad
 \frac{\Lambda}{\la}<\frac{p+1}{p-1}\,.
\]

For positive densities continuous up to the boundary, Chen and Figalli~\cite{CF} proved global~$W^{2,p}$ regularity for every finite~$p>1$ on uniformly convex~$C^2$ domains. Chen, Liu and Wang~\cite{CLW} obtained the global estimates on bounded convex~$C^{1,1}$ domains for a positive continuous Monge--Amp\`ere density. Their constants may depend on the density. On smooth uniformly convex domains, the constant in~\eqref{eq:main} depends on the densities only through~$\la/\Lambda$.

On arbitrary bounded convex domains, Savin and Yu~\cite{SY} proved a global~$W^{2,1+\varepsilon}$ estimate under two-sided density bounds. For the full range~$1<p<\infty$, see~\cite{SY2} for Lebesgue measure in the plane. In every dimension, Collins and Tong~\cite{CT} obtained this range for positive Dini continuous densities and Chen, Li and Wang~\cite{CLiW} for positive continuous densities.

For a given density~$f_0$ on~$\Omega$, the interior estimates concern strictly convex Alexandrov solutions of~$\det D^2u=f_0(x)$ without a prescribed target domain. Caffarelli~\cite{C90} obtained interior~$W^{2,p}$ estimates for every finite~$p>1$ when~$f_0$ is positive and continuous. Under two-sided bounds on~$f_0$ alone, De Philippis and Figalli~\cite{DF} proved interior~$W^{2,1}$ regularity. De Philippis, Figalli and Savin~\cite{DFS} and, independently, Schmidt~\cite{Sch} improved this to~$W^{2,1+\varepsilon}$ for some~$\varepsilon>0$.

In dimension two, under the bounds~$\la/\Lambda\le f_0\le\Lambda/\la$, De Philippis and Figalli~\cite{DF14} asked for a local weak estimate at the exponent~$(\Lambda^2+\la^2)/(\Lambda^2-\la^2)$. Lu, Yan, Yu and Zhou~\cite{LYYZ} identified the larger sharp exponent~$p_*$ and proved the weak estimate at this endpoint. Their example uses two probability densities on a square with common lower and upper bounds in the ratio~$\la/\Lambda$. Liu and Lu~\cite{LL} proved the local weak~$L^{p_*}$ estimate in every dimension for strictly convex Alexandrov solutions.

In the transport problem~\eqref{eq:second} we prescribe~$f$ on~$\Omega$ and~$g$ on~$\Omega^*$. The Monge--Amp\`ere density depends on the unknown map~$Du$. Under~\eqref{eq:density}, the convexity of~$\Omega^*$ implies that~$u$ is strictly convex and that its Alexandrov measure is~$f_0\dd x$~\cite{DF14}, where
\[
 f_0(x)=\frac{f(x)}{g(Du(x))}\,,\qquad
 \frac{\la}{\Lambda}\le f_0(x)\le\frac{\Lambda}{\la}
 \quad\text{a.e. in }\Omega\,.
\]
The interior estimates therefore give a weak~$L^{p_*}$ bound on each compact subset~$K\subset\Omega$ with a constant that may depend on~$K$. To obtain~\eqref{eq:main} we must control the contribution from sections near~$\partial\Omega$.

By Lemma~\ref{lem:reduction}, we obtain the same class of potentials if we take the target density to be one and allow any source density~$f_0$ satisfying the above bounds and~$\int_\Omega f_0\dd x=|\Omega^*|$.

\subsection{Strategy of the proof}
To sum the interior estimates near the boundary, Chen, Liu and Wang~\cite{CLW} control the shape of each section for positive continuous Monge--Amp\`ere densities. For the corresponding estimate on centered sections in arbitrary bounded convex domains, see~\cite{CLiW}.

Fix~$p>1$ and~$0<\varepsilon<1/(4p+2)$. For small~$h>0$, maximal interior sections of heights in~$(h/2,h]$ lie in a boundary layer of width~$Ch^{1/2-\varepsilon}$. On each section of half the height, rescaling Caffarelli's interior estimate~\cite{C90} bounds the average of~$\|D^2u\|^p$ by~$Ch^{-2\varepsilon p}$. Savin's covering argument~\cite{S} thus bounds the contribution at scale~$h$ by
\[
 Ch^{1/2-\varepsilon}h^{-2\varepsilon p}=Ch^{1/2-(2p+1)\varepsilon}\,,
\]
whose sum over dyadic heights is finite.

Under~\eqref{eq:density} we still have the boundary section volume estimate~\cite{CLW} used in Lemma~\ref{lem:geom}. The oscillation of the densities need not tend to zero with~$h$. We estimate the sum at each height directly, following a fixed direction through successive normalizations.

\medskip
\noindent\textbf{Step 1.} \emph{From the interior estimate to boundary sums.}
We first assume smooth data. Fix a unit vector~$e$ and a point~$x\in\partial\Omega$. Use the John ellipsoid of the section of height~$h$ at~$x$ to choose the coordinates~$x+A\tx$ as in~\eqref{eq:A} and~\eqref{eq:norm}, with~$|\det A|=h^{n/2}$. Subtract the supporting plane at~$x$ and divide by~$h$ to obtain~$\tu$. Set
\[
 m_e(x,h)=h|A^{-1}e|^2,\qquad e'=\frac{A^{-1}e}{|A^{-1}e|}\,.
\]
Let~$U$ be a bounded set lying a fixed distance inside the normalized domain. Since~$u_{ee}(x+A\tx)=m_e(x,h)\tu_{e'e'}(\tx)$, the interior estimate of Liu and Lu~\cite{LL} in the uniform form~\eqref{eq:LL} gives
\[
 \sup_{\tau>0}\tau^{p_*}
 \big|\{u_{ee}>\tau\}\cap(x+AU)\big|
 \le C h^{n/2}m_e(x,h)^{p_*}\,.
\]
Estimating the Hessian norm at each step would introduce the largest factor~$h\|A^{-1}\|^2$, possibly in a different direction each time. By following~$e$ to~$e'$ we get the exact product rule~\eqref{eq:product}. It suffices to do this for an orthonormal basis since~$\|D^2u\|\le\Delta u$.

At heights~$h=\beta^k$, with~$0<\beta<1$ fixed and~$k\ge1$, we cover successive layers near the boundary by sets of the form~$x+AU$. For~$q\ge1$ we seek a bound
\[
 \sum_x h^{n/2}m_e(x,h)^q\le Ch^\epsilon
 \qquad\text{for some }\epsilon>0
\]
uniformly over the normalized transport problems, the unit vectors~$e$ and the sets of boundary centers specified in Section~\ref{subsec:weights}. At~$q=p_*$, summing in~$k$ gives~\eqref{eq:main} by Lemma~\ref{lem:whitney}.

\medskip
\noindent\textbf{Step 2.} \emph{The first exponent at which decay fails.}
At~$q=1$, H\"older continuity of~$Du$ gives decay by~\eqref{eq:one}. Since~$m_e\le Ch^{-1}$, raising~$q$ by~$\delta>0$ costs at most a factor~$Ch^{-\delta}$. Thus decay persists for~$0<\delta<\epsilon$. If decay fails at~$p_*$, Lemma~\ref{lem:critical} gives the first exponent~$1<p\le p_*$ at which it fails. For every~$1<q<p$, the same covering gives~$L^q$ bounds up to the boundary for the Hessians of the potential and its Legendre transform on bounded regions, as in~\eqref{eq:q}.

The key point is that for each normalized transport problem and each~$e$ we need only find one height~$h=\beta^k$ at which
\[
 \sup_E\sum_{x\in E}h^{n/2}m_e(x,h)^p<\tfrac12\,,
\]
where~$E$ ranges over the sets of centers in~\eqref{eq:centers}. To see why, normalize a boundary section and apply the inequality to the new problem and direction. By~\eqref{eq:product}, the smaller sections contribute at most half as much as the original one. The strict inequality persists under small changes of the problem and of~$e$. Compactness thus gives a uniform upper bound on the number of scales needed to halve the sum. Iteration gives decay by Lemma~\ref{lem:tree}.

\medskip
\noindent\textbf{Step 3.} \emph{Estimating the boundary sums by truncation.}
Write~$x=(t,z)$ with first axis~$e$. Use~$s=u_t$ in place of~$t$ and write~$t=t(s,z)$ for the inverse. By Lemma~\ref{lem:mixed}, the source and target volume densities in~$(s,z)$ are
\[
 a_0=\frac1{u_{tt}},\qquad c=\frac{\det D^2u}{u_{tt}},\qquad
 \frac{\la}{\Lambda}a_0\le c\le\frac{\Lambda}{\la}a_0\,.
\]
Large values of~$u_{ee}$ correspond to small values of~$a_0$. In the plane Lu, Yan, Yu and Zhou~\cite{LYYZ} derive a truncation inequality on a periodic cell. In higher dimensions Liu and Lu~\cite{LL} solve a transverse obstacle problem on a fixed ball. They iterate the resulting local truncation inequality for the potential and its Legendre transform.

To control the boundary sums, we retain a nonnegative term in the truncation inequality at each threshold~$\sigma>0$. In the two cases of Step~4, this term is the integral in~\eqref{eq:scalarE} or the upper limit of~\eqref{eq:gapenergy} as the distance between slices tends to zero. Step~2 with~$q$ close to~$p$ controls the cutoff errors. Since~$p+1\le p_*+1=2\Lambda/(\Lambda-\la)$, Lemma~\ref{lem:ode} bounds the integral of the energy against~$\sigma^{-p-2}\dd\sigma$ near zero.

On a section with~$m=m_e(x,h)$, Lemma~\ref{lem:mixedscale} gives the normalized threshold~$\tilde\sigma=m\sigma$. In both cases of Step~4, the local energy acquires the factor~$h^{n/2}/m$ on returning to the original coordinates. Thus
\[
 \frac{h^{n/2}}{m}\,\sigma^{-p-2}\dd\sigma
 =h^{n/2}m^p\,\tilde\sigma^{-p-2}\dd\tilde\sigma\,.
\]
Thus a positive lower bound for the normalized energy on a fixed interval gives an upper bound for~$h^{n/2}m^p$ in terms of the original energy. The regions of integration have bounded overlap even at different heights. We can therefore sum this estimate over all sections for which the lower bound holds.

\medskip
\noindent\textbf{Step 4.} \emph{Two boundary truncations.}
By~\eqref{eq:model}, every limit of the normalized source domains as~$h\to0$ has the form~$\{x\in\R^n:a\cdot x>\tfrac12x^t Bx\}$ with~$|a|=1$ and~$B\ge0$. As we show in Step~5, it suffices to treat~$e\in\ker B$. Reversing~$e$ if necessary, assume~$a\cdot e\ge0$.

If~$a\cdot e>0$, the boundary is a graph~$t=\phi(z)$. For the transverse directions selected in Section~\ref{sec:scalar}, the normal inequality~\eqref{eq:normal} gives an affine bound~$u_t(\phi(z),z)\le b_0(z)$. Hence
\[
 \min\{0,t-\phi(z)-\sigma(s-b_0(z))\}
\]
vanishes on the boundary. The energy in~\eqref{eq:scalarE} measures the variation of~$t-\phi(z)$ in~$z$ at fixed~$s$ and the curvature of the graph.

If~$a\cdot e=0$, the source is a cylinder parallel to~$e$, but the target slices may vary with~$s$. In Section~\ref{sec:cyl} we minimize the Fenchel gap~\eqref{eq:gap} on each slice with a common source density and target density at most one. Midpoint interpolation preserves this bound. By convexity of the target, the average of two minimizing maps on neighboring slices is admissible on the middle slice. Comparing the three minima gives two nonnegative gaps without differentiating the moving boundary. When~$\partial_s c\ne0$, these gaps give the lower bound in Step~3 by Lemma~\ref{lem:detect}. When~$\partial_s c=0$, Lemma~\ref{lem:constantdensity} bounds~$u_{ee}$ on bounded regions, and~\eqref{eq:one} gives the inequality in Step~2.

\medskip
\noindent\textbf{Step 5.} \emph{From the limiting directions to decay at~$p$.}
A basis of~$\ker B$ can be chosen with at most one vector transverse to~$\partial X$ at the origin. Proposition~\ref{prop:ker} combines the two estimates in Step~4 to bound the sum over all heights for each basis vector. By linearity of~$A^{-1}$ this suffices for every unit vector in~$\ker B$.

Fix a normalized problem and a direction~$e$. At centers with~$m_e<1$ we have~$m_e^p\le m_e$, so~\eqref{eq:one} bounds the sum over all heights. At the other centers, the second derivative of the normalized defining function in direction~$e'$ is bounded in absolute value by
\[
 C|Ae'|^2\|A^{-1}\|=C\frac{h\|A^{-1}\|}{m_e}\le C h^\theta
\]
with~$\theta>0$ from~\eqref{eq:shrink}. Thus every limit of~$e'$ as~$h\to0$ with~$m_e\ge1$ lies in the kernel of the limiting source matrix. For each such limit the series converges, so at least one of its terms is less than~$1/2$. By compactness the inequality in Step~2 holds after normalization at all sufficiently small sections with~$m_e\ge1$, with a uniform bound on~$k$. Lemma~\ref{lem:tree} and the estimate for~$m_e<1$ now give decay at~$p$, a contradiction. Hence~\eqref{eq:main} follows by Step~1 and approximation.

\subsection{Organization of the paper}
In Section~\ref{sec:pre} we reduce the problem to Lebesgue measure on the target and establish compactness and uniform interior estimates for the normalized problems. In Section~\ref{sec:pack} we reduce~\eqref{eq:main} to decay of the boundary sums and introduce the critical exponent. Section~\ref{sec:scalar} uses the boundary graph to estimate derivatives in transverse directions. Section~\ref{sec:cyl} treats cylindrical sources by comparing transport maps on neighboring slices. In Section~\ref{sec:end} we combine these estimates to prove Theorem~\ref{thm:main}.

\section{Preliminaries}\label{sec:pre}

\subsection{Reduction to Lebesgue measure on the target}
Lu, Yan, Yu and Zhou~\cite{LYYZ} use a change of densities to realize their planar example as a transport on a square. The next lemma gives such a change on the given domains without using the inverse map.

\begin{lemma}\label{lem:reduction}
Let~$u$ be convex on~$\Omega$ and let~$T\colon\Omega\to\Omega^*$ be a Borel representative of~$Du$.
\begin{enumerate}
 \item If~$T_\#(f\dd x)=g\dd y$ with~$f,g$ satisfying~\eqref{eq:density}, then~$f_0=f/(g\circ T)$ satisfies
 \[
  T_\#(f_0\dd x)=\dd y\quad\text{on }\Omega^*,\qquad
  \frac{\la}{\Lambda}\le f_0\le\frac{\Lambda}{\la}\quad\text{a.e. in }\Omega\,.
 \]
 \item Conversely, if~$T$ transports a density~$f_0$ in this range to Lebesgue measure on~$\Omega^*$, then~$T_\#(f\dd x)=g\dd y$ for some~$f,g$ satisfying~\eqref{eq:density}.
\end{enumerate}
\end{lemma}

\begin{proof}
(1) Choose Borel representatives of~$f,g$ with values in~$[\la,\Lambda]$. For each Borel set~$E\subset\Omega^*$, we have~$\la|T^{-1}(E)|\le\int_E g\dd y\le\Lambda|E|$. Thus~$f_0$ is well defined a.e. and satisfies the stated bounds. Testing~\eqref{eq:second} with~$\mathbf 1_E/g$ gives
\[
 \int_{T^{-1}(E)} f_0\dd x
 =\int_\Omega \frac{\mathbf 1_E(T(x))}{g(T(x))}f(x)\dd x
 =\int_E\dd y=|E|\,.
\]

(2) Set~$f=\Lambda\min\{f_0,1\}$. Then~$\la\le f\le\Lambda$ and~$\la f_0\le f\le\Lambda f_0$. Hence
\[
 \la\dd y=T_\#(\la f_0\dd x)\le T_\#(f\dd x)\le T_\#(\Lambda f_0\dd x)=\Lambda\dd y\,.
\]
Thus~$T_\#(f\dd x)=g\dd y$ with~$\la\le g\le\Lambda$ a.e. and~$\int_{\Omega^*}g\dd y=\int_\Omega f\dd x$.
\end{proof}

\begin{lemma}\label{lem:sharp}
The exponent~$p_*$ in~\eqref{eq:main} cannot be increased. For every~$0<\la<\Lambda$ there exist a ball~$B\subset\R^n$ and densities~$f,g$ satisfying~\eqref{eq:density} on~$\Omega=\Omega^*=B$ such that the corresponding Brenier potential~$u$ satisfies~$D^2u\notin L^{p_*}_{\mathrm{loc}}(B)$.
\end{lemma}

\begin{proof}
Take the strictly convex function~$u\in C^1(\R^n)$ constructed by Liu and Lu~\cite{LL} with parameter~$\la/\Lambda$. Its Alexandrov density~$f_0$ lies in~$[\la/\Lambda,\Lambda/\la]$, and~$u(x)=|x|^2/2$ outside~$[0,1]^n$. Their estimate on this cube gives~$D^2u\notin L^{p_*}$ and rules out weak~$L^q$ for every~$q>p_*$.

Fix an open ball~$B$ containing the cube. For every~$y\in\R^n$, strict convexity and coercivity give a unique minimizer of~$u(x)-x\cdot y$. Thus~$T=Du$ is a bijection fixing the exterior of the cube, so~$T(B)=B$. By the definition of the Alexandrov measure, for every Borel set~$E\subset B$,
\[
 \int_{T^{-1}(E)}f_0\dd x=|T(T^{-1}(E))|=|E|\,.
\]
Part~(2) of Lemma~\ref{lem:reduction} gives the required densities on~$B$.
\end{proof}

We approximate~$u$ by smooth transport potentials. To retain the exponent~$p_*$ in~\eqref{eq:main}, we correct the mass after mollification without enlarging the interval~$[\la/\Lambda,\Lambda/\la]$.

\begin{lemma}\label{lem:smooth}
For~$u,f_0$ as in part~(1) of Lemma~\ref{lem:reduction}, there are~$f_j\in C^\infty(\overline\Omega)$ such that
\[
 \frac{\la}{\Lambda}\le f_j\le\frac{\Lambda}{\la},\qquad
 \int_\Omega f_j\dd x=|\Omega^*|,\qquad
 f_j\to f_0\quad\text{in }L^1(\Omega)\,.
\]
Fix~$x_0\in\Omega$. Let~$u_j$ be the Brenier potential transporting~$f_j\dd x$ to Lebesgue measure on~$\Omega^*$, normalized by~$u_j(x_0)=u(x_0)$. Then~$u_j\to u$ uniformly on~$\Omega$. Moreover, $u_j\in C^\infty(\overline\Omega)$ and~$T_j=Du_j$ is a diffeomorphism of~$\overline\Omega$ onto~$\overline{\Omega^*}$ with
\[
 \det DT_j(x)=f_j(x),\qquad
 \det DT_j^{-1}(T_j(x))=\frac{1}{f_j(x)}\in[\la/\Lambda,\Lambda/\la]
 \qquad(x\in\overline\Omega)\,.
\]
\end{lemma}

\begin{proof}
Let~$\bar f=|\Omega^*|/|\Omega|$ be the mean of~$f_0$. If~$\bar f$ is an endpoint of~$[\la/\Lambda,\Lambda/\la]$, then~$f_0=\bar f$ a.e. and we take~$f_j=\bar f$. Otherwise extend~$f_0$ by~$\bar f$ outside~$\Omega$. Let~$g_j$ be its mollifications at scale~$1/j$ and~$\bar g_j$ their means on~$\Omega$. Set
\[
 b_j=\begin{cases}
 \Lambda/\la&\text{if }\bar g_j\le\bar f,\\
 \la/\Lambda&\text{if }\bar g_j>\bar f,
 \end{cases}
 \qquad
 \theta_j=\frac{\bar f-\bar g_j}{b_j-\bar g_j},\qquad
 f_j=(1-\theta_j)g_j+\theta_j b_j\,.
\]
Since~$\bar f$ lies between~$\bar g_j$ and~$b_j$, we have~$0\le\theta_j\le1$. Hence~$f_j$ has the required bounds and mean~$\bar f$. Since~$g_j\to f_0$ in~$L^1(\Omega)$ and~$\bar f$ lies strictly between the endpoints, $\theta_j\to0$ and~$f_j\to f_0$ in~$L^1(\Omega)$.

By Urbas~\cite{U}, there is a convex~$u_j\in C^\infty(\overline\Omega)$ with~$\det D^2u_j=f_j$ and~$Du_j(\Omega)=\Omega^*$. Since~$D^2u_j$ is positive definite up to the boundary, $T_j=Du_j$ is injective and locally invertible on~$\overline\Omega$, hence a diffeomorphism onto~$\overline{\Omega^*}$. The change of variables formula gives~$(T_j)_\#(f_j\dd x)=\dd y$, and~$DT_j^{-1}(T_j(x))=(D^2u_j(x))^{-1}$.

Divide both measures by~$|\Omega^*|$ to obtain probabilities on the compact closures. By equality in Fenchel's inequality on the transport graph, $|x|^2/2-u_j(x)$ is a Kantorovich potential for the quadratic cost. Since~$f_j\to f_0$ in~$L^1$, stability of normalized Kantorovich potentials~\cite{Sa} reduces uniform convergence to uniqueness at the limit. By uniqueness of the Brenier map~\cite{V03} and~$f_0\ge\la/\Lambda$, every limiting potential has gradient~$x-Du(x)$ a.e. in~$\Omega$. Its value at~$x_0$ fixes the constant. Thus~$u_j\to u$ uniformly.
\end{proof}

We first prove~\eqref{eq:main} for these smooth transports, writing~$u,T,f_0$ in place of~$u_j,T_j,f_j$. Uniform constants for~$T$ and~$T^{-1}$ depend only on~$n,\la/\Lambda,\Omega$ and~$\Omega^*$.

\subsection{Geometry of sections}
Let~$v$ be the Legendre transform of~$u$. Then~$Dv=T^{-1}$ on~$\overline{\Omega^*}$ and~$u(x)+v(T(x))=x\cdot T(x)$ for~$x\in\overline\Omega$. For~$x,z\in\overline\Omega$ set
\begin{equation*}
 w_x(z)=u(z)-u(x)-T(x)\cdot(z-x),\qquad
 \varrho(x,z)=w_x(z)+w_z(x)\,.
\end{equation*}
Thus~$\varrho(x,z)=(T(z)-T(x))\cdot(z-x)$. For~$y=T(x)$ and~$h>0$ define the section of height~$h$ at~$x$ and the corresponding ball by
\[
 S_h[u](x)=S_h[u](x,y)=\{z\in\Omega:w_x(z)<h\},\qquad
 B_{\varrho}(x,h)=\{z\in\overline\Omega:\varrho(x,z)<h\}\,.
\]
On~$\Omega^*$ we define the dual section~$S_h[v](y)=S_h[v](y,x)$ and the dual ball using~$v,T^{-1}$ in place of~$u,T$. Duality interchanges the two summands of~$\varrho$, so~$T$ maps each ball onto the dual ball of the same height. Up to the choice of strict inequality, $B_{\varrho}(x,h)\cap\Omega$ is the extrinsic ball of radius~$\sqrt h$ in Collins and Tong~\cite{CT}. For~$\det D^2u=1$ such balls occur in Yuan~\cite{Y}.

\begin{lemma}\label{lem:geom}
For both~$u$ on~$\overline\Omega$ and~$v$ on~$\overline{\Omega^*}$ there are uniform constants~$C,K_0\ge1$ and~$h_0>0$ such that
\begin{align}
 &w_x(z)\le C w_z(x),\qquad
 \varrho(x,z)\le K_0\big(\varrho(x,\xi)+\varrho(\xi,z)\big),\label{eq:quasi}\\
 &C^{-1}h^{n/2}\le |B_{\varrho}(x,h)|\le |S_h[u](x)|\le C h^{n/2}
 \qquad(0<h\le h_0)\,.\label{eq:vol}
\end{align}
For~$g_{x,z}(t)=w_x(x+t(z-x))$, $z\ne x$, there are constants~$1<l\le L_0<\infty$ such that
\begin{equation}\label{eq:ray}
 l\le t g_{x,z}'(t)/g_{x,z}(t)\le L_0\qquad (0<t\le1)\,.
\end{equation}
\end{lemma}

\begin{proof}
The measures are doubling by Jhaveri and Savin~\cite{JS} with distance exponent zero. Their dual section inclusion reads~$T(S_h[u](x))\subset S_{Ch}[v](T(x))$. By duality, $v(T(z))-v(T(x))-x\cdot(T(z)-T(x))=w_z(x)$. Letting~$h\downarrow w_x(z)$ and interchanging~$x,z$ gives the first inequality of~\eqref{eq:quasi}, up to the boundary by continuity.

Since~$tg_{x,z}'(t)=\varrho(x,x+t(z-x))$, the ratio in~\eqref{eq:ray} lies between~$1+C^{-1}$ and~$1+C$. For the quasi-triangle inequality take the midpoint~$m$ of~$x$ and~$z$. Then
\begin{equation*}
 w_m(x)+w_m(z)=w_\xi(x)+w_\xi(z)-2w_\xi(m)\,.
\end{equation*}
By~\eqref{eq:ray} we have~$w_x(z)\le 2^{L_0}w_x(m)\le C w_m(x)$.
Interchanging~$x$ and~$z$ and adding gives the second inequality of~\eqref{eq:quasi}, since~$w_\xi(m)\ge0$.

At boundary centers we use the volume estimate of Chen, Liu and Wang~\cite{CLW} for~$S_h[u](x)$. It requires only the two-sided density bounds on our domains and applies in either order. Since~$w_x(z)\le\varrho(x,z)\le(1+C)w_x(z)$, the same estimate holds for boundary balls.

\pagebreak[2]
Fix~$0<c<1/(2K_0)$. If~$\varrho(x,\xi)\le ch$ for some~$\xi\in\partial\Omega$, then
\[
 B_{\varrho}(\xi,ch)\cap\Omega\subset S_h[u](x)\subset B_{\varrho}(\xi,K_0(1+C+c)h)
\]
by~\eqref{eq:quasi}. Decrease~$h_0$ so that the boundary estimate applies to both balls.

In the other case choose~$0<c'<c/(1+C)$. Then
\[
 w_x(\xi)\ge \varrho(x,\xi)/(1+C)>c'h\qquad(\xi\in\partial\Omega)\,.
\]
Thus~$\overline{S_{c'h}[u](x)}\subset\Omega$. By the interior section volume estimate in~\cite{F} and convexity, for some uniform~$C_1$,
\[
 C_1^{-1}h^{n/2}\le |S_{c'h}[u](x)|\le |S_h[u](x)|\le (c')^{-n}|S_{c'h}[u](x)|\le C_1 h^{n/2}\,.
\]
In either case~\eqref{eq:vol} follows from
\[
 S_{h/(1+C)}[u](x)\subset B_{\varrho}(x,h)\cap\Omega\subset S_h[u](x)\,.
\]

We record one further consequence of~\eqref{eq:quasi}. For~$z,\xi\in S_h[u](x)$,
\begin{equation}\label{eq:cross}
 |(z-x)\cdot(T(\xi)-T(x))|
 =|w_x(z)+w_\xi(x)-w_\xi(z)|\le Ch\,.\qedhere
\end{equation}
\end{proof}

\subsection{Normalized sections}

Write~$B_r(a)$ for the Euclidean ball of radius~$r$ centered at~$a$ and~$B_r=B_r(0)$. Let~$z_0+A_0B_1$ be the John ellipsoid of~$S_h[u](x)$, the unique ellipsoid of maximal volume contained in the section. By John's lemma~\cite{F},
\[
 z_0+A_0B_1\subset S_h[u](x)\subset z_0+nA_0B_1\,.
\]
We keep the point of contact~$x$ as the origin and rescale~$A_0$ to preserve the Hessian determinant. Set
\begin{equation}\label{eq:A}
 A=A(x,h)=\frac{\sqrt h}{|\det A_0|^{1/n}}A_0,\qquad
 |\det A|=V_h:=h^{n/2}\,.
\end{equation}
This determines~$A$ up to right multiplication by an orthogonal matrix. Write~$A^t$ for its transpose. For~$y=T(x)$ set
\begin{equation}\label{eq:norm}
 z=x+A\tx,\qquad p=y+J\ty,\qquad
 J=hA^{-t},\qquad \tu(\tx)=h^{-1}w_x(z)\,.
\end{equation}
The normalized source and target are~$X=A^{-1}(\Omega-x)$ and~$Y=J^{-1}(\Omega^*-y)$, respectively. Normalize~$v$ at~$y$ by the same formula with~$J$ in place of~$A$. Since~$A^tJ=hI$, we have~$D\tu(\tx)=\ty$ when~$T(z)=p$. In particular,
\[
 D^2\tu(\tx)=h^{-1}A^tD^2u(z)A,\qquad |\det A|=|\det J|=V_h\,.
\]
The Hessian determinants are unchanged at corresponding points, while~$w_x(z)$ and~$\varrho(x,z)$ are divided by~$h$.

For~$s>0$ and~$\tilde w\in\overline X$, let~$\widetilde A$ be the matrix in~\eqref{eq:A} for~$S_s[\tu](\tilde w)$. With~$w=x+A\tilde w$ we have~$S_{hs}[u](w)=x+A S_s[\tu](\tilde w)$. The affine map carries one John ellipsoid onto the other since it multiplies all volumes by~$|\det A|$. As~$|\det(A\widetilde A)|=(hs)^{n/2}$, we may take~$A(w,hs)=A\widetilde A$.

\pagebreak[3]
For the smooth transports in Lemma~\ref{lem:smooth} and their duals, we apply~\eqref{eq:A}--\eqref{eq:norm} to every source section of height~$h=r\in(0,h_0]$ centered on the boundary. Write~$X,Y$ for the normalized domains and~$u,v$ for the conjugate potentials, with~$T=Du$ and~$T(0)=0$. We scale the defining functions so that their gradients have unit length at~$0$.

\begin{definition}\label{def:family}
Let~$\cF$ be the closure of the family of normalized transport problems~$\mathcal P=(X,Y,u,v,r)$ described above. The limits as the height tends to zero form the subfamily
\[
 \cF_0=\{(X,Y,u,v,r)\in\cF:r=0\}\,.
\]
In taking the closure, we write
\begin{equation*}
 (X_j,Y_j,u_j,v_j,r_j)\longrightarrow(X,Y,u,v,r)
\end{equation*}
if and only if the following conditions hold.
\begin{enumerate}
 \item $r_j\to r\in[0,h_0]$.
 \item $\overline X_j\to\overline X$ and~$\overline Y_j\to\overline Y$ locally in Hausdorff distance.
 \item For any~$x_j\in\overline X_j$ and~$y_j\in\overline Y_j$ with~$x_j\to x$ and~$y_j\to y$,
 \begin{equation*}
  (u_j,Du_j)(x_j)\to(u,Du)(x),\qquad (v_j,Dv_j)(y_j)\to(v,Dv)(y)\,.
 \end{equation*}
 \item The normalized defining functions converge in~$C^2_{\mathrm{loc}}$ near the boundaries.
\end{enumerate}
\end{definition}

\begin{lemma}\label{lem:compact}
The family~$\cF$ is compact and is preserved by normalization at any boundary point at any height~$0<h\le1$. Equations~\eqref{eq:quasi}--\eqref{eq:ray} hold in~$\cF$ for heights up to~$1$, and for all heights if~$r=0$. The gradients are inverse homeomorphisms of the closures and are uniformly~$C^\alpha$ on bounded sets for some~$0<\alpha<1$. The Alexandrov measures have densities in~$[\la/\Lambda,\Lambda/\la]$. For centers in bounded sets and~$0<h\le1$,
\begin{equation}\label{eq:shrink}
 \|A(x,h)\|+\|hA(x,h)^{-t}\|\le C h^\theta
\end{equation}
for some uniform~$\theta>0$. The same holds in the original coordinates at heights up to~$h_0$. On each member of~$\cF$, sets bounded in~$\varrho$ about the origin are bounded in both Euclidean coordinate systems and conversely, uniformly for fixed bounds.

If~$r=0$, the domains are of the form
\begin{equation}\label{eq:model}
 \begin{gathered}
  X=\{a\cdot x>\tfrac12 x^t Bx\},\qquad
  Y=\{b\cdot y>\tfrac12 y^t \Gamma y\},\\
  B,\Gamma\ge0,\qquad B\Gamma=0,\qquad |a|=|b|=1\,.
 \end{gathered}
\end{equation}
The matrices are symmetric and uniformly bounded. At corresponding boundary points
\begin{equation}\label{eq:normal}
 (a-Bx)\cdot(b-\Gamma y)\ge0\,.
\end{equation}
\end{lemma}

\begin{proof}
We first control the size of sections in both coordinate systems. The resulting diameter bounds give compactness of the maps and allow us to pass to the quadratic terms in the boundary equations.

\smallskip
\noindent\emph{Step 1: Normalization at height one}.
By John's lemma and~\eqref{eq:vol}, $cV_h\le|\det A_0|\le CV_h$. Thus~\eqref{eq:A} gives
\[
 B_c\big(A^{-1}(z_0-x)\big)\subset A^{-1}(S_h[u](x)-x)
 \subset B_C\big(A^{-1}(z_0-x)\big)\,.
\]
Since~$x\in\overline{S_h[u](x)}$, the center~$A^{-1}(z_0-x)$ is bounded.

Let~$y=T(x)$ and let~$A^*$ be the matrix in~\eqref{eq:A} for~$S_h[v](y)$. If~$p\in S_h[v](y)$ and~$z=Dv(p)$, then~$w_z(x)<h$, so~$z\in S_{Ch}[u](x)$. By~\eqref{eq:cross},
\[
 |\tx\cdot J^{-1}(p-y)|\le C
 \qquad\text{for }\tx\in A^{-1}(S_h[u](x)-x)\,.
\]
Taking differences on the interior ball gives~$|J^{-1}(p-y)|\le C$. Applying the source estimate to~$v$, we see that~$(A^*)^{-1}(S_h[v](y)-y)$ contains a ball of radius~$c$. Its image under~$J^{-1}A^*$ lies in~$B_C$, so~$\|J^{-1}A^*\|\le C$. Since~$|\det(J^{-1}A^*)|=1$,
\[
 \|J^{-1}A^*\|+\|(A^*)^{-1}J\|\le C\,.
\]
In particular~$J^{-1}(S_h[v](y)-y)$ also contains a ball of fixed radius.

Let~$x\in\overline X$ and~$y=Du(x)$ in the normalized coordinates. Both potentials vanish at~$0$. Choose~$R$ so large that both unit sections lie in~$B_{R/2}$. Integrating~\eqref{eq:ray} from radius~$R$ to~$|x|\ge R$ gives~$u(x)\ge (|x|/R)^l$, and likewise for~$v$. Hence
\[
 c(|x|^l+|y|^l)-C\le u(x)+v(y)=\varrho(0,x)=x\cdot y\le |x||y|\,.
\]
Since~$l>1$, a bound on either coordinate bounds the other. Both are bounded if~$\varrho(0,x)$ is bounded. For~$z\in S_1[u](x)$, \eqref{eq:quasi} gives
$\varrho(0,z)\le K_0(\varrho(0,x)+1+C)$. Thus the unit sections at bounded centers are uniformly bounded in either domain.

\smallskip
\noindent\emph{Step 2: Uniform decay of the diameters}.
Extend~$u$ to~$\R^n$ by the supremum of its supporting planes with slopes~$T(x)$, $x\in\overline X$. Let~$S_t^c[u](x)$ be the section of this extension with barycenter~$x$ cut out by an affine function taking the value~$u(x)+t$ at~$x$. We continue to take~$S_t[u](x)$ in~$X$. By Jhaveri and Savin~\cite{JS},
\[
 S_{ct}[u](x)\subset S_t^c[u](x),\qquad
 |S_t^c[u](x)|\,|Du(S_t^c[u](x))|\le Ct^n\,.
\]
For bounded centers, $S_c[u](x)$ contains a ball of fixed radius by~\eqref{eq:vol} and Step~1. Its gradient image has volume bounded below by the determinant bound. Hence~$S_1^c[u](x)$ has bounded volume and, since it contains that ball, bounded diameter. The same holds for~$v$.

The iteration for centered sections in~\cite{JS} and the first inclusion above give, for some uniform~$\theta>0$,
\[
 \operatorname{diam} S_h[u](x)\le C h^\theta\operatorname{diam} S_1^c[u](x)
 \qquad(0<h\le c)\,.
\]
For~$c<h\le1$ use Step~1. Applying the same estimates to~$v$, we obtain
\[
 \|A\|\le C\operatorname{diam} S_h[u](x),\qquad
 \|J\|\le C\|A^*\|\le C\operatorname{diam} S_h[v](y)\,,
\]
which proves~\eqref{eq:shrink}. In the original coordinates start at~$h_0$.

In particular, both centered unit sections at the origin are uniformly bounded. The origin lies on both boundaries, $u(0)=v(0)=0$ and~$Du(0)=0$. Since normalization preserves the doubling constants, Collins and Tong~\cite{CT} give uniform~$C^{1,\alpha}$ bounds for both extensions on bounded sets for some~$0<\alpha<1$.

\smallskip
\noindent\emph{Step 3: Limits of the defining functions}.
Choose smooth inward defining functions~$F$ on the original domains near the boundary with~$-D^2F$ uniformly positive definite there. One can use a concave quadratic function of the inward distance in a collar.

We normalize the defining functions so that their gradients have unit length at the origin. For the source domain~$X$, we take
\[
 \tx\longmapsto\frac{F(x+A\tx)}{|A^t DF(x)|}\,.
\]
We apply the same normalization to the defining function~$F^*$ of the target domain. This prescription is preserved by further normalization. Suppose the original heights tend to zero, and put~$\kappa=|A^t DF(x)|$ and~$\kappa^*=|J^t DF^*(y)|$. On the interior ball of the normalized section, uniform convexity gives
\[
 c|A\tx|^2\le DF(x)\cdot A\tx\le C\kappa\,.
\]
Taking differences on this ball gives~$\|A\|^2\le C\kappa$ and similarly~$\|J\|^2\le C\kappa^*$. For fixed~$R$, the oscillation of the normalized Hessian on~$B_R$ is bounded by
\[
 C_R\frac{\|A\|^3}{\kappa}\le C_R\|A\|\longrightarrow0
\]
by~\eqref{eq:shrink}. The defining functions vanish at~$0$ and their gradients there have unit length. Passing to a subsequence, Taylor's formula gives local~$C^2$ convergence to the defining polynomials in~\eqref{eq:model}.

Put~$B_h=-A^tD^2F(x)A/\kappa$ and~$\Gamma_h=-J^tD^2F^*(y)J/\kappa^*$. Since~$AJ^t=hI$, we have~$\kappa\|J\|\ge h|DF(x)|$ and~$\kappa^*\|A\|\ge h|DF^*(y)|$. Consequently
\[
 \tr(B_h\Gamma_h)
 =\frac{h^2}{\kappa\kappa^*}\tr\big(D^2F(x)D^2F^*(y)\big)
 \le C\|A\|\|J\|\longrightarrow0\,.
\]
Thus~$B^{1/2}\Gamma B^{1/2}\ge0$ has trace zero, so~$\Gamma^{1/2}B^{1/2}=0$ and~$B\Gamma=0$.

On the limiting source boundary, $Bx=a$ would give~$x^tBx=a\cdot x=x^tBx/2$, hence~$a=0$. Thus the limiting gradient never vanishes there, and the same holds on the target boundary. The closed domains and their boundaries therefore converge locally in Hausdorff distance. If the heights stay bounded away from zero, the matrices and their inverses are bounded, so we can pass to the limit directly in the original boundary collars.

\smallskip
\noindent\emph{Step 4: Convergence of the transport maps}.
Let~$(X_j,Y_j,u_j,v_j,r_j)$ be a sequence of smooth normalized transport problems. The local bounds and common H\"older moduli give subsequential limits of~$Du_j,Dv_j$ on the varying closed domains. Integrating on segments from~$0$ identifies them with the gradients of the limiting potentials~$u,v$. For~$x_j\in\overline X_j$ with~$x_j\to x$ we have
\[
 y_j=Du_j(x_j)\to Du(x),\qquad
 x=\lim_j Dv_j(y_j)=Dv(Du(x))\,.
\]
The reverse identity follows by interchanging the domains. Taking~$x_j\in\partial X_j$ gives~$Du(x)\in\partial Y$, and similarly for~$Dv$.

On each ball compactly contained in~$X$, the Alexandrov measures converge weakly by~\cite{F}. Thus the Alexandrov measure~$\mu_u$ of~$u$ satisfies
\[
 \frac{\la}{\Lambda}\int_X\varphi\dd x
 \le\int_X\varphi\dd\mu_u
 =\lim_j\int_{X_j}\varphi\det D^2u_j\dd x
 \le\frac{\Lambda}{\la}\int_X\varphi\dd x
\]
for~$0\le\varphi\in C_c(X)$, by a finite partition of unity. The same bounds hold on~$Y$.

Let~$x_j\to x$ and~$z_j\to z$ in the closed domains. If~$w_x(z)=0$, convergence of the potentials and gradients gives~$z_j\in\overline{S_t[u_j](x_j)}$ for each~$0<t<1$ and all sufficiently large~$j$. Hence
\[
 |x-z|\le\limsup_j\operatorname{diam} S_t[u_j](x_j)\le Ct^\theta\longrightarrow0\qquad\text{as }t\downarrow0\,.
\]

\smallskip
\noindent\emph{Step 5: Convergence of the sections}.
Fix~$0<h\le1$, or any~$h>0$ if~$r=0$, and set~$S_j=S_h[u_j](x_j)$ and~$S=S_h[u](x)$. The unit section bound and the inclusion~$S_j-x_j\subset h(S_1[u_j](x_j)-x_j)$ for~$h>1$ give a uniform bound on~$S_j$. By local convergence, every compact subset of~$S$ eventually lies in~$S_j$. Conversely, any limit of points of~$\overline{S_j}$ belongs to~$\{z\in\overline X:w_x(z)\le h\}=\overline S$, where the equality follows from convexity. Thus~$\overline{S_j}\to\overline S$ in Hausdorff distance and~$|S_j|\to|S|$ since~$|\partial S|=0$.

By Artstein-Avidan and Putterman~\cite{AP}, the centers and symmetric positive definite matrices of the John ellipsoids depend continuously on the convex bodies in the Hausdorff metric. Applying this to~$\overline{S_j}$ and using~\eqref{eq:A}, we can choose the orthogonal factors so that
\[
 A_j(x_j,h)\longrightarrow A(x,h)\,.
\]
Thus~\eqref{eq:shrink} passes to the limit, as do~\eqref{eq:quasi} and~\eqref{eq:ray}. The volume bounds~\eqref{eq:vol} follow from~$|S_j|\to|S|$ and the section inclusions in the proof of Lemma~\ref{lem:geom}.

For~$x\in\partial X$, choose~$x_j\in\partial X_j$ tending to~$x$. At each fixed~$0<h\le1$ the composition rule after~\eqref{eq:norm} identifies the further normalizations with normalizations at the original heights~$r_jh\le h_0$. Since~$r_jh\to rh$, the new normalization belongs to~$\cF$. If~$r=0$, then~$r_jh\le h_0$ eventually for any fixed~$h>0$. Local convergence of the graphs and defining functions is metrizable, so the subsequence argument proves compactness.

Finally, if~$\mathcal P\in\cF_0$, $x\in\partial X$ and~$y=Du(x)$, then
\[
 x-t(b-\Gamma y)\notin\overline X\qquad(t>0)\,.
\]
Indeed, put~$\nu=b-\Gamma y$. If~$z=x-t\nu\in\overline X$, strict monotonicity and the supporting plane at~$y$ give
\[
 0<\varrho(x,z)=-t\nu\cdot(T(z)-y)\le0\,.
\]
Thus the source defining polynomial at~$x-t\nu$ is negative for~$t>0$, that is,
\[
 -t(a-Bx)\cdot\nu-\tfrac12 t^2\nu^tB\nu<0\,.
\]
Divide by~$t$ and let~$t\downarrow0$ to obtain~\eqref{eq:normal}.
\end{proof}

In particular, $\partial X$ cannot contain a line through~$x$ parallel to~$b-\Gamma y$ when~$x\in\partial X$ and~$y=Du(x)$. The same holds with the roles interchanged.

\subsection{Uniform interior estimates}

Liu and Lu~\cite{LL} give an interior weak~$L^{p_*}$ bound for each strictly convex solution. We need a common bound after normalization. For~$R,\delta>0$ put
\begin{equation*}
 U_{R,\delta}=U_{R,\delta}(X)=\{x\in X: |x|\le R,\ \dist(x,\partial X)\ge\delta\}\,.
\end{equation*}
We claim that throughout~$\cF$,
\begin{equation}\label{eq:LL}
 \sup_{\tau>0}\tau^{p_*}
 \big|\{x\in U_{R,\delta}:\|D^2u(x)\|>\tau\}\big|\le C_{R,\delta}\,.
\end{equation}
Suppose first that there are smooth normalized transport potentials~$u_j,v_j$ on~$X_j,Y_j$ for which the left-hand side tends to infinity. Pass to a convergent subsequence by Lemma~\ref{lem:compact}, with limit~$u,v$ on~$X,Y$. Local convergence of the boundaries gives
\[
 U_{R,\delta}(X_j)\subset U_{R+1,\delta/2}(X)\subset X
 \qquad\text{for large }j\,.
\]

For every compact~$K\subset X$, $Du_j(K)$ lies in a fixed compact subset of~$Y$ for large~$j$ by local uniform convergence and~$Du(K)\subset Y$. The same holds with the roles reversed. At~$x$ and~$Du_j(x)$ the Hessians of~$u_j$ and~$v_j$ are inverse matrices with determinants in~$[\la/\Lambda,\Lambda/\la]$.

By Lemma~\ref{lem:compact} both gradients have uniform local H\"older bounds. Strict convexity of both limits and local~$C^1$ convergence give common cylinders and uniform transverse separation from tangent planes for the partial Legendre transforms, as in Liu and Lu~\cite{LL}. Thus their truncation estimate and iteration on fixed compact sets give a bound on~$K$ independent of~$j$. Taking~$K=U_{R+1,\delta/2}(X)$ yields a contradiction.

On a fixed open set, a uniform weak~$L^{p_*}$ bound for~$D^2u_j$ gives
\begin{equation}\label{eq:weak}
 \int_E\|D^2u_j\|\dd x\le C'|E|^{1-1/p_*}
\end{equation}
for every measurable subset~$E$. By the limit argument of Liu and Lu~\cite{LL}, if~$u_j\to u$ locally uniformly, weak convergence of the positive Laplacians gives absolute continuity of~$D^2u$ and the same estimate up to a dimensional factor. Thus the weak~$L^{p_*}$ bound passes to~$u$. For a limit in~$\cF$, apply this result on a fixed open neighborhood of~$U_{R,\delta}(X)$ contained in~$U_{R+1,\delta/2}(X_j)$ for all large~$j$. This proves~\eqref{eq:LL}.

\section{Boundary sums and the critical exponent}\label{sec:pack}

When we return to the original coordinates, the interior estimate on each section is multiplied by a factor depending on its shape. For a fixed directional derivative, these factors multiply exactly under successive normalizations. We use this identity to reduce the estimate at all heights to an inequality at a single height.

\subsection{Boundary sections and directional derivatives}\label{subsec:weights}
Fix a normalized transport problem~$\mathcal P=(X,Y,u,v,r)\in\cF$ as in Definition~\ref{def:family}. Choose~$0<\beta<1/(4K_0)$ and~$L>4K_0^2+4K_0$. At each height~$h_k=\beta^k$, $k\ge1$, let~$E_k$ be any finite set satisfying
\begin{equation}\label{eq:centers}
 E_k\subset\{x\in\partial X:\varrho(0,x)\le L\},\qquad
 \varrho(x,z)\ge h_k\quad(x,z\in E_k,\ x\ne z)\,.
\end{equation}
We choose the sets~$E_k$ independently at different heights. When~$h=h_k$ we write~$\sum_x$ for~$\sum_{x\in E_k}$.

For~$x\in\partial X$ and~$0<h\le1$, apply~\eqref{eq:A} and~\eqref{eq:norm} to~$\mathcal P$ at~$x$ and height~$h$. Denote the resulting transport problem and the image of a unit direction~$e$ by
\begin{equation}\label{eq:eprime}
 \mathcal P_{x,h}=(\widetilde X,\widetilde Y,\tu,\widetilde v,rh),\qquad
 e'=e_{x,h}=\frac{A(x,h)^{-1}e}{|A(x,h)^{-1}e|}\,.
\end{equation}
By Lemma~\ref{lem:compact}, $\mathcal P_{x,h}\in\cF$. Set
\[
 m_e(x,h)=h|A(x,h)^{-1}e|^2,\qquad M(x,h)=h\|A(x,h)^{-1}\|^2\,.
\]
The determinant normalization and~\eqref{eq:shrink} give~$1\le M\le Ch^{-1+2\theta}$.
By~\eqref{eq:norm}, $u_{ee}(x+A\tx)=m_e(x,h)\tu_{e'e'}(\tx)$ almost everywhere. For a further center~$z=x+A\tilde z$ and relative height~$s\le1$, the composition rule for~$A$ gives
\begin{equation}\label{eq:product}
 m_e(z,hs)=m_e(x,h)\,\widetilde m_{e'}(\tilde z,s)\,.
\end{equation}
Taking the supremum over~$e$ gives~$M(z,hs)\le M(x,h)\widetilde M(\tilde z,s)$. We allow any orthonormal coordinates in~\eqref{eq:eprime}. Replacing~$A$ by~$AO$ with~$O$ orthogonal leaves~$m_e$ unchanged and transforms the normalized domains and~$e'$ by~$O^t$.

To compare heights, we use the distance to the boundary measured by~$\varrho$,
\begin{equation}\label{eq:bdrydist}
 \delta_{\varrho}(z)=\inf_{y\in\partial X}\varrho(z,y)\qquad(z\in\overline X)\,.
\end{equation}
We first estimate the sum at exponent one. We compare~$V_hm_e(x,h)$ with the integral of~$u_{ee}$ on a small ball and use the H\"older continuity of~$Du$ near the boundary.

\begin{lemma}\label{lem:overlap}
Let the sets~$E_k$ satisfy~\eqref{eq:centers}. For each fixed~$R,\delta>0$, the balls~$B_{\varrho}(x,Rh_k)$, $x\in E_k$, have bounded overlap at each height. The sets
\begin{equation}\label{eq:cores}
 x+A(x,h)U_{R,\delta}(\widetilde X)
\end{equation}
have bounded overlap as~$k\ge1$ and~$x\in E_k$ vary, with~$h=h_k$. There are uniform constants~$\omega,C>0$ such that
\begin{equation}\label{eq:one}
 \sum_{x\in E_k} V_{h_k} M(x,h_k)\le Ch_k^\omega\qquad(k\ge1)\,.
\end{equation}
These assertions hold with any fixed bound in place of~$L$.
\end{lemma}

\begin{proof}
\emph{Step 1: Overlap}. Choose~$c>0$ with~$2K_0c<1$. The balls~$B_{\varrho}(x,ch)$ are disjoint by~\eqref{eq:quasi}. If~$z\in B_{\varrho}(x,Rh)$, then~$B_{\varrho}(x,ch)\subset B_{\varrho}(z,K_0(R+c)h)$. For~$K_0(R+c)h\le1$, \eqref{eq:vol} gives
\[
 h^{n/2}\#\{x:z\in B_{\varrho}(x,Rh)\}
 \le C |B_{\varrho}(z,K_0(R+c)h)|\le C_R h^{n/2}\,.
\]
For the remaining heights the disjoint balls have uniformly positive volume and lie in a fixed bounded region.

If~$\tilde z\in U_{R,\delta}(\widetilde X)$ and~$\tilde y\in\partial\widetilde X$ satisfy~$t=\tilde\varrho(\tilde z,\tilde y)\le1/2$, then
\[
 \delta\le|\tilde y-\tilde z|
 \le\operatorname{diam} S_{2t}[\tu](\tilde z)\le C_R t^\theta
\]
by Lemma~\ref{lem:compact}. Since~$0\in\partial\widetilde X$, for~$z=x+A\tilde z$ this gives
\[
 c_{R,\delta}h\le h\,\delta_{\tilde\varrho}(\tilde z)=\delta_{\varrho}(z)
 \le \varrho(x,z)=h\tilde\varrho(0,\tilde z)\le C_Rh\,.
\]
Thus only a bounded number of heights~$\beta^k$ can occur at~$z$, and the first assertion bounds the multiplicity at each height.

\smallskip
\noindent\emph{Step 2: A lower bound on each ball}.
Normalize at~$x,h$. By~\eqref{eq:quasi} and Lemma~\ref{lem:compact}, $B_{\tilde\varrho}(0,c)$ contains a Euclidean ball~$B_r(w)$ of fixed radius, with~$|w|$ uniformly bounded. By~\eqref{eq:LL}, for some uniform~$H$ we have~$\|D^2\tu\|\le H$ on a subset of~$B_{r/2}(w)$ of at least half its measure. There, the Alexandrov density bound and the local volume formula~\cite{V03} give
\[
 D^2\tu\ge (\la/\Lambda)H^{1-n}I\qquad\text{a.e.}
\]
Thus~$\int_{B_r(w)}\tu_{e'e'}\dd\tx\ge c'>0$ for~$e'$ as in~\eqref{eq:eprime}. Changing variables gives
\begin{equation}\label{eq:lower}
 V_h m_e(x,h)\le C\int_{B_{\varrho}(x,c h)\cap X} u_{ee}(z)\dd z\,.
\end{equation}
Maximizing over~$e$ gives the same estimate for~$M$ with~$\Delta u$ on the right.

\smallskip
\noindent\emph{Step 3: The boundary layer}.
By~\eqref{eq:shrink} the small balls lie in a bounded part of the boundary layer of thickness~$\rho=Ch^\theta$. Assume~$\rho\le1$. As in Figalli~\cite{F}, project a fixed larger sphere onto~$\overline X$ by nearest point projection. Every boundary point in this region is covered since its outward normal ray meets the sphere. Since the projection is~$1$-Lipschitz, projecting a cover of the sphere by~$C\rho^{1-n}$ balls of radius~$\rho$ and doubling the radii covers the layer. Enclose these balls in cubes of side~$4\rho$.

For each such cube~$Q$, the sections of~$Q\cap X$ parallel to~$e_i$ are intervals. By~\eqref{eq:LL}, $u_i$ is locally absolutely continuous on almost every such interval. Exhausting the intervals and using~$u_{ii}\ge0$ gives
\[
 \int_{Q\cap X}u_{ii}\dd z
 \le |\operatorname{proj}_{e_i^\perp}Q|\,\operatorname{osc}_{Q\cap X}u_i
 \le C\rho^{n-1+\alpha}\,.
\]
Thus by~\eqref{eq:lower} and disjointness,
\[
 \sum_x V_hM(x,h)\le C\sum_Q\int_{Q\cap X}\Delta u\dd z
 \le C\rho^\alpha= C' h^{\alpha\theta}\,.
\]
This proves~\eqref{eq:one} with~$\omega=\alpha\theta$. For~$\rho>1$ use the fixed-height packing bound and~\eqref{eq:shrink}.
\end{proof}

\subsection{Decay of the sums over boundary sections}
For~$q\ge1$ we seek constants~$C,\epsilon>0$ such that
\begin{equation}\label{eq:decay}
 \sum_{x\in E_k} V_{h_k} M(x,h_k)^q\le C h_k^\epsilon
\end{equation}
for all~$\mathcal P\in\cF$, all~$k\ge1$ and all~$E_k$ satisfying~\eqref{eq:centers}. Equivalently, we may replace~$M$ by~$m_e$ and require the estimate uniformly in~$e$, since
\[
 m_e\le M\le\sum_{i=1}^n m_{e_i}
\]
for any orthonormal basis~$e_1,\ldots,e_n$.

Enlarging~$L$ to any fixed radius does not affect~\eqref{eq:decay}. Indeed, a maximal family of centers separated by~$1$ in the larger region has bounded cardinality and its unit balls cover that region. Normalize at height one on each ball and use~\eqref{eq:product}. The changes of coordinates and their inverses are uniformly bounded by~\eqref{eq:A} and~\eqref{eq:shrink}.

We first fix the problem and the direction. We will show that it suffices to make the sum for~$m_e$ less than~$1/2$ at just one height.

\begin{definition}\leavevmode\label{def:good}
Fix~$p\ge1$. For~$\mathcal P\in\cF$, $e\in\mathbb S^{n-1}$ and~$k\ge1$, set
\[
 W_k(\mathcal P,e)=\sup_{E_k}\sum_{x\in E_k} V_{h_k}m_e(x,h_k)^p\,,
\]
where~$E_k$ ranges over the sets in~\eqref{eq:centers}. For each integer~$N\ge1$ let
\[
 \mathcal U_N=\big\{(\mathcal P,e)\in\cF\times\mathbb S^{n-1}:
                  \min_{1\le j\le N}W_j(\mathcal P,e)<\tfrac12\big\}\,.
\]
We suppress the dependence of~$W_k$ and~$\mathcal U_N$ on~$p$.
\end{definition}

For fixed~$\mathcal P$ and~$e$, consider the condition
\begin{equation}\label{eq:series}
 \sum_{k=1}^\infty W_k(\mathcal P,e)<\infty\,.
\end{equation}
Since the sets~$E_k$ can be chosen independently,
\[
 \sum_{k=1}^K W_k(\mathcal P,e)
 =\sup_{E_1,\ldots,E_K}\sum_{k=1}^K\sum_{x\in E_k}V_{h_k}m_e(x,h_k)^p\,.
\]
Thus~\eqref{eq:series} is equivalent to a bound on the double sum independent of~$K$ and the sets~$E_k$. The bound may depend on~$\mathcal P,e$ and~$p$.

If~\eqref{eq:series} holds, then~$W_j(\mathcal P,e)<1/2$ for some~$j$. Part~(1) of the next lemma shows that if such a~$j$ exists for every problem and direction, we obtain uniform decay. Part~(2) reduces the proof of~\eqref{eq:series} to the centers for which none of the first~$N$ sums after normalization is less than~$1/2$.

\begin{lemma}\label{lem:tree}
Let~$p,W_k$ and~$\mathcal U_N$ be as in Definition~\ref{def:good} and use the normalization~\eqref{eq:eprime}.
\begin{enumerate}
 \item Each~$\mathcal U_N$ is open. If~$\bigcup_{N\ge1}\mathcal U_N=\cF\times\mathbb S^{n-1}$, then~\eqref{eq:decay} holds at~$q=p$.
 \item Fix~$\mathcal P\in\cF$ and~$e\in\mathbb S^{n-1}$. If for some integer~$N\ge1$,
 \begin{equation}\label{eq:restricted}
  \sup_{(E_k)}\sum_{k=1}^\infty
  \sum_{\substack{x\in E_k\\(\mathcal P_{x,h_k},e_{x,h_k})\notin\mathcal U_N}}
       V_{h_k}m_e(x,h_k)^p<\infty\,,
 \end{equation}
 where each~$E_k$ satisfies~\eqref{eq:centers}, then~\eqref{eq:series} holds.
\end{enumerate}
\end{lemma}

\begin{proof}
We first prove openness. We then group the sections according to the first~$j\le N$ at which the normalized sum is less than~$1/2$, if there is one.

\smallskip
\noindent\emph{Step 1: Upper semicontinuity of~$W_k$}. Fix~$k$ and suppose~$(\mathcal P_i,e_i)\to(\mathcal P,e)$. Along a subsequence realizing~$\limsup_i W_k(\mathcal P_i,e_i)$, choose sets in~\eqref{eq:centers} for which the sums are at least~$W_k(\mathcal P_i,e_i)-1/i$. The disjoint balls in the proof of Lemma~\ref{lem:overlap} bound their cardinalities. Passing to a subsequence, we may assume that the cardinality is fixed and that all centers converge. The limiting centers still satisfy~\eqref{eq:centers}. By the proof of Lemma~\ref{lem:compact}, $A$ converges up to right orthogonal factors, which preserve~$|A^{-1}e|$. Hence
\[
 \limsup_i W_k(\mathcal P_i,e_i)\le W_k(\mathcal P,e)\,.
\]
This proves that~$\mathcal U_N$ is open.

\smallskip
\noindent\emph{Step 2: Comparison of successive heights}. Enlarge each~$E_k$ to a maximal set satisfying~\eqref{eq:centers}. Arrange the centers in a tree, with one vertex for each~$(x,h_k)$ and an additional root. Join the centers in~$E_1$ to the root. By maximality, each~$z\in E_{k+1}$ has a parent~$x\in E_k$ with~$\varrho(x,z)\le h_k$. Choose one such parent. By~\eqref{eq:quasi}, the distance from~$x\in E_k$ to any of its descendants is at most
\[
 K_0h_k\sum_{i\ge0}(K_0\beta)^i\le Lh_k\,.
\]
After normalization at~$x,h_k$, the distances are divided by~$h_k$. Hence the descendants in~$E_{k+j}$ satisfy~\eqref{eq:centers} at height~$h_j$ in the new coordinates.

For a vertex~$v=(x,h_k)$ write
\[
 w(v)=V_{h_k}m_e(x,h_k)^p,\qquad
 (\mathcal P_v,e_v)=(\mathcal P_{x,h_k},e_{x,h_k})\,.
\]
At the root take~$w=1$ and the original~$(\mathcal P,e)$. Let~$D_j(v)$ denote the descendants of~$v$ that are~$j$ generations below it. By~\eqref{eq:product} and~$V_{hs}=V_hV_s$,
\[
 \sum_{z\in D_j(v)}w(z)\le w(v)W_j(\mathcal P_v,e_v)\,.
\]
For~$1\le j\le N$ the right side is bounded by~$C_Nw(v)$, since~$M\le Ch_j^{-1}$ and the disjoint balls give~$\#D_j(v)\,V_{h_j}\le C$.

\smallskip
\noindent\emph{Step 3: Summation}. Start with the root at stage zero. At each stage replace every selected vertex~$v$ by~$D_{j(v)}(v)$. If~$(\mathcal P_v,e_v)\in\mathcal U_N$, choose the first~$j(v)\le N$ with~$W_{j(v)}(\mathcal P_v,e_v)<1/2$. Otherwise take~$j(v)=1$. Let~$S_i$ be the sum of~$w(v)$ over the vertices selected at stage~$i$ and~$T_i$ the part of this sum with~$(\mathcal P_v,e_v)\notin\mathcal U_N$. Step~2 gives
\[
 S_0=1,\qquad S_{i+1}\le\tfrac12 S_i+C_N T_i,\qquad
 \sum_{i=0}^m S_i\le 2+2C_N\sum_{i=0}^{m-1}T_i\,.
\]
Group each selected vertex~$v$ with the descendants in~$D_j(v)$ for~$1\le j<j(v)$. These groups partition the tree since each vertex other than the root has a unique parent. The sum over each group is at most~$C'_Nw(v)$.

Under~\eqref{eq:restricted}, $\sum_i T_i$ is bounded since each vertex is selected at most once and the root contributes at most one. Hence~$\sum_v w(v)\le C'_N\sum_i S_i$ is bounded independently of the original sets~$E_k$. This proves~\eqref{eq:series} and part~(2).

For part~(1), the open sets~$\mathcal U_N$ are increasing. By compactness, one of them covers~$\cF\times\mathbb S^{n-1}$. Then~$T_i=0$ and~$S_i\le2^{-i}$. Each step advances at most~$N$ generations, so a group starting at stage~$i$ contains only vertices at depths less than~$(i+1)N$. Consequently
\[
 W_k(\mathcal P,e)\le C_N\sum_{i\ge k/N-1,\ i\ge0}2^{-i}
 \le C'_N h_k^{\log 2/(N|\log\beta|)}\,,
\]
which gives~\eqref{eq:decay}.
\end{proof}

On a compact set preserved by normalization, a single inequality at each point suffices for convergence of the series.

\begin{corollary}\leavevmode\label{cor:compact}
Fix~$p\ge1$ and let~$\cK\subset\cF\times\mathbb S^{n-1}$ be compact. Suppose that for every~$(\mathcal P,e)\in\cK$ the normalization in~\eqref{eq:eprime} satisfies
\[
 (\mathcal P_{x,h},e_{x,h})\in\cK\qquad(x\in\partial X,\ 0<h\le1)\,.
\]
If for each~$(\mathcal P,e)\in\cK$ there is a~$j\ge1$ with~$W_j(\mathcal P,e)<1/2$, then~\eqref{eq:series} holds throughout~$\cK$.
\end{corollary}

\begin{proof}
By hypothesis, $\cK\subset\bigcup_{N\ge1}\mathcal U_N$. Since the sets~$\mathcal U_N$ are increasing and open by Lemma~\ref{lem:tree}, one of them contains~$\cK$. For this~$N$ and each~$(\mathcal P,e)\in\cK$, the inner sum in~\eqref{eq:restricted} is empty at every height. Part~(2) of Lemma~\ref{lem:tree} gives~\eqref{eq:series}.
\end{proof}

\subsection{Summation of the interior estimates}
For the Dirichlet problem, Savin~\cite{S} grouped maximal interior sections by height to sum the interior estimates. Here we group points according to~$\delta_{\varrho}$ in~\eqref{eq:bdrydist} and normalize at boundary centers. This gives a covering on which~\eqref{eq:LL} applies uniformly.

\begin{lemma}\label{lem:whitney}
If~\eqref{eq:decay} holds at~$q=p_*$, then~\eqref{eq:main} holds for smooth data. If~\eqref{eq:decay} holds at~$1<q<p_*$, then for every~$R>0$,
\begin{equation}\label{eq:q}
 \int_{X\cap B_R}\|D^2u\|^q+\int_{Y\cap B_R}\|D^2v\|^q\le C_{R,q}
 \qquad\text{in }\cF\,.
\end{equation}
\end{lemma}

\begin{proof}
\emph{Step 1: Covering the layers}. For~$z\in X\cap B_R$, the infimum defining~$\delta_{\varrho}(z)$ is attained. Indeed, $0\in\partial X$ and~$\varrho(z,y)\le \varrho(z,0)$ implies
\[
 \varrho(0,y)\le K_0\big(\varrho(0,z)+\varrho(z,y)\big)\le 2K_0\varrho(0,z)\le C_R\,.
\]
This gives a compact set of candidates by Lemma~\ref{lem:compact}. At height~$h=h_k$, take a maximal family of centers in this larger boundary region. If~$\beta h\le\delta_{\varrho}(z)\le h$, choose a minimizer~$y$ and a center~$x$ with~$\varrho(x,y)\le h$. Put~$\tilde z=A(x,h)^{-1}(z-x)$. Then
\[
 \varrho(x,z)\le2K_0h,\qquad
 \tilde\varrho(0,\tilde z)\le 2K_0,\qquad
 \delta_{\tilde\varrho}(\tilde z)\ge\beta\,.
\]
Thus~$|\tilde z|\le R'$ for some fixed~$R'$. A Euclidean nearest boundary point~$\tilde y$ has~$|\tilde y|\le2R'$ and
\[
 \beta\le\tilde\varrho(\tilde z,\tilde y)\le C_{R'}|\tilde z-\tilde y|^{1+\alpha}\,.
\]
Hence~$\tilde z\in U_{R',\delta'}(\widetilde X)$ for a fixed~$\delta'>0$.

\smallskip
\noindent\emph{Step 2: Summing the estimates}. Write~$U=U_{R',\delta'}(\widetilde X)$ and~$E=x+AU$.

For~$z=x+A\tilde z\in E$ we have
\[
 \|D^2u(z)\|\le M(x,h)\|D^2\tu(\tilde z)\|,\qquad
 \dd z=V_h\dd\tilde z\,.
\]
For~$1<q<p_*$, integration of~\eqref{eq:LL} yields
\[
 \int_U\|D^2\tu\|^q\dd\tilde z
 \le |U|+Cq\int_1^\infty \tau^{q-p_*-1}\dd\tau
 \le C_q\,.
\]
Consequently
\begin{align*}
 \int_E\|D^2u\|^q\dd z&\le C_q V_h M(x,h)^q\,,\\
 \tau^{p_*}|\{z\in E:\|D^2u(z)\|>\tau\}|&\le C V_h M(x,h)^{p_*}\,.
\end{align*}
At either exponent, the corresponding bounds sum to at most~$C\sum_{k\ge1}\beta^{k\epsilon}$ whenever~\eqref{eq:decay} holds at that exponent. On~$B_R\cap\{\delta_{\varrho}\ge\beta\}$ the same distance comparison gives a fixed Euclidean distance from the boundary, so we apply~\eqref{eq:LL} directly.

\smallskip
\noindent\emph{Step 3: The inverse map}.
For a smooth approximating sequence, let~$A_j^*$ be the matrix in~\eqref{eq:A} for the dual section. Let~$J_j$ be the target matrix obtained by normalizing the source section as in~\eqref{eq:norm}. By Lemma~\ref{lem:compact}, after passing to a subsequence,
\[
 H_j=J_j^{-1}A_j^*\longrightarrow H,\qquad
 |\det H|=1,\qquad \|H\|+\|H^{-1}\|\le C\,.
\]
With the domains reversed, $\hat v=v(H\,\cdot)$ is the source potential of a normalized transport problem in~$\cF$. The identity
\[
 D^2v(Hy)=H^{-t}D^2\hat v(y)H^{-1}
\]
therefore gives
\[
 \int_{Y\cap B_R}\|D^2v\|^q
 \le C_q\int_{H^{-1}Y\cap B_{CR}}\|D^2\hat v\|^q\le C_{R,q}\,.
\]
This proves~\eqref{eq:q}. At~$p_*$, one normalization at height~$h_0$ places the original domain in a fixed ball with~$\|A\|+\|A^{-1}\|\le C$. The distribution estimate on this ball gives~\eqref{eq:main}.
\end{proof}

By Lemma~\ref{lem:whitney}, it suffices to prove~\eqref{eq:decay} at~$p_*$. To control the cutoff errors in Sections~\ref{sec:scalar} and~\ref{sec:cyl}, we will need~\eqref{eq:q} at exponents slightly below the exponent at which we seek decay. We therefore argue by contradiction at the first exponent at which~\eqref{eq:decay} fails.

\begin{lemma}\label{lem:critical}
Suppose that~\eqref{eq:decay} fails at~$p_*$ and set
\begin{equation}\label{eq:p}
 p=\sup\{q\ge1:\eqref{eq:decay}\text{ holds at }q\}\,.
\end{equation}
Then~$1<p\le p_*$.
\begin{enumerate}
 \item For~$1<q<p$ we have the decay estimate~\eqref{eq:decay} and the Hessian bounds~\eqref{eq:q}.
 \item At~$p$, \eqref{eq:decay} fails. There exist~$\mathcal P\in\cF$ and~$e\in\mathbb S^{n-1}$ such that
 \[
  W_k(\mathcal P,e)\ge\tfrac12\qquad\text{for every }k\ge1\,.
 \]
\end{enumerate}
\end{lemma}

\begin{proof}
Decay holds at~$1$ by~\eqref{eq:one}. Suppose that~\eqref{eq:decay} holds at~$q$ with~$\epsilon>0$. For~$1\le q'\le q+\epsilon/2$, the bounds~$1\le M\le Ch^{-1}$ give
\[
 M^{q'}\le Ch^{-\epsilon/2}M^q\,.
\]
Hence~\eqref{eq:decay} holds at~$q'$ with~$\epsilon/2$ in place of~$\epsilon$. Thus the range of decay is~$[1,p)$ with~$1<p\le p_*$. Lemma~\ref{lem:whitney} gives~\eqref{eq:q} for~$1<q<p$. If every~$(\mathcal P,e)$ belonged to some~$\mathcal U_N$, part~(1) of Lemma~\ref{lem:tree} would give decay at~$p$, a contradiction.
\end{proof}

Henceforth we assume that~\eqref{eq:decay} fails at~$p_*$. In Definition~\ref{def:good} we take~$p$ as in~\eqref{eq:p}.

\subsection{Mixed coordinates}\label{subsec:mixed}

Fix a normalized transport problem~$\mathcal P\in\cF$ and a unit vector~$e$. In orthonormal coordinates with first vector~$e$, write
\[
 x=(t,z)\in X,\qquad y=Du(x)=(s,\pi)\in Y\,.
\]
We keep~$z$ fixed and replace~$t$ by~$s=u_t$. Since~$\partial_t s=u_{ee}$ almost everywhere, the source volume density in~$(s,z)$ is small where~$u_{ee}$ is large. The determinant bounds give the same conclusion for the target.

\begin{definition}\leavevmode\label{def:mixed}
Let~$\cD=\{(u_t(t,z),z):(t,z)\in X\}$. For~$(s,z)\in\cD$ let~$t=t(s,z)$ be the unique solution of~$u_t(t,z)=s$. Define
\begin{equation}\label{eq:mixed}
 w(s,z)=u(t,z)-st,\qquad
 a_0(s,z)=\frac1{u_{tt}(t,z)},\qquad
 c(s,z)=\frac{\det D^2u(t,z)}{u_{tt}(t,z)}\,.
\end{equation}
Here~$w$ is the partial Legendre transform of~$u$ in~$t$. We define~$a_0$ and~$c$ where~$D^2u$ exists and~$u_{tt}>0$.
\end{definition}

\begin{lemma}\label{lem:mixed}
The set~$\cD$ is open and~$t$ is continuous on~$\cD$. Moreover, $w\in C^1(\cD)$ with
\begin{equation*}
 w_s(s,z)=-t(s,z),\qquad D_z w(s,z)=\pi\,.
\end{equation*}
For almost every~$z$, the function~$t(\cdot,z)$ is locally absolutely continuous. The densities in~\eqref{eq:mixed} are defined almost everywhere in~$\cD$ and satisfy
\begin{equation}\label{eq:change}
 dx=a_0\dd s\dd z,\qquad dy=c\dd s\dd z,\qquad
 t_s=a_0,\qquad \frac{\la}{\Lambda}a_0\le c\le\frac{\Lambda}{\la}a_0\,.
\end{equation}
\end{lemma}

\begin{proof}
The bracketing argument of Liu and Lu~\cite{LL} gives openness of~$\cD$ and continuity of~$t$. For fixed~$(s,z)$ the minimum of~$u(\xi,z)-s\xi$ over~$(\xi,z)\in X$ is attained at~$\xi=t(s,z)$. Comparing the minima at nearby parameters gives~$w_s=-t$ and~$D_z w=D_z u(t,z)=\pi$.

By Lemma~\ref{lem:compact} and the local volume formula for convex functions~\cite{V03}, the Alexandrov measure of~$u$ is~$\det D^2u\dd x$ with density between~$\la/\Lambda$ and~$\Lambda/\la$. The pointwise Hessian agrees almost everywhere with the weak Hessian by~\eqref{eq:q}. In particular~$u_{tt}>0$ almost everywhere.

By~\eqref{eq:q} and Fubini's theorem, for almost every~$z$, the function~$u_t(\cdot,z)$ is locally absolutely continuous with positive derivative almost everywhere. On such a line, for~$s_i=u_t(t_i,z)$ with~$t_1<t_2$, substitution gives
\begin{equation*}
 \int_{s_1}^{s_2}\frac{\dd s}{u_{tt}(t(s,z),z)}
 =\int_{t_1}^{t_2}\frac{u_{tt}(t,z)}{u_{tt}(t,z)}\dd t=t_2-t_1\,.
\end{equation*}
The exceptional set in~$t$ has null image by absolute continuity. This proves local absolute continuity of the inverse and~$t_s=a_0$. Fubini's theorem now gives the formula for~$dx$ and preservation of null sets in both directions.

For every Borel set~$E\subset X$, the homeomorphism~$Du:X\to Y$ satisfies
\begin{equation*}
 |Du(E)|=\int_E\det D^2u\dd x\,.
\end{equation*}
Substituting the formula for~$dx$ gives the one for~$dy$. The bounds on~$c$ follow from the determinant bounds.
\end{proof}

For~$\sigma>0$, the condition~$u_{ee}>1/\sigma$ is equivalent to~$a_0<\sigma$ and implies~$c<(\Lambda/\la)\sigma$. In Sections~\ref{sec:scalar} and~\ref{sec:cyl} we need to identify~$c(s,z)\dd z$ on almost every slice and to pass to the limit in~$c\dd s\dd z$ as the transport problems and the orthonormal frames converge.

\begin{lemma}\leavevmode\label{lem:slicemeasure}
For each~$s$, the maps
\[
 z\mapsto D_z w(s,z)\qquad\text{and}\qquad
 \pi\mapsto D_\pi v(s,\pi)
\]
are inverse homeomorphisms between the corresponding open slices of~$\cD$ and~$Y$.
\begin{enumerate}
 \item If~$\cD=I\times Z$ with~$I$ an open interval, then for almost every~$s\in I$ and every Borel set~$E\subset Z$,
 \begin{align*}
  |D_z w(s,E)|&=|\{\pi:(s,\pi)\in Y,\ D_\pi v(s,\pi)\in E\}|\\
  &=\int_E c(s,z)\dd z\,.
 \end{align*}
 \item Suppose~$\mathcal P_j\to\mathcal P$ in~$\cF$ and the orthonormal frames with first vectors~$e_j$ converge to the given frame. Denote the corresponding domain, inverse coordinate and density by~$\cD_j,t_j,c_j$. Every compact subset of~$\cD$ lies in~$\cD_j$ for large~$j$, and locally in~$\cD$ we have
 \begin{equation*}
  t_j\longrightarrow t\quad\text{uniformly},\qquad
  c_j\dd s\dd z\rightharpoonup c\dd s\dd z\,.
 \end{equation*}
\end{enumerate}
\end{lemma}

\begin{proof}
Since~$Du$ and~$Dv$ are inverse and~$t(s,z)$ is unique, we have
\begin{align*}
 \pi=D_z w(s,z)&\quad\Longleftrightarrow\quad Du(t(s,z),z)=(s,\pi)\\
 &\quad\Longleftrightarrow\quad z=D_\pi v(s,\pi)\,.
\end{align*}
This proves the first assertion.

By Lemma~\ref{lem:mixed}, for every nonnegative Borel function~$\varphi$ on~$\cD$,
\begin{equation*}
 \int_{\cD}\varphi(s,z)c(s,z)\dd s\dd z
 =\int_Y\varphi(s,D_\pi v(s,\pi))\dd s\dd\pi\,.
\end{equation*}
For~(1), take~$\varphi=\mathbf 1_{I'\times E}$ with~$I'\subset I$ Borel and~$E$ a relatively compact rational box in~$Z$. By Fubini's theorem and countability, the two slice measures agree on all such boxes outside a single null set of~$s$. They are locally finite since~$D_z w(s,\cdot)$ maps compact sets to compact sets. Hence they agree on every Borel set.

For~(2), fix~$(s,z)\in\cD$ and put~$t=t(s,z)$. For small~$\epsilon>0$, strict monotonicity and convergence of the gradients give
\begin{equation*}
 (u_j)_t(t-\epsilon,z')<s'<(u_j)_t(t+\epsilon,z')
\end{equation*}
for all~$(s',z')$ near~$(s,z)$ and all large~$j$. Thus~$|t_j(s',z')-t|<\epsilon$. A finite covering gives the assertion about~$\cD_j$ and local uniform convergence of~$t_j$.

Take~$\varphi\in C_c(\cD)$, extended by zero. On its support~$t_j$ stays bounded, so Lemma~\ref{lem:compact} bounds the corresponding target points by a common~$R$. By convergence of the domains and gradients, the functions~$\varphi(s,D_\pi v_j(s,\pi))$, extended by zero off~$Y_j$, converge off~$\partial Y$. Since~$|\partial Y|=0$ and~$\|\varphi\|_\infty\mathbf 1_{B_R}$ dominates them, the integral identity gives~(2) by dominated convergence.
\end{proof}

For the integration by parts in Section~\ref{sec:scalar} we use the partial Legendre transform identities of Liu and Lu~\cite{LL}. We record them for the smooth approximations.

\begin{lemma}\leavevmode\label{lem:block}
For a smooth solution set~$W=D_z^2 w$ and~$Q=\cof W$. Then
\begin{equation*}
 D_z t=-\frac{D_z u_t}{u_{tt}},\qquad
 W=D_z^2u-\frac{D_z u_t\otimes D_z u_t}{u_{tt}}\,.
\end{equation*}
Moreover,
\begin{equation}\label{eq:block}
 c=\det W,\quad W^{-1}=D^2_{\pi\pi}v,\quad
 \tr Q\dd s\dd z=\Delta_\pi v\dd y,\quad
 c_s=-\diver_z(Q D_z t)\,.
\end{equation}
\end{lemma}

\begin{proof}
Differentiate~$u_t(t(s,z),z)=s$ and~$D_z w=D_z u(t(s,z),z)$ at fixed~$s$. The resulting matrix~$W$ is the Schur complement of~$u_{tt}$ in~$D^2u$, so~$\det W=c$ and~$W^{-1}$ is the transverse block of~$(D^2u)^{-1}=D^2v$. Thus~$Q=cW^{-1}$ and~\eqref{eq:change} gives the trace identity. Since~$W_s=-D_z^2 t$ and the columns of~$Q$ are divergence free,
\begin{equation*}
 c_s=Q:W_s=-Q:D_z^2t=-\diver_z(Q D_z t)\,.\qedhere
\end{equation*}
\end{proof}

To estimate~$V_hm_e(x,h)^p$ we need to know how the threshold~$\sigma$ transforms under~\eqref{eq:norm}. Let the center be~$(t_0,z_0)$ with image~$(s_0,\pi_0)$. By~\eqref{eq:eprime}, $Ae'=e/|A^{-1}e|$. In frames with first vectors~$e$ and~$e'$ we therefore write
\begin{equation}\label{eq:tri}
 A=\begin{pmatrix}\ell&d_0^t\\0&A_\perp\end{pmatrix},\qquad
 \ell=|A^{-1}e|^{-1},\quad R_h=h/\ell,\quad m=m_e=h/\ell^2\,.
\end{equation}

\begin{lemma}\label{lem:mixedscale}
In these frames the normalization~\eqref{eq:norm} takes the form
\begin{align}
 t&=t_0+\ell\tilde t+d_0\cdot\tilde z,\qquad z=z_0+A_\perp\tilde z,\nonumber\\
 s&=s_0+R_h\tilde s,\qquad
 \pi=\pi_0+hA_\perp^{-t}\tilde\pi-(s-s_0)A_\perp^{-t}d_0\,.\label{eq:aff}
\end{align}
At fixed~$s$ the transverse volume elements satisfy
\begin{equation*}
 \dd z=(V_h/\ell)\dd\tilde z,\qquad
 \dd\pi=(V_h/R_h)\dd\tilde\pi\,.
\end{equation*}
In mixed coordinates,
\begin{equation*}
 ds\dd z=V_hm\dd\tilde s\dd\tilde z,\qquad
 \tilde a_0=ma_0,\qquad \tilde c=mc\,.
\end{equation*}
In particular, a threshold~$\sigma>0$ for either density becomes~$\tilde\sigma=m\sigma$.
\end{lemma}

\begin{proof}
The two lines of~\eqref{eq:aff} follow from~\eqref{eq:tri} and~$J=hA^{-t}$. Both full Jacobians equal~$V_h$, so the transverse Jacobians are~$V_h/\ell$ and~$V_h/R_h$. The Jacobian of~$(\tilde s,\tilde z)\mapsto(s,z)$ is~$R_hV_h/\ell=V_hm$. Comparing~\eqref{eq:change} before and after normalization gives the two density formulas.
\end{proof}

\subsection{Integration with respect to the threshold}
The same algebraic inequality determines the endpoint in both truncations. For~$\gamma\ge0$ and~$b_1,b_2\ge0$ satisfying~$\frac{\la}{\Lambda}b_1\le b_2\le\frac{\Lambda}{\la}b_1$, set
\begin{equation*}
 \mathcal T_\gamma(b_1,b_2)
 =(b_1-\gamma)_+(b_2-\gamma)_+-(b_1-\gamma)(b_2-\gamma)\,.
\end{equation*}
With~$r_0=\min(b_1,b_2)$, the pointwise inequality of Lu, Yan, Yu and Zhou~\cite{LYYZ}, also used by Liu and Lu~\cite{LL}, reads
\begin{equation}\label{eq:algebra}
 \la\mathcal T_\gamma(b_1,b_2)
 \le (\Lambda-\la)\gamma(\gamma-r_0)_+-\Lambda(\gamma-r_0)_+^2\,.
\end{equation}

In~\cite{LL} the domain of integration is a fixed cylinder. We allow it to increase with the threshold and retain the nonnegative term on the left of~\eqref{eq:trunc}. In the next lemma~$a_0,c,\rho$ are nonnegative measurable functions of the space variables alone, with~$\frac{\la}{\Lambda}a_0\le c\le\frac{\Lambda}{\la}a_0$ almost everywhere.

\begin{lemma}\leavevmode\label{lem:ode}
Let~$G_\sigma$ be increasing measurable sets in a fixed region of finite measure~$d\mu$, $0<\sigma<\sigma_0$, and let~$\gamma=\sigma\rho$ with~$0\le\rho\le C$ fixed. If a nonnegative measurable function~$\cE$ satisfies
\begin{equation}\label{eq:trunc}
 \cE(\sigma)\le \int_{G_\sigma}\mathcal T_{\sigma\rho}(a_0,c)\dd\mu
       +C\sigma^{p+1+\delta}
\end{equation}
for almost all~$\sigma$ and some~$\delta>0$, then
\begin{equation}\label{eq:energy}
 \int_0^{\sigma_0/2}\sigma^{-p-2}\cE(\sigma)\dd\sigma\le C'\,.
\end{equation}
The bound uses only the displayed constants, $\sigma_0,p,\la/\Lambda$ and the measure of the region.
\end{lemma}

\begin{proof}
Set
\[
 I(\sigma)=\int_{G_\sigma}(\sigma\rho-\min(a_0,c))_+^2\dd\mu\,.
\]
Put~$b=\min(a_0,c)$. Since~$G_\sigma\subset G_{\sigma+\tau}$ for~$\tau>0$, convexity of~$r\mapsto(r-b)_+^2$ gives
\[
 \frac{I(\sigma+\tau)-I(\sigma)}{\tau}
 \ge 2\int_{G_\sigma}\rho(\sigma\rho-b)_+\dd\mu\,.
\]
Thus~$I$ is nondecreasing. Testing against nonnegative functions in~$C_c^\infty(0,\sigma_0)$ and letting~$\tau\downarrow0$ gives the same lower bound for~$I'$ in distributions. Consequently~\eqref{eq:algebra} bounds the integral in~\eqref{eq:trunc} from above by
\begin{equation*}
 \frac{\Lambda-\la}{2\la}\big(\sigma I'-(p_*+1)I\big)
 \le\frac{\Lambda-\la}{2\la}\sigma^{p+2}(\sigma^{-p-1} I)'\,.
\end{equation*}
Here~$p_*+1=2\Lambda/(\Lambda-\la)$ and~$p\le p_*$. Choose continuity points~$0<a<\sigma_0/2<b'<\sigma_0$ of~$I$. Integrating the measure inequality yields
\[
 \int_a^{b'}\sigma^{-p-2}\cE(\sigma)\dd\sigma
 \le\frac{\Lambda-\la}{2\la}
 \left[\frac{I(\sigma)}{\sigma^{p+1}}\right]_a^{b'}
 +C\int_a^{b'}\sigma^{\delta-1}\dd\sigma
 \le C'\,.
\]
Indeed, $0\le I(\sigma)\le C\sigma^2$ and the lower endpoint contributes a nonpositive term. Let~$a\downarrow0$ through continuity points to obtain~\eqref{eq:energy}.
\end{proof}

In both applications the sets~$G_\sigma$ lie in a bounded subset of~$\cD$ with bounded corresponding points~$x,y$, and~$\int_{G_\sigma}a_0\dd s\dd z\le C\sigma |G_\sigma|$. For~$1<q<p$ we use part~(1) of Lemma~\ref{lem:critical} to prove
\begin{equation}\label{eq:small}
 |G_\sigma|\le C_q\sigma^{q-1},\qquad
 \int_{G_\sigma}(a_0+c)\dd s\dd z\le C_q\sigma^q,\qquad
 \int_{\{y:(s,z)\in G_\sigma\}}\Delta v\dd y\le C_q\sigma^{q-1}\,.
\end{equation}
Indeed, let~$E_\sigma$ be the corresponding set in~$X$. By~\eqref{eq:change}, \eqref{eq:q} and H\"older's inequality,
\[
 |G_\sigma|=\int_{E_\sigma}u_{tt}\dd x
 \le C_q|E_\sigma|^{1-1/q}\le C_q(\sigma|G_\sigma|)^{1-1/q}\,.
\]
This gives~$|G_\sigma|\le C_q\sigma^{q-1}$. For the corresponding set~$T(E_\sigma)$ in~$Y$, we have
\[
 |E_\sigma|+|T(E_\sigma)|=\int_{G_\sigma}(a_0+c)\dd s\dd z
 \le C\sigma |G_\sigma|\le C_q\sigma^q\,.
\]
The dual bound in~\eqref{eq:q} now gives~$\int_{T(E_\sigma)}\Delta v\dd y\le C_q|T(E_\sigma)|^{1-1/q}\le C_q\sigma^{q-1}$.

\subsection{Densities independent of the first coordinate}\label{subsec:criterion}

In Sections~\ref{sec:scalar} and~\ref{sec:cyl} we encounter product domains in the coordinates of Definition~\ref{def:mixed}. If the density~$c$ in~\eqref{eq:mixed} is independent of~$s$, one can bound~$u_{ee}$ directly.

\begin{lemma}\label{lem:constantdensity}
Let~$\mathcal P\in\cF_0$ and~$e\in\mathbb S^{n-1}$. Suppose that~$\cD=I\times Z$ with~$I$ an open interval and that
\begin{equation}\label{eq:rigid}
 \partial_s c=0\quad\text{in }\cD
\end{equation}
in the sense of distributions. Assume that for each~$R>0$ and~$z\in Z\cap B_R$ there is a~$t_0$ with~$(t_0,z)\in\overline X$ and~$|t_0|\le C_R$. Then~$u_{ee}\in L^\infty(X\cap B_R)$ for every~$R>0$, and~\eqref{eq:series} holds.
\end{lemma}

\begin{proof}
Fix~$s_1<s_2$ in~$I$. For~$z\in Z\cap B_R$ put~$t_i=t(s_i,z)$, $i=1,2$. By the growth estimate in the proof of Lemma~\ref{lem:compact} and the minimality of~$t_i$,
\[
 c_1|t_i|^l-C-|s_i|\,|t_i|
 \le u(t_i,z)-s_i t_i\le u(t_0,z)-s_i t_0\le C\,.
\]
Since~$l>1$, both~$t_i$ are bounded. The H\"older estimate for~$u_t$ gives~$s_2-s_1\le C|t_2-t_1|^\alpha$. By~\eqref{eq:rigid}, $c(s,z)=c(z)$ almost everywhere. Integrating~\eqref{eq:change} on almost every line gives
\[
 c(z)\ge\frac{\la}{\Lambda}\frac{t_2-t_1}{s_2-s_1}\ge c_0>0\,.
\]
Hence~$u_{ee}=1/a_0\le\Lambda/(\la c_0)$ almost everywhere on~$X\cap B_R$.

For the centers in~\eqref{eq:centers}, all the balls in~\eqref{eq:lower} lie in a bounded region. By~\eqref{eq:vol} and~\eqref{eq:lower}, $m_e\le C$ at these centers. Hence~$m_e^p\le CM$. By~\eqref{eq:one}, $W_k(\mathcal P,e)\le Ch_k^\omega$, which proves~\eqref{eq:series}.
\end{proof}

\section{Directions transverse to the source boundary}\label{sec:scalar}

Let~$\mathcal P\in\cF_0$ and use~$a,b,B,\Gamma$ from~\eqref{eq:model}. If a unit vector~$e$ satisfies~$Be=0$ and~$a\cdot e>0$, then~$\partial X$ is a graph~$t=\phi(z)$ in the direction~$e$. To make the truncation vanish on this graph, we need an affine upper bound for~$u_t(\phi(z),z)$. We choose~$e$ so that the bound follows from the target boundary condition or from~\eqref{eq:normal}.

\begin{definition}\label{def:transverse}
For~$(\mathcal P,e)\in\cF_0\times\mathbb S^{n-1}$ we write
\begin{align*}
 (\mathcal P,e)\in\cS
 &\quad\Longleftrightarrow\quad
 \Gamma=0,\quad e=b,\quad Be=0,\quad a\cdot e>0\,,\\
 (\mathcal P,e)\in\cE_0
 &\quad\Longleftrightarrow\quad
 Bb\ne0,\quad \Gamma a\ne0,\quad e=\Gamma a/|\Gamma a|\,.
\end{align*}
\end{definition}

In the second case~$Be=0$ since~$B\Gamma=0$, and~$a\cdot e>0$ since~$\Gamma$ is positive semidefinite and~$\Gamma a\ne0$. In either case, normalizing at~$x_0\in\partial X$ with~$y_0=Du(x_0)$ preserves the conditions in Definition~\ref{def:transverse}. Indeed, the coefficients for~$\mathcal P_{x_0,h}$ are
\begin{align}
 a'&=A^t(a-Bx_0)/\kappa,\qquad B'=A^t BA/\kappa,\nonumber\\
 b'&=J^t(b-\Gamma y_0)/\kappa^*,\qquad \Gamma'=J^t\Gamma J/\kappa^*,\label{eq:rec}
\end{align}
where~$\kappa=|A^t(a-Bx_0)|$ and~$\kappa^*=|J^t(b-\Gamma y_0)|$. In particular, since~$A^tJ=hI$ and~$B\Gamma=0$,
\[
 \Gamma'a'=\frac{h^2 A^{-1}\Gamma a}{\kappa\kappa^*},\qquad
 B'b'=\frac{h^2J^{-1}Bb}{\kappa\kappa^*}\,.
\]
On~$\cE_0$ this gives~$\Gamma'a'/|\Gamma'a'|=e'$. On~$\cS$, $J^tb=hA^{-1}e$, so~$b'=e'$ and~$a'\cdot e'=\ell(a\cdot e)/\kappa>0$, where~$\ell$ is as in~\eqref{eq:tri}.

In the mixed coordinates of Section~\ref{subsec:mixed}, identify~$z$ with a vector in~$e^\perp$ and define
\begin{equation*}
 \phi(z)=\frac{\tfrac12 z^t Bz-a\cdot z}{a\cdot e},\qquad
 b_0(z)=
 \begin{cases}
 0 &\text{on }\cS,\\[2pt]
 (a\cdot b-z\cdot Bb)/|\Gamma a|&\text{on }\cE_0\,.
 \end{cases}
\end{equation*}
Since~$Be=0$, we have~$X=\{t>\phi(z)\}$. Write~$s_\partial(z)=u_t(\phi(z),z)$. On~$\cS$, $Y=\{s>0\}$ and~$Du(\partial X)=\partial Y$ give~$s_\partial=0$. On~$\cE_0$, expanding~\eqref{eq:normal} and using~$B\Gamma=0$ gives
\begin{equation*}
 0\le a\cdot b-z\cdot Bb-|\Gamma a|s_\partial(z)\,.
\end{equation*}
Thus~$s_\partial\le b_0$ in both cases, and superlinear growth gives~$\cD=\{s>s_\partial(z)\}$. Under normalization we have
\begin{equation}\label{eq:twodiff}
 t-\phi(z)=\ell\big(\tilde t-\tilde\phi(\tilde z)\big),\qquad
 s-b_0(z)=R_h\big(\tilde s-\tilde b_0(\tilde z)\big)\,.
\end{equation}
The first identity follows by subtracting the boundary value in~\eqref{eq:aff}. For the second on~$\cE_0$, observe that
\[
 (a-Bx)\cdot(b-\Gamma y)=|\Gamma a|\big(b_0(z)-s\big)
\]
for arbitrary~$x=(t,z)$ and~$y=(s,\pi)$. The scalar product is multiplied by~$h/(\kappa\kappa^*)$ under~\eqref{eq:rec} and~$|\Gamma'a'|=h^2|\Gamma a|/(\ell\kappa\kappa^*)$. This gives the factor~$R_h=h/\ell$. On~$\cS$ the identity follows from~$s_0=0$.

For~$(\mathcal P,e)\in\cS$ we will find a height at which the sum in Definition~\ref{def:good} is less than~$1/2$. On~$\cE_0$ the direction~$\Gamma a/|\Gamma a|$ need not be defined in the limit. We first sum over sections for which~$(\mathcal P_{x,h},e_{x,h})$ stays in a compact subset of~$\cE_0$ and treat the limit~$\Gamma a=0$ in Section~\ref{sec:end}.

\begin{proposition}\label{prop:trans}
Let~$\cS$ and~$\cE_0$ be as in Definition~\ref{def:transverse}.
\begin{enumerate}
 \item If~$(\mathcal P,e)\in\cS$, then~$W_j(\mathcal P,e)<1/2$ for some~$j\ge1$.
 \item Fix~$(\mathcal P,e)\in\cE_0$ and a compact set~$\cK\subset\cE_0$. For all choices of~$E_k$ in~\eqref{eq:centers},
 \begin{equation}\label{eq:transsum}
  \sum_{k=1}^\infty\sum_{\substack{x\in E_k\\(\mathcal P_{x,h_k},e_{x,h_k})\in\cK}}
       V_{h_k}m_e(x,h_k)^p\le C(\mathcal P,e,\cK,p)\,.
 \end{equation}
\end{enumerate}
\end{proposition}

We first bound the integral of the truncation energy in Lemma~\ref{lem:scalarenergy}. Either the curvature of~$\phi$ or the variation of~$t-\phi$ in~$z$ gives a lower bound for the energy on a box in normalized coordinates. Lemmas~\ref{lem:scalarbox} and~\ref{lem:scalarsum} use this lower bound to estimate the contribution of each section.

Fix~$(\mathcal P,e)\in\cS\cup\cE_0$. Extend~$t$ to the boundary by~$t(s_\partial(z),z)=\phi(z)$. Since~$s_\partial\le b_0$, we have~$t-\phi-\sigma(s-b_0)\ge0$ at~$s=s_\partial(z)$ for every~$\sigma>0$.

To localize the truncation away from the boundary, choose a ball~$|z|<D_0$ containing the projection of~$\{x\in\partial X:\varrho(0,x)\le L\}$ and fix~$S_0>\max_{|z|\le D_0}b_0+2$. Take a smooth~$\chi\ge0$ vanishing near this projection with~$b_0+\chi>S_0$ near~$|z|=D_0$. For~$0<\eta<1$ set~$b_\eta=b_0+\eta+\chi$.

Let~$\mathcal P_j$ be smooth normalized transport problems converging to~$\mathcal P$. Write~$t_j(s,z)$ for the solution of~$(u_j)_t(t_j,z)=s$. We suppress the index~$j$ in~$a_0,c,W,Q$ from Lemmas~\ref{lem:mixed} and~\ref{lem:block}. On~$\{|z|<D_0,\ b_\eta(z)<s<S_0\}$ put
\begin{equation*}
 S=\min\{0,t_j-\phi-\sigma(s-b_\eta)\},\qquad G_\sigma=\{S<0\}\,.
\end{equation*}

\begin{lemma}\label{lem:scalarenergy}
There are constants~$\sigma_0,C>0$ independent of~$\eta$ such that for all~$j\ge j(\eta)$ and~$0<\sigma<\sigma_0$, the truncation~$S$ has compact support in the above region and
\begin{equation}\label{eq:Ssmall}
 \|S\|_\infty\le C\sigma^{1+\delta_1},\qquad
 \delta_1=\alpha/(1-\alpha)>0\,.
\end{equation}
The energy
\begin{equation}\label{eq:scalarE}
 \cE(\sigma)=\int\big(D_z S\cdot QD_z S+(-S) Q:D^2\phi\big)\dd s\dd z
\end{equation}
satisfies the uniform bound
\begin{equation*}
 \int_0^{\sigma_0/2}\sigma^{-p-2}\cE(\sigma)\dd\sigma\le C\,.
\end{equation*}
\end{lemma}

\begin{proof}
For fixed~$\eta$ the region has compact closure in~$\cD$. By part~(2) of Lemma~\ref{lem:slicemeasure}, $t_j-\phi\ge(t-\phi)/2>0$ there for large~$j$. Choose~$\sigma_0>0$ so that
\begin{equation*}
 2\sigma_0\max_{|z|\le D_0}(S_0-b_0(z))
 <\min_{|z|\le D_0}(t(S_0,z)-\phi(z))\,.
\end{equation*}
Then~$t_j-\phi-\sigma(s-b_\eta)>0$ at both ends of each vertical interval. Since~$b_\eta>S_0$ near~$|z|=D_0$, the support of~$S$ is compact in the region. The source points stay bounded independently of~$\eta$ by comparing the minimum of~$u(t,z)-st$ with its value at~$t=\phi(z)$ and using superlinear growth. Lemma~\ref{lem:compact} bounds the target points, and both bounds hold for~$\mathcal P_j$ for~$j\ge j(\eta)$. On~$G_\sigma$ we have~$t_j-\phi<\sigma(s-b_\eta)$, so H\"older continuity of the limiting map gives
\begin{equation*}
 s-b_\eta\le s-s_\partial(z)\le C(t-\phi)^\alpha\le C'\sigma^\alpha(s-b_\eta)^\alpha\,.
\end{equation*}
Thus~$s-b_\eta\le C\sigma^{\delta_1}$, which gives~\eqref{eq:Ssmall}.

By the Sobolev chain rule, $S_s=\mathbf 1_{G_\sigma}(a_0-\sigma)$. Hence~$\int_{G_\sigma}a_0=\sigma|G_\sigma|$ and~\eqref{eq:small} applies. Integrating by parts in~$s$ and then in~$z$, we obtain from~\eqref{eq:block}
\begin{align*}
 \int_{G_\sigma}(a_0-\sigma)(c-\sigma)
 &= -\int S c_s=-\int D_z S\cdot QD_z t_j\\
 &=-\int D_z S\cdot QD_z S+\int S\, Q:D_z^2(\phi-\sigma b_\eta)\\
 &=-\cE(\sigma)-\sigma\int S\,Q:D^2\chi\,.
\end{align*}
We used~$D_z t_j=D_z S+D_z(\phi-\sigma b_\eta)$ on~$G_\sigma$ and the divergence-free columns of~$Q$ in the second line. The last line follows since~$b_0$ is affine. Choose~$1<q<p$ with~$q+\delta_1>p$. By~\eqref{eq:block}, \eqref{eq:small} and~\eqref{eq:Ssmall},
\begin{equation*}
 \sigma\left|\int S\,Q:D^2\chi\right|
 \le C\sigma\|S\|_\infty\int_{G_\sigma}\tr Q\le C_q\sigma^{q+1+\delta_1}\,.
\end{equation*}
Since~$Q,D^2\phi\ge0$, both terms in~\eqref{eq:scalarE} are nonnegative. Also~$G_\sigma$ increases with~$\sigma$ and~$-(a_0-\sigma)(c-\sigma)\le\mathcal T_\sigma(a_0,c)$. Thus Lemma~\ref{lem:ode} gives~\eqref{eq:energy} with~$\rho=1$ and~$\delta=q+\delta_1-p$.
\end{proof}

We next localize~\eqref{eq:scalarE} to a box~$U$ in normalized coordinates. Omitting tildes, write~$\cE_U(\sigma,\tau)$ for the integral over~$U$ with
\begin{equation}\label{eq:normalizedS}
 S=\min\{0,t_j-\phi-\sigma(s-b_0-\tau)\},\qquad \tau\ge0\,.
\end{equation}
We use the same affine change of variables for~$\mathcal P$ and its smooth approximations. Thus~$\phi,b_0$ are computed from~$\mathcal P_{x,h}$ and~$t_j$ from the transformed potential~$u_j$. When varying~$e$ locally, we choose orthonormal frames depending continuously on~$e$.

\begin{lemma}\label{lem:scalarbox}
Suppose that~$(\mathcal P,e)\in\cE_0$, or that~$(\mathcal P,e)\in\cS$ and~$W_k(\mathcal P,e)\ge1/2$ for every~$k\ge1$. There are a relative neighborhood~$\mathcal V$ of~$(\mathcal P,e)$ in~$\cE_0$ or~$\cS$, respectively, an open box~$U$ and constants~$R,\delta,K,\tau_0,c_1>0$ such that throughout~$\mathcal V$,
\begin{equation*}
 s>b_0(z)+\tau_0\,,\qquad (t(s,z),z)\in U_{R,\delta}(X)\qquad\text{on }\overline U\,.
\end{equation*}
For each element of~$\mathcal V$ and all sufficiently large~$j$,
\begin{equation*}
 \cE_U(\sigma,\tau)\ge c_1\qquad\text{for }K\le\sigma\le2K\,,\quad 0\le\tau\le\tau_0\,.
\end{equation*}
\end{lemma}

\begin{proof}
\emph{Step 1: A lower bound for~$Q$}. Let~$U$ be any box with compact closure in~$\{s>b_0(z)\}$. By part~(2) of Lemma~\ref{lem:slicemeasure} and local convergence of the domains, the first assertion holds on a neighborhood with~$2\tau_0$ in place of~$\tau_0$ for some~$R,\delta,\tau_0>0$. Choose~$K$ with~$K\tau_0>2+\sup_U(t-\phi)$ at~$(\mathcal P,e)$. The fixed change~\eqref{eq:aff} preserves local uniform convergence of~$t_j$ for each section. After shrinking the neighborhood, for each of its elements we have~$t_j-\phi\le K\tau_0-1$ on~$U$ for all sufficiently large~$j$. Hence~$S\le-1$ in the stated range.

Fix~$1<q<p$. We check~\eqref{eq:q} for the smooth potentials~$u_j$ in the fixed coordinates of a normalization at~$x,h$. Choose boundary points~$x_j\to x$ of the approximating domains and matrices~$A_j=A_j(x_j,h)\to A$ as in the proof of Lemma~\ref{lem:compact}. Let~$X_j$ be the source of~$u_j$ in the fixed coordinates and~$\hat u_j$ the potential normalized instead at~$x_j,h$. Since
\begin{equation*}
 x+A\xi=x_j+A_j(q_j+C_j\xi),\quad q_j=A_j^{-1}(x-x_j)\to0,\quad C_j=A_j^{-1}A\to I\,,
\end{equation*}
we have~$D^2u_j(\xi)=C_j^tD^2\hat u_j(q_j+C_j\xi)C_j$. For large~$j$, $\|C_j\|\le2$ and~$|\det C_j|=1$. Thus~\eqref{eq:q} for~$\hat u_j$ bounds the integral of~$\|D^2u_j\|^q$ on~$B_R\cap X_j$ by~$4^q C_{2R+1,q}$. Only the choice of~$j$ depends on the section.

For~$M_0>1$ let~$N$ be the part of~$U$ where~$\|D^2u_j\|>M_0$ at the corresponding source point. Enlarging~$R$ to include these points, we obtain by~\eqref{eq:change}
\[
 |N|\le\int_{B_R\cap X_j\cap\{\|D^2u_j\|>M_0\}}\|D^2u_j\|\dd x
 \le C_q M_0^{1-q}\,.
\]
On~$U\setminus N$, the determinant bounds and Lemma~\ref{lem:block} give
\[
 c\ge\frac{\la}{\Lambda M_0},\qquad W\le M_0 I,\qquad Q=cW^{-1}\ge\frac{\la}{\Lambda M_0^2}I\,.
\]

\smallskip
\noindent\emph{Step 2: Curved boundary}. If~$D^2\phi\ne0$, then~$\tr D^2\phi\ge\kappa_0>0$ in a neighborhood of~$(\mathcal P,e)$. Take any such box and choose~$M_0$ with~$|N|\le |U|/2$. Since~$-S\ge1$,
\begin{equation*}
 \cE_U(\sigma,\tau)\ge\int_U(-S)Q:D^2\phi\ge\frac{\la\kappa_0}{2\Lambda M_0^2}|U|\,.
\end{equation*}

\smallskip
\noindent\emph{Step 3: Flat boundary}. If~$D^2\phi=0$, then~$B=0$ since~$Be=0$. This excludes~$\cE_0$, where~$Bb\ne0$. Thus~$(\mathcal P,e)\in\cS$ and~$\cD=(0,\infty)\times\R^{n-1}$. We claim that~$D_z(t-\phi)\ne0$ in distributions. Otherwise~$t-\phi$ depends only on~$s$ by continuity. Integrating~$w_s=-t$ gives
\[
 D_z w(s_2,z)=D_z w(s_1,z)-(s_2-s_1)D\phi\qquad(s_1,s_2>0)\,.
\]
Since~$\phi$ is affine, the two gradient images differ by a translation. For~$s_1,s_2$ in the full measure set of part~(1) of Lemma~\ref{lem:slicemeasure} and every bounded Borel set~$E\subset\R^{n-1}$,
\[
 \int_E c(s_2,z)\dd z=|D_z w(s_2,E)|
 =|D_z w(s_1,E)|=\int_E c(s_1,z)\dd z\,.
\]
We obtain~\eqref{eq:rigid}. Since~$\phi$ is affine, we can take~$t_0=\phi(z)$ in Lemma~\ref{lem:constantdensity}. This gives~\eqref{eq:series}, contrary to the lower bound on~$W_k(\mathcal P,e)$.

Choose~$\psi\in C_c^\infty(\cD,\R^{n-1})$ with~$|\int(t-\phi)\diver_z\psi|\ge4d_1>0$ and take a box~$U$ containing its support as in Step~1. Since~$b_0=0$ throughout~$\cS$ and~$S<0$ on~$U$, local uniform convergence gives, after shrinking~$\mathcal V$ and taking~$j$ sufficiently large,
\[
 \left|\int_U D_z S\cdot\psi\right|
 =\left|\int_U(t_j-\phi)\diver_z\psi\right|\ge 2d_1\,.
\]
Using the formula for~$D_z t_j$ in Lemma~\ref{lem:block} and~\eqref{eq:change} on~$N$, we obtain
\[
 \int_N |D_z S|\dd s\dd z
 \le C|N|+\int_{B_R\cap X_j\cap\{\|D^2u_j\|>M_0\}}\|D^2u_j\|\dd x
 \le C_q M_0^{1-q}\,.
\]
Choose~$M_0$ with~$C_qM_0^{1-q}\|\psi\|_\infty\le d_1$. By Step~1 and Cauchy--Schwarz,
\begin{equation*}
 \cE_U(\sigma,\tau)\ge\frac{\la}{\Lambda M_0^2\|\psi\|_2^2}
 \left|\int_{U\setminus N}D_z S\cdot\psi\right|^2
 \ge\frac{\la d_1^2}{\Lambda M_0^2\|\psi\|_2^2}\,.\qedhere
\end{equation*}
\end{proof}

We now apply the lower bound on~$U$ to each section whose normalization belongs to~$\mathcal V$. Integration in~$\sigma$ gives precisely the factor~$V_hm_e(x,h)^p$.

\begin{lemma}\label{lem:scalarsum}
Fix~$(\mathcal P,e)$ in one of the sets~$\cS,\cE_0$ and let~$\mathcal V$ be any neighborhood in that set given by Lemma~\ref{lem:scalarbox}. Then~\eqref{eq:transsum} holds with~$\mathcal V$ in place of~$\cK$ and a constant depending on~$\mathcal P,e,\mathcal V$ and~$p$.
\end{lemma}

\begin{proof}
\emph{Step 1: Localization}. Let~$U,K,\tau_0$ be as in Lemma~\ref{lem:scalarbox} and take~$\sigma_0$ from Lemma~\ref{lem:scalarenergy} for~$(\mathcal P,e)$. Write~$m=m_e(x,h)$. For every fixed~$D>0$, \eqref{eq:one} gives
\begin{equation*}
 \sum_{k\ge1}\sum_{\substack{x\in E_k\\m\le D}} V_hm^p
 \le D^{p-1}\sum_{k\ge1}\sum_x V_h M(x,h)
 \le C D^{p-1}\sum_{k\ge1}\beta^{k\omega}<\infty\,.
\end{equation*}
We may therefore assume~$2K/m<\sigma_0/2$ and omit finitely many initial heights by Lemma~\ref{lem:overlap}.

For each remaining center~$x=(t_0,z_0)$ with~$(\mathcal P_{x,h},e_{x,h})\in\mathcal V$, let~$U_{x,h}$ be the image of~$U$ under~\eqref{eq:aff}. Since~$R_h=|J^te|$, \eqref{eq:shrink} gives on~$U_{x,h}$
\begin{equation*}
 |z-z_0|+|s-s_\partial(z_0)|\le C(\|A_\perp\|+R_h)\le Ch^\theta\,.
\end{equation*}
Thus~$\chi=0$ and~$s<S_0$ for small~$h$.

For any finite collection~$\mathcal I$ of these centers and heights choose~$0<\eta<1$ so that~$\eta/R_h\le\tau_0$ for all of them. By~\eqref{eq:twodiff},
\begin{equation*}
 s-b_\eta(z)=R_h\big(\tilde s-\tilde b_0(\tilde z)-\eta/R_h\big)>0
 \qquad\text{on }U_{x,h}\,.
\end{equation*}
Choose one~$j$ large enough for Lemmas~\ref{lem:scalarenergy} and~\ref{lem:scalarbox} to apply throughout~$\mathcal I$.

\smallskip
\noindent\emph{Step 2: Scaling and summation}. Write~$\cE_{x,h}$ for the integral in~\eqref{eq:scalarE} restricted to~$U_{x,h}$. By~\eqref{eq:twodiff}, $S=\ell\widetilde S$ with~$\widetilde S$ given by~\eqref{eq:normalizedS} at~$\tilde\sigma=m\sigma$ and~$\tau=\eta/R_h$. At fixed~$s$, \eqref{eq:aff} gives~$W=hA_\perp^{-t}\widetilde W A_\perp^{-1}$. Since~$c=m^{-1}\tilde c$ and~$Q=cW^{-1}$,
\begin{equation*}
 Q=m^{-1}h^{-1}A_\perp\widetilde QA_\perp^t,\qquad
 D^2\phi=\ell A_\perp^{-t}D^2\tilde\phi\,A_\perp^{-1}\,.
\end{equation*}
Using~$D_zS=\ell A_\perp^{-t}D_{\tilde z}\widetilde S$ and~$\ell^2/(mh)=m^{-2}$, we obtain
\begin{align*}
 D_zS\cdot QD_zS
 &=m^{-2}D_{\tilde z}\widetilde S\cdot\widetilde QD_{\tilde z}\widetilde S\,,\\
 (-S)Q:D^2\phi
 &=m^{-2}(-\widetilde S)\widetilde Q:D^2\tilde\phi\,.
\end{align*}
Writing~$\widetilde{\cE}_U$ for the normalized energy in Lemma~\ref{lem:scalarbox} and using~$\dd s\dd z=V_hm\dd\tilde s\dd\tilde z$ from Lemma~\ref{lem:mixedscale}, we get
\begin{equation*}
 \cE_{x,h}(\sigma)=\frac{V_h}{m}\widetilde{\cE}_U(m\sigma,\eta/R_h)\,.
\end{equation*}
Changing variables and using Lemma~\ref{lem:scalarbox}, we obtain
\begin{equation*}
 \int_{K/m}^{2K/m}\sigma^{-p-2}\cE_{x,h}(\sigma)\dd\sigma
 =V_hm^p\int_K^{2K}\tilde\sigma^{-p-2}\widetilde{\cE}_U(\tilde\sigma,\eta/R_h)\dd\tilde\sigma
 \ge c' V_hm^p\,.
\end{equation*}

By Lemma~\ref{lem:scalarbox}, the inverse map~$(s,z)\mapsto(t(s,z),z)$ for~$\mathcal P$ sends each~$U_{x,h}$ into~\eqref{eq:cores}. Hence~$\sum_{\mathcal I}\mathbf 1_{U_{x,h}}\le C$ by Lemma~\ref{lem:overlap}. Nonnegativity and Lemma~\ref{lem:scalarenergy} yield
\begin{align*}
 c'\sum_{\mathcal I} V_hm^p
 &\le \int_0^{\sigma_0/2}\sigma^{-p-2}\sum_{\mathcal I}\cE_{x,h}(\sigma)\dd\sigma\\
 &\le C\int_0^{\sigma_0/2}\sigma^{-p-2}\cE(\sigma)\dd\sigma\le C'\,.
\end{align*}
This bound is independent of~$\mathcal I$.
\end{proof}

\begin{proof}[Proof of Proposition~\ref{prop:trans}]
For part~(2), cover~$\cK$ by finitely many neighborhoods from Lemma~\ref{lem:scalarbox}. Adding the estimates of Lemma~\ref{lem:scalarsum} gives~\eqref{eq:transsum}.

For part~(1), first note that~$\cS$ is compact. Indeed, a limit with~$a\cdot b=0$ would satisfy~$Bb=0$, so~$\partial X$ would contain the line through the origin parallel to~$b$, contrary to the observation after Lemma~\ref{lem:compact}.

By Definition~\ref{def:good}, a point of~$\cS$ outside~$\bigcup_{N\ge1}\mathcal U_N$ satisfies~$W_k\ge1/2$ for every~$k$. At each such point Lemma~\ref{lem:scalarbox} gives a neighborhood~$\mathcal V$. Together with the open sets~$\mathcal U_N$, these neighborhoods cover~$\cS$. Take a finite subcover. Since the sets~$\mathcal U_N$ increase with~$N$, finitely many of the neighborhoods~$\mathcal V$ cover~$\cS\setminus\mathcal U_N$ for some~$N$.

Fix~$(\mathcal P,e)\in\cS$. By~\eqref{eq:rec}, $(\mathcal P_{x,h},e_{x,h})\in\cS$. Thus each term in~\eqref{eq:restricted} occurs in the sum of Lemma~\ref{lem:scalarsum} for at least one of the selected neighborhoods. Adding these finitely many bounds proves~\eqref{eq:restricted}. Lemma~\ref{lem:tree} gives~\eqref{eq:series}, hence~$W_j(\mathcal P,e)<1/2$ for some~$j$.
\end{proof}

\section{Directions tangent to the source boundary}\label{sec:cyl}

To prove~\eqref{eq:series} for all unit vectors in~$\ker B$, it suffices to consider a basis, as we show in Proposition~\ref{prop:ker}. We can choose the basis so that at most one vector is transverse to~$\partial X$ at the origin. We now treat the remaining directions.

\begin{proposition}\leavevmode\label{prop:cylinder}
Let~$\mathcal P=(X,Y,u,v,0)\in\cF_0$ and let~$e$ be a unit vector satisfying
\begin{equation}\label{eq:cylinder}
 Be=0,\qquad a\cdot e=0\,,
\end{equation}
where~$a,B$ are as in~\eqref{eq:model}. Then~$W_j(\mathcal P,e)<1/2$ for some~$j\ge1$, with~$W_j$ as in Definition~\ref{def:good}.
\end{proposition}

Fix~$\mathcal P$ and~$e$ as in Proposition~\ref{prop:cylinder}. By~\eqref{eq:cylinder} the defining polynomial of~$X$ is constant along lines parallel to~$e$. Thus in the coordinates~$x=(t,z)$ of Section~\ref{subsec:mixed},
\[
 X=\R\times Z,\qquad Z=\{z\in e^\perp:a\cdot z>\tfrac12 z^tBz\}\,.
\]
Superlinear growth of~$u$ on each such line gives~$\cD=\R\times Z$. There is no boundary graph~$t=\phi(z)$ on which to make the truncation of Section~\ref{sec:scalar} vanish.

If~$\partial_s c=0$, Lemma~\ref{lem:constantdensity} with~$t_0=0$ gives~\eqref{eq:series}. If~$\partial_s c\ne0$, we compare the transport maps on neighboring slices. Their variation gives a lower bound for the integral in~\eqref{eq:gapenergy} after normalization. We use this bound to prove~\eqref{eq:restricted} and then apply Lemma~\ref{lem:tree}.

\subsection{Transport with an upper bound on the target density}

For~$s\in\R$ let~$P_s=\{\pi:(s,\pi)\in Y\}$. By~\eqref{eq:mixed}, the slice potentials on~$Z$ and~$P_s$ are
\begin{equation*}
 w_s^0(z)=w(s,z)=\min_{t\in\R}\{u(t,z)-st\},\qquad v_s^0(\pi)=v(s,\pi)\,.
\end{equation*}
We write~$\partial_s$ for differentiation in~$s$ to distinguish it from the slice notation. For each~$s$ the transverse gradients
\begin{equation}\label{eq:slices}
 z\longmapsto D_z w(s,z),\qquad \pi\longmapsto D_\pi v(s,\pi)
\end{equation}
are inverse homeomorphisms between~$\overline Z$ and~$\overline P_s$. Lemma~\ref{lem:slicemeasure} gives this on the open slices. We verify the extension to the boundary.

Since~$u_t(\cdot,z)$ takes every real value for fixed~$z\in Z$, the projection of~$Y$ on the first axis is~$\R$. At any~$(s,\pi)\in\partial Y$ the transverse component of~$b-\Gamma(s,\pi)$ cannot vanish, since otherwise~$\{s=\mathrm{const}\}$ would support~$Y$. Thus every nonempty slice boundary is smooth and~$\overline P_s$ is the corresponding slice of~$\overline Y$.

For~$z\in\partial Z$, strict monotonicity and superlinear growth still give a unique solution of~$u_t(t,z)=s$. Bracketing this solution gives continuity of~$t(s,z)$ up to the boundary. By Lemma~\ref{lem:compact}, both maps in~\eqref{eq:slices} extend continuously to the closed slices, where their compositions remain the identity.

The slice potentials~$w_s^0,v_s^0$ are conjugate on their respective closed domains. In fact their Fenchel gap
\begin{equation}\label{eq:gap}
 F_s(z,\pi)=w(s,z)+v(s,\pi)-z\cdot\pi\ge0
\end{equation}
equals~$u(t,z)+v(s,\pi)-st-z\cdot\pi$ for~$t=t(s,z)$. By strict convexity, $F_s(z,\pi)=0$ if and only if~$\pi=D_z w(s,z)$, also for~$z\in\partial Z$.

Both the source density~$c(s,\cdot)$ on~$Z$ and the target~$P_s$ may vary with~$s$. To compare neighboring slices, we prescribe the same source density on each. Fix a bounded closed interval of~$s$ and a nonzero~$\rho\in C_c(\overline Z)$ with~$\rho\ge0$. For small~$\sigma>0$ put~$q_\sigma=\sigma\rho$.

By part~(1) of Lemma~\ref{lem:slicemeasure}, $D_z w(s,\cdot)$ pushes~$c(s,z)\dd z$ to Lebesgue measure on~$P_s$ for almost every~$s$. Since this map is one-to-one,
\begin{equation*}
 \big(D_z w(s,\cdot)\big)_\#(q_\sigma\dd z)\le\mathbf 1_{P_s}\dd\pi
 \quad\Longleftrightarrow\quad q_\sigma\le c(s,\cdot)\quad\text{a.e. on }Z\,.
\end{equation*}
If~$q_\sigma>c(s,\cdot)$ on a set of positive measure, the constraint forces some mass off the graph where~$F_s$ vanishes. We therefore consider the minimum
\begin{equation}\label{eq:slicemin}
 D_\sigma(s)=\min_{\Pi_\#(q_\sigma dz)\le\mathbf 1_{P_s}d\pi}
       \int_Z q_\sigma(z)F_s(z,\Pi(z))\dd z\,.
\end{equation}
Here~$\Pi$ ranges over measurable maps from~$Z$ to~$\overline P_s$. Denote the minimizing map by~$\Pi^\sigma_s$.

The common source measure lets us average the minimizing maps on neighboring slices pointwise. In Section~\ref{subsec:midpoint} we show that the midpoint is admissible on the middle slice. Testing with this map gives two nonnegative Fenchel gaps. Lemma~\ref{lem:capenergy} bounds their weighted integral. When~$\partial_s c\ne0$, Lemma~\ref{lem:detect} gives a local lower bound with suitable cutoffs.

In the partial transport problem of Caffarelli and McCann~\cite{CM} and Figalli~\cite{FP}, both marginals have prescribed upper bounds. Here we transport the full mass of~$q_\sigma\dd z$, so the first marginal is fixed. By~\eqref{eq:gap},
\[
 F_s(z,\pi)=\tfrac12|z-\pi|^2+w(s,z)-\tfrac12|z|^2+v(s,\pi)-\tfrac12|\pi|^2\,.
\]
The first marginal fixes the integral of~$w(s,z)-|z|^2/2$. The integral of~$v(s,\pi)-|\pi|^2/2$ may vary with the second marginal.

For sufficiently small~$\sigma$, the solution of the transverse obstacle problem of Liu and Lu~\cite{LL} agrees with the obstacle near the boundary of a fixed ball. This gives equality of the masses on the noncontact set. Here~$\supp\rho$ may meet~$\partial Z$. To compare the masses we use the region where the optimal target density equals one.

For a minimizer~$\Pi_s^\sigma$ of~\eqref{eq:slicemin}, let~$\gamma$ be the induced plan with marginals~$\gamma_1,\gamma_2$. Denote by~$\nu$ the image of~$\gamma_2$ under the inverse map in~\eqref{eq:slices}. Thus
\begin{equation}\label{eq:sliceplan}
 \gamma=(\mathrm{id},\Pi_s^\sigma)_\#(q_\sigma\dd z),\qquad
 \gamma_2=(\Pi_s^\sigma)_\#(q_\sigma\dd z),\qquad
 \nu=(D_\pi v_s^0)_\#\gamma_2\,.
\end{equation}
These measures depend on~$s,\sigma$. We write~$\nu(s)$ when varying~$s$ at fixed~$\sigma$.

For fixed~$s,\sigma$ we seek continuous nonnegative functions~$k$ on~$\overline Z$ and~$H$ on~$\overline P_s$ with bounded supports satisfying the dual identities
\begin{align}
 k(z)&=\min_{\pi\in\overline P_s}(F_s(z,\pi)+H(\pi)),\nonumber\\
 H(\pi)&=\max\{0,\max_{z\in\supp\rho}(k(z)-F_s(z,\pi))\},\label{eq:dual}\\
 D_\sigma(s)&=\int q_\sigma k\dd z-\int_{P_s} H\dd\pi\,.\nonumber
\end{align}
Given such~$k,H$, set
\begin{equation}\label{eq:positivity}
 \psi=w_s^0-k,\qquad G_\sigma(s)=\{z\in Z:k(z)>0\}\,.
\end{equation}

\begin{lemma}\leavevmode\label{lem:dual}
For~$\sigma>0$ sufficiently small, the minimum in~\eqref{eq:slicemin} is attained by a unique map up to~$q_\sigma dz$-null sets. There exist~$k,H$ satisfying~\eqref{eq:dual}, and~$\gamma_2=\dd\pi$ on~$\{H>0\}$. The function~$\psi$ in~\eqref{eq:positivity} is convex and its Alexandrov measure dominates~$q_\sigma\dd z$. The sets~$G_\sigma(s)$ increase with~$\sigma$. For almost every~$s$, the measure~$\nu$ in~\eqref{eq:sliceplan} satisfies
\begin{equation}\label{eq:nu}
 \nu=\mathbf 1_{G_\sigma(s)}c\dd z+\mathbf 1_{Z\setminus G_\sigma(s)}q_\sigma\dd z,\qquad
 \int_{G_\sigma(s)} c\dd z=\int_{G_\sigma(s)}q_\sigma\dd z\,.
\end{equation}
The supports of~$k$ and~$H$ lie in a fixed ball for~$s$ in the chosen interval and~$\sigma$ sufficiently small.
\end{lemma}

\begin{proof}
We first solve the problem on bounded target sets. A uniform bound on the support of the optimal target measure then allows us to remove this restriction.

\smallskip
\noindent\emph{Step 1: Duality and comparison}.
Fix~$s$ and restrict the target to~$P_s^D=\overline P_s\cap\overline B_D$. By openness of~$Y$, each slice contains a ball which persists for nearby parameters. A finite cover of the interval gives~$R$ with
\[
 0<2\sigma\int_Z\rho\dd z<\inf_s|P_s\cap B_R|
\]
for all sufficiently small~$\sigma$. Take~$D>R$ and~$\sigma<1/2$.

To apply the results of Candau-Tilh, Goldman and Merlet~\cite{CGM}, take the disjoint union of~$\supp\rho$ and~$P_s^D$. On it define the reference measure~$\omega$, the first marginal density~$f_\sigma$ and the cost~$C_D$ by
\[
 \omega=\rho\dd z\oplus d\pi,\qquad
 f_\sigma=\sigma\mathbf 1_{\supp\rho},\qquad
 C_D=\begin{cases}
 F_s&\text{on }\supp\rho\times P_s^D,\\
 L_D&\text{elsewhere},
 \end{cases}
\]
where~$L_D>\max_{\supp\rho\times P_s^D}F_s$. The space is compact and the cost is continuous. Since~$\sigma<1/2$, the first marginal has less than half the reference mass.

Their duality and comparison results give an optimal plan~$\gamma$ with~$\gamma_1=f_\sigma\omega$ and~$\gamma_2\le(1-f_\sigma)\omega$, and a maximal target potential~$\Psi$ nonincreasing in~$\sigma$. The corresponding dual potentials~$\Phi,\Psi$ satisfy
\[
 \Phi(x)=\min_y\big(C_D(x,y)-\Psi(y)\big),\qquad
 \Psi(y)=\min\big\{0,\min_x\big(C_D(x,y)-\Phi(x)\big)\big\}\,.
\]
By contact and saturation~\cite{CGM}, $\Phi+\Psi=C_D$ $\gamma$-a.e. and~$\gamma_2=(1-f_\sigma)\omega$ on~$\{\Psi<0\}$. Since~$\gamma_2(P_s\cap B_R)<|P_s\cap B_R|$, there is some~$\pi_0\in P_s\cap B_R$ with~$\Psi(\pi_0)=0$.

The formula for~$\Phi$ now gives
\[
 \Phi(z)\le F_s(z,\pi_0)<L_D\quad(z\in\supp\rho),\qquad
 \Phi=L_D\quad\text{on }P_s^D\,.
\]
The strict inequality excludes contact on~$\supp\rho\times\supp\rho$. On~$\supp\rho$ the formula for~$\Psi$ gives~$\Psi=\min\{0,L_D-\max\Phi\}=0$. Thus~$\gamma$ is concentrated on~$\supp\rho\times P_s^D$. Restricting~$\Phi,-\Psi$ to the two respective components gives~$k,H$ in~\eqref{eq:dual} for the truncated problem over plans. Both are nondecreasing in~$\sigma$, and
\[
 \gamma_2\big|_{\{H>0\}}=\mathbf 1_{\{H>0\}}d\pi,\qquad
 k(z)=F_s(z,\pi)+H(\pi)\quad\gamma\text{-a.e.}
\]

For~$z\in\supp\rho$ the point~$\pi_0$ and the growth bound in Lemma~\ref{lem:compact} give
\[
 k(z)\le F_s(z,\pi_0)\le C,\qquad
 F_s(z,\pi)\ge c|\pi|^l-C(1+|\pi|)\,.
\]
Hence~$H$ vanishes and contact is impossible outside a fixed ball independent of~$D,s,\sigma$. Choose~$D$ larger than its radius, extend~$H$ by zero and define~$k$ on~$\overline Z$ by~\eqref{eq:dual}. No new target point lowers the minimum on~$\supp\rho$. The extended potentials and the plan have equal costs, and monotonicity persists. Also,
\begin{equation}\label{eq:contact}
 0\le k(z)\le H(D_z w(s,z)),\qquad
 k(z)=0\ \Longleftrightarrow\ H(D_z w(s,z))=0\,,
\end{equation}
by attainment of the minimum and uniqueness of the zero of~$F_s(z,\cdot)$. The inverse map in~\eqref{eq:slices} is bounded on bounded sets uniformly on the interval, so~$k$ has uniformly bounded support.

\smallskip
\noindent\emph{Step 2: The optimal map and its inverse}.
By~\eqref{eq:dual},
\[
 \psi(z)=\sup_{\pi\in\overline P_s}
 \{z\cdot\pi-v_s^0(\pi)-H(\pi)\}\,.
\]
Hence~$\psi$ is convex and every optimal plan is concentrated on~$\pi\in\partial\psi(z)$. Since~$q_\sigma\dd z$ is absolutely continuous, all optimal plans coincide with the plan induced by~$\Pi^\sigma_s=D\psi$. For every compact~$E\subset Z$, the subgradient image~$\partial\psi(E)$ is compact by local boundedness and the closed graph property. Hence
\[
 \int_E q_\sigma\dd z=\gamma(E\times P_s)
 \le\gamma_2(\partial\psi(E))\le|\partial\psi(E)|\,.
\]
Inner regularity gives the asserted measure inequality on all Borel subsets of~$Z$.

The second line of~\eqref{eq:dual} expresses~$v_s^0+H$ as the maximum of~$v_s^0$ and a supremum of affine functions. It is convex. Since the second marginal~$\gamma_2$ is absolutely continuous, equality in the dual constraint gives
\[
 z=D_\pi v_s^0(\pi)+D_\pi H(\pi)
\]
for~$\gamma$-almost every~$(z,\pi)$. At differentiability points with~$H(\pi)=0$ we have~$D_\pi H(\pi)=0$, so~$z=D_\pi v_s^0(\pi)$. Hence~$F_s(z,\pi)=0$ and~$k(z)=0$. Conversely, $k(z)=0$ forces~$H(\pi)=0$ by~\eqref{eq:dual} and~$F_s\ge0$.

Thus~$\mathbf 1_{G_\sigma(s)}(z)=\mathbf 1_{\{H>0\}}(\pi)$ for~$\gamma$-almost every~$(z,\pi)$. Put~$\zeta=D_\pi v_s^0$. On~$\{H=0\}$ we have~$\zeta(\pi)=z$ for~$\gamma$-almost every~$(z,\pi)$. On~$\{H>0\}$ we have~$\gamma_2=\dd\pi$. By~\eqref{eq:contact} and part~(1) of Lemma~\ref{lem:slicemeasure}, for almost every~$s$ and every Borel set~$E\subset Z$,
\begin{align*}
 \nu(E)
 &=\int_{\{H>0\}}\mathbf 1_E(\zeta(\pi))\dd\pi
   +\int_{E\setminus G_\sigma(s)}q_\sigma\dd z\\
 &=\int_{E\cap G_\sigma(s)}c(s,z)\dd z
   +\int_{E\setminus G_\sigma(s)}q_\sigma\dd z\,.
\end{align*}
Taking~$E=Z$ proves the second assertion of~\eqref{eq:nu}.

\smallskip
\noindent\emph{Step 3: Uniqueness of the potentials}.
If~$H_1,H_2$ are two such potentials, the inverse formula on the same plan gives~$D_\pi H_1=D_\pi H_2$ almost everywhere for~$\gamma_2$. Both potentials vanish almost everywhere for~$d\pi-\gamma_2$ on~$P_s$, and so do their gradients. Thus~$D_\pi(H_1-H_2)=0$ almost everywhere on~$P_s$. Local Lipschitz continuity and convexity of the domain imply that the difference is constant. Since~$\gamma_2(P_s\cap B_R)<|P_s\cap B_R|$, this constant is zero. The first identity in~\eqref{eq:dual} determines~$k$.

\smallskip
\noindent\emph{Step 4: Dependence on the parameters}.
Let~$(s_i,\sigma_i)\to(s,\sigma)$ with~$\sigma>0$ and use the subscript~$i$ for the corresponding plans and potentials. Work with the common truncation~$D$ above. For~$\pi\in P_s^D$ and~$\pi'\in P_s\cap B_R$, every point~$(1-t)\pi+t\pi'$ with~$0<t\le1$ belongs to~$P_{s_i}\cap B_D$ for large~$i$. Conversely, any limit of points of~$P_{s_i}^D$ belongs to~$P_s^D$. Thus
\[
 P_{s_i}^D\longrightarrow P_s^D\quad\text{in Hausdorff distance},\qquad
 \mathbf 1_{P_{s_i}^D}\longrightarrow\mathbf 1_{P_s^D}\quad\text{in }L^1
\]
since the limiting boundary is null.

The first two identities in~\eqref{eq:dual} give uniform moduli of continuity on bounded sets from those of~$F_{s_i}$. Pass to a subsequence with~$\gamma_i\rightharpoonup\bar\gamma$ and~$k_i,H_i$ converging locally uniformly on their domains to~$\bar k,\bar H$. Testing the marginal constraints against nonnegative continuous functions gives
\[
 \bar\gamma_1=q_\sigma\dd z,\qquad
 \bar\gamma_2\le\mathbf 1_{P_s}d\pi\,.
\]
For bounded~$z$, compare with a point of~$P_{s_i}\cap B_R$. Superlinear growth then bounds all minimizers in~\eqref{eq:dual} uniformly in~$i$. Thus both identities pass to the limit, and
\[
 \int F_s\dd\bar\gamma=\lim_i\int F_{s_i}\dd\gamma_i
 =\int_Z q_\sigma\bar k\dd z-\int_{P_s}\bar H\dd\pi\,.
\]
Thus the limits are optimal. Uniqueness gives convergence of the full sequence.

Difference quotients of~$\psi$ give jointly measurable representatives of the maps. Being gradients of convex functions, the maps are quadratic optimal transports to their second marginals by~\cite{V03}. For fixed~$\sigma$, normalize to unit mass. The source is fixed and absolutely continuous, so weak continuity of the second marginals gives continuity of the maps in measure by~\cite{V}.
\end{proof}

As in~\cite{LL}, we need an estimate for~$\max H$ of order~$\sigma^{(1+\alpha)/(1-\alpha)}$. Here the maximum may lie on the boundary. We use~$\gamma,\gamma_2$ from~\eqref{eq:sliceplan}. We compare the volume of the region where the target density is one with the mass available in the corresponding source section.

\begin{lemma}\label{lem:height}
There are constants~$\delta_2,\delta_3>0$ such that
\begin{equation}\label{eq:height}
 B_*:=\max H=\max k\le C\sigma^{1+\delta_2},\qquad
 \|D_\pi H\|_\infty\le C\sigma^{\delta_3}\,.
\end{equation}
\end{lemma}

\begin{proof}
By~\eqref{eq:dual} and~\eqref{eq:contact}, $\max H\le\max_{\supp\rho}k\le\max k\le\max H$. If~$B_*=0$, both estimates hold. Otherwise choose~$z_*\in\supp\rho$ with~$k(z_*)=B_*$ and put~$\pi_*=D_z w(s,z_*)$. Then
\begin{equation*}
 H(\pi)\ge B_*-F_s(z_*,\pi)\,.
\end{equation*}
Suppose~$B_*\ge b_1>0$ along a sequence~$\sigma\downarrow0$. Pass to a limit~$(\bar s,\bar z,\bar\pi)$ of~$(s,z_*,\pi_*)$. Since~$F_{\bar s}(\bar z,\bar\pi)=0$ and~$\bar\pi\in\overline P_{\bar s}$, there is an open ball~$U$ with~$\overline U\subset P_{\bar s}$ on whose closure~$F_{\bar s}(\bar z,\cdot)<b_1/2$. Eventually~$U\subset P_s$ and~$H>0$ on~$U$. Since~$\gamma_2=\dd\pi$ on~$\{H>0\}$, we obtain
\[
 0<|U|\le|\{H>0\}\cap P_s|\le \sigma\int_Z\rho\dd z\longrightarrow0\,.
\]
Thus~$B_*\to0$ uniformly in~$s$.

\smallskip
\noindent\emph{Step 1: Volume of the central slice}. Put~$x_*=(t(s,z_*),z_*)$ and~$y_*=(s,\pi_*)$. Normalize at~$x_*$ at height~$h=B_*$, using~\eqref{eq:tri}. We claim that
\begin{equation}\label{eq:slicevol}
 |\{\pi\in P_s:F_s(z_*,\pi)<h/2\}|\ge c\,V_h/R_h\,.
\end{equation}
The set on the left is the central slice of the dual section of height~$h/2$. The volume and diameter bounds at height one in the proof of Lemma~\ref{lem:compact} use~\eqref{eq:vol} and~\eqref{eq:cross} at arbitrary centers. Thus they apply here even if~$x_*$ is interior. In normalized coordinates the dual section of height~$1/2$ contains a ball of fixed radius and lies in a fixed ball.

To bound the central slice we find points on both sides of it. The normalized source contains in its closure the entire line through~$0$ in direction~$e'$. Choose~$R$ larger than the uniform radius of the normalized source section of height one. By continuity there exist~$0<r_\pm<R$ with~$\tu(\pm r_\pm e')=1/(4L_0)$. If~$\ty_\pm$ are the corresponding images, then~\eqref{eq:ray} gives
\[
 \frac{l}{4L_0}\le (\pm r_\pm e')\cdot\ty_\pm\le\frac14\,.
\]
Thus~$\ty_\pm$ lie in the closure of the dual section of height~$1/4$ and~$\pm e'\cdot\ty_\pm\ge l/(4L_0R)$. Let~$B_r(w)$ be the interior ball in the dual section of height~$1/2$. Choose the sign so that~$(e'\cdot\ty_\pm)(e'\cdot w)\le0$ and put
\[
 \tau=\frac{|e'\cdot\ty_\pm|}{|e'\cdot\ty_\pm|+|e'\cdot w|}\ge c>0\,.
\]
By convexity the disk
\[
 (1-\tau)\ty_\pm+\tau\big(w+(B_r\cap(e')^\perp)\big)
\]
lies in the section and in~$(e')^\perp$. Its radius is at least~$cr$. The transverse target Jacobian is~$V_h/R_h$ by Lemma~\ref{lem:mixedscale}, which gives~\eqref{eq:slicevol}.

\smallskip
\noindent\emph{Step 2: Comparison of masses}. On the slice in~\eqref{eq:slicevol}, $H\ge h/2$, so~$\gamma_2=\dd\pi$ there. For~$\gamma$-almost every~$(z,\pi)$ we have~$F_s(z,\pi)=k(z)-H(\pi)\le h$. For~$x=(t(s,z),z)$ and~$y=(s,\pi)$ we have
\[
 F_s(z,\pi)=w_{Dv(y)}(x),\qquad F_s(z_*,\pi)=w_{Dv(y)}(x_*)\,.
\]
Consequently
\[
 \varrho(x,x_*)\le K_0\big(\varrho(x,Dv(y))+\varrho(Dv(y),x_*)\big)
 \le C\big(F_s(z,\pi)+F_s(z_*,\pi)\big)\le Ch\,.
\]
By~\eqref{eq:ray} the normalized source points lie in a fixed ball. By~\eqref{eq:tri} their transverse projections belong to~$z_*+A_\perp B_C$, with~$|\det A_\perp|=V_h/\ell$. Since~$q_\sigma\le C\sigma$, comparing the source mass on this set with the volume in~\eqref{eq:slicevol} gives
\begin{equation*}
 c V_h/R_h\le C\sigma V_h/\ell,\qquad
 \sigma\ge c\ell^2/h\,.
\end{equation*}
In the original coordinates the two points on the line through~$x_*$ are~$x_\pm=x_*\pm r_\pm\ell e$. The preceding lower bound for~$(\pm r_\pm e')\cdot\ty_\pm$ and the H\"older estimate give
\[
 \frac{hl}{4L_0}\le \varrho(x_*,x_\pm)
 \le C|x_\pm-x_*|^{1+\alpha}\le C'\ell^{1+\alpha}\,.
\]
Hence~$\sigma\ge c\ell^2/h\ge c'h^{(1-\alpha)/(1+\alpha)}$, as required.

For almost every~$\pi$ with~$H(\pi)>0$ the inverse formula gives~$D_\pi H=z-D_\pi v_s^0(\pi)$ for the inverse image~$z$ under~$\Pi_s^\sigma$, with~$F_s(z,\pi)\le B_*$. By~\eqref{eq:shrink} this difference has norm at most~$CB_*^\theta$. On~$\{H=0\}$ the derivative vanishes almost everywhere. Thus we can take
\[
 \delta_2=\frac{2\alpha}{1-\alpha},\qquad
 \delta_3=\frac{\theta(1+\alpha)}{1-\alpha}\,.\qedhere
\]
\end{proof}

\subsection{The transverse cutoff}

By~\eqref{eq:nu} the integral of~$q_\sigma-c$ over~$G_\sigma(s)$ vanishes. Multiplication by~$\rho$ may destroy this cancellation. We choose~$\rho$ so that the boundary term produced by integration by parts controls the resulting error.

Fix~$s_*$ and a bounded portion of~$\overline Z$ on which~$\rho$ is to be positive. We will choose a closed interval~$I$ about~$s_*$ and a smooth function~$\vartheta$ of~$z$ with bounded derivatives, negative outside a compact set, such that for~$s\in I$,
\begin{equation}\label{eq:rho}
 \rho=(\vartheta_+)^N,\quad
 D\vartheta(D_\pi v(s,\pi))\cdot\nu_s(\pi)\le-d_*<0
 \quad\text{if }\pi\in\partial P_s,\ \vartheta(D_\pi v(s,\pi))>0\,,
\end{equation}
where~$\nu_s$ is the outward unit normal of~$P_s$, $d_*>0$ and~$N\ge4$ is an integer to be chosen. Fix~$\pi_*\in P_{s_*}$ and set
\begin{equation*}
 \vartheta_0(z)=D_*-w(s_*,z)+\pi_*\cdot z
\end{equation*}
where~$D_*$ is chosen so that~$\vartheta_0$ is positive on the prescribed set. By the growth estimate for~$u$ in the proof of Lemma~\ref{lem:compact},
\[
 w(s_*,z)=\min_{t\in\R}\{u(t,z)-s_*t\}\ge c|z|^l-C\,.
\]
Since~$l>1$, $\vartheta_0(z)\to-\infty$ as~$|z|\to\infty$.

Choose~$r>0$ and an interval~$I$ about~$s_*$ with~$B_{2r}(\pi_*)\subset P_s$ for~$s\in I$. Fix~$R$ so large that~$\vartheta_0<-1$ for~$|z|\ge R$. On~$\overline Z\cap\overline B_{2R}$ approximate~$\vartheta_0$ in~$C^1$ by first replacing~$z$ by~$(1-\epsilon)z+\epsilon z_0$ for some~$z_0\in Z$ and then mollifying. This is possible since the contracted compact set lies in~$Z$. Interpolate to a negative constant on~$R<|z|<2R$. Choose the approximation so that~$\vartheta$ stays positive on the prescribed set, is negative outside~$B_R$, and
\[
 |D\vartheta(z)-(\pi_*-D_z w(s_*,z))|\le r/2
 \qquad(z\in\overline Z\cap B_R)\,.
\]
Shrink~$I$ so that~$|D_z w(s,z)-D_z w(s_*,z)|\le r/2$ on this set. If~$\pi\in\partial P_s$ and~$z=D_\pi v(s,\pi)$ satisfies~$\vartheta(z)>0$, then~$D_z w(s,z)=\pi$. The supporting plane inequality for~$B_{2r}(\pi_*)$ gives
\[
 D\vartheta(z)\cdot\nu_s(\pi)
 \le(\pi_*-\pi)\cdot\nu_s(\pi)+r\le-r\,,
\]
which proves~\eqref{eq:rho} with~$d_*=r$.

With~$G_\sigma(s)$ as in~\eqref{eq:positivity}, set
\begin{equation*}
 G_\sigma=\{(s,z):s\in I,\ z\in G_\sigma(s)\}\,.
\end{equation*}
By~\eqref{eq:nu} and~\eqref{eq:change}, $\int_{G_\sigma}a_0\dd s\dd z\le C\sigma|G_\sigma|$, so~\eqref{eq:small} applies. The exponents in Lemma~\ref{lem:height} are independent of~$N$. We choose~$N$ large enough to make the cutoff error integrable with the weight in~\eqref{eq:energy}.

\begin{lemma}\label{lem:cut}
For a nonnegative~$\eta\in C_c^\infty(\intt I)$ and~$N$ sufficiently large, there is~$\delta>0$ such that
\begin{equation}\label{eq:cut}
 \sigma\int_{G_\sigma}\eta(s)\rho(z)(q_\sigma(z)-c(s,z))\dd s\dd z
 +\int_I|\eta''(s)|D_\sigma(s)\dd s
 \le C\sigma^{p+1+\delta}\,.
\end{equation}
\end{lemma}

\begin{proof}
By~\eqref{eq:dual}, $0\le D_\sigma(s)\le\int_{G_\sigma(s)}q_\sigma k\dd z\le C\sigma B_*|G_\sigma(s)|$. Hence~\eqref{eq:height} and~\eqref{eq:small} give
\[
 \int_I|\eta''|D_\sigma\dd s\le C\sigma^{2+\delta_2}|G_\sigma|
 \le C_q\sigma^{q+1+\delta_2}\qquad(1<q<p)\,.
\]
For the first term in~\eqref{eq:cut} we use the inverse maps. The boundary term in the linear part of Taylor's formula will control the boundary term in the quadratic estimate.

\smallskip
\noindent\emph{Step 1: The error on one slice}. Fix a slice on which the changes of measure hold and~$v_s^0$ has integrable second derivatives on bounded portions of~$P_s$ up to the boundary. This holds for almost every~$s$ by~\eqref{eq:q} and Fubini's theorem. Write~$\zeta=D_\pi v_s^0$ and~$d_H=\|D_\pi H\|_\infty$. By Lemma~\ref{lem:dual}, the target density is one on~$\{H>0\}$. Comparing the two inverse maps gives
\begin{equation*}
 \int_{G_\sigma(s)}\rho(q_\sigma-c)\dd z
 =\int_{P_s}\big(\rho(\zeta+D_\pi H)-\rho(\zeta)\big)\dd\pi\,.
\end{equation*}
On~$\{H>0\}$, $\zeta+D_\pi H$ is the inverse of~$\Pi_s^\sigma$ and~$\zeta$ is the inverse of~$D_z w(s,\cdot)$. On~$\{H=0\}$ the integrand vanishes almost everywhere. Set~$W_0=\vartheta_+(\zeta)^{N-2}$. Taylor's formula bounds the right-hand side by
\begin{equation}\label{eq:taylor}
 \int_{P_s}D\rho(\zeta)\cdot D_\pi H
 +C\int_{P_s}W_0|D_\pi H|^2+C d_H^N\,.
\end{equation}
Indeed along the segment of displacement~$D_\pi H$ the Hessian of~$\rho$ is bounded by~$C(W_0+|D_\pi H|^{N-2})$, and~$H$ has uniformly bounded support.

\smallskip
\noindent\emph{Step 2: The boundary integrals}.
The Sobolev chain rule and~$D_\pi^2v_s^0\ge0$ give
\[
 |\diver_\pi(D\rho(\zeta))|
 =|D^2\rho(\zeta):D_\pi^2v_s^0|\le C\Delta_\pi v_s^0\,.
\]
Since~$H$ has bounded support and~$D\rho(\zeta)$ has a continuous trace,
\begin{align*}
 \int_{P_s}D\rho(\zeta)\cdot D_\pi H
 &=-\int_{P_s}H\diver_\pi(D\rho(\zeta))\\
 &\quad+N\int_{\partial P_s}H\vartheta_+(\zeta)^{N-1}D\vartheta(\zeta)\cdot\nu_s\,.
\end{align*}
Thus~\eqref{eq:rho} bounds the linear term from above by
\begin{equation}\label{eq:negative}
 C B_*\int_{\{H>0\}}\Delta_\pi v_s^0
 -N d_*\int_{\partial P_s} H \vartheta_+(\zeta)^{N-1}\,.
\end{equation}
All boundary integrals are taken with respect to surface measure. To estimate the quadratic term, note that convexity of~$v_s^0+H$ gives~$\Delta_\pi H\ge-\Delta_\pi v_s^0$ in distributions. We claim that
\begin{equation}\label{eq:Hgrad}
 \int_{P_s}W_0|D_\pi H|^2\le
 C B_*\int_{\{H>0\}}\Delta_\pi v_s^0+d_H\int_{\partial P_s} H W_0\,.
\end{equation}
For~$\epsilon>0$ put~$\chi_\epsilon(\pi)=\min\{1,\dist(\pi,\partial P_s)/\epsilon\}$, taking~$\chi_\epsilon=1$ for an empty boundary. Testing the distributional inequality with~$HW_0\chi_\epsilon$ gives
\begin{align*}
 \int_{P_s}W_0\chi_\epsilon|D_\pi H|^2
 &\le \int_{P_s}HW_0\chi_\epsilon\Delta_\pi v_s^0\\
 &\quad-\int_{P_s}H D_\pi H\cdot
       (\chi_\epsilon D_\pi W_0+W_0D_\pi\chi_\epsilon)\,.
\end{align*}
To justify the test, first replace the distance by~$(\dist(\pi,\partial P_s)-a)_+$ with~$a>0$. Mollification gives nonnegative smooth tests converging uniformly and in~$W^{1,1}$ on compact subsets of~$P_s$ containing the support. Pass to the limit and then let~$a\downarrow0$ using~$D_\pi H\in L^\infty$ and local integrability of~$\Delta_\pi v_s^0$ up to the boundary.

The term with~$D_\pi W_0$ is bounded by the first term in~\eqref{eq:Hgrad} since~$|D_\pi W_0|\le C\Delta_\pi v_s^0$ and~$d_H\le C$. For fixed~$s$, continuity and normal coordinates on the bounded part of the boundary give
\[
 \int_{P_s}HW_0|D_\pi\chi_\epsilon|\dd\pi
 =\frac1\epsilon\int_{\{0<\dist(\pi,\partial P_s)<\epsilon\}\cap P_s}HW_0\dd\pi
 \longrightarrow\int_{\partial P_s}HW_0\,.
\]
Indeed, the Jacobian of~$(\pi,t)\mapsto\pi-t\nu_s(\pi)$ tends uniformly to one there as~$t\downarrow0$. When~$\partial P_s$ is empty both terms vanish. This proves~\eqref{eq:Hgrad}.

Combining~\eqref{eq:taylor}, \eqref{eq:negative} and~\eqref{eq:Hgrad}, the boundary integrand is bounded above by
\[
 H\vartheta_+(\zeta)^{N-2}\big(Cd_H-Nd_*\vartheta_+(\zeta)\big)
 \le C' B_*d_H^{N-1}\,.
\]
Indeed, the left side can be positive only if~$\vartheta_+(\zeta)<Cd_H/(Nd_*)$. To bound the boundary areas uniformly in a fixed ball, we apply the surface area estimate in~\cite{F} to the slices intersected with a larger ball. Hence
\begin{equation*}
 \int_{G_\sigma(s)}\rho(q_\sigma-c)\dd z
 \le C B_*\int_{\{H>0\}}\Delta_\pi v_s^0
      +C(d_H^N+B_*d_H^{N-1})\,.
\end{equation*}
Integrate in~$s$ against~$\sigma\eta$. By~\eqref{eq:contact}, $D_\pi v_s^0$ maps~$\{H>0\}\cap P_s$ onto~$G_\sigma(s)$. Using~\eqref{eq:small} for the Laplacian term and~\eqref{eq:height} for the other two, we bound the left-hand side of~\eqref{eq:cut} by
\[
 C_q\big(\sigma^{q+1+\delta_2}+\sigma^{1+N\delta_3}
              +\sigma^{2+\delta_2+(N-1)\delta_3}\big)\,.
\]
Take~$q<p$ with~$q+\delta_2>p$ and~$N$ with~$(N-1)\delta_3>p$. All three exponents exceed~$p+1$, as required.
\end{proof}

\subsection{Second differences of the minimum}\label{subsec:midpoint}

We now compare the minimum in~\eqref{eq:slicemin} with the two neighboring minima. Fix~$\sigma$ and take~$s\in\supp\eta$. For sufficiently small~$\epsilon>0$ define
\begin{equation}\label{eq:midpoints}
 \pi_\pm=\Pi^\sigma_{s\pm\epsilon}(z),\qquad
 \bar\pi=\tfrac12(\pi_++\pi_-),\qquad
 \xi=D_\pi v(s,\bar\pi),\qquad
 \zeta_\pm=D_\pi v(s\pm\epsilon,\pi_\pm)\,.
\end{equation}
By convexity of~$Y$, the midpoint~$\bar\pi$ belongs to~$P_s$ almost everywhere for~$q_\sigma\dd z$. Divide the source and both image measures by their common mass~$M_\sigma=\int_Z q_\sigma\dd z$. The maps~$\pi_\pm$ are quadratic optimal maps from the same absolutely continuous probability measure by Lemma~\ref{lem:dual}. Thus~$\bar\pi$ induces the midpoint of the generalized geodesic with this base.

The base and both endpoints have bounded densities and bounded support. Since the endpoint densities are bounded by~$M_\sigma^{-1}$, convexity of the power integrals along generalized geodesics~\cite{AGS} bounds the~$L^r$ norm of the midpoint density by~$M_\sigma^{1/r-1}$ for every~$r>1$. Letting~$r\to\infty$ and restoring the mass, we obtain~$\bar\pi_\#(q_\sigma\dd z)\le\dd\pi$. Thus~$\bar\pi$ is admissible in~\eqref{eq:slicemin} at~$s$.

Write~$\Delta_\epsilon^2\varphi(s)=\varphi(s+\epsilon)+\varphi(s-\epsilon)-2\varphi(s)$. Comparing the three minima leaves two gaps evaluated at the same transverse source point~$\xi$. Set
\begin{equation}\label{eq:gapenergy}
 E_\epsilon(\sigma)=
 \int\eta(s)q_\sigma(z)
 \frac{F_{s+\epsilon}(\xi,\pi_+)+F_{s-\epsilon}(\xi,\pi_-)}
      {\epsilon^2}\dd z\dd s\,.
\end{equation}
The nonnegativity of each gap will allow us to restrict this integral to individual sections.

\begin{lemma}\leavevmode\label{lem:capenergy}
For~$\rho,\eta$ as in Lemma~\ref{lem:cut} and some~$\sigma_*>0$,
\begin{equation}\label{eq:intgap}
 \int_0^{\sigma_*}\sigma^{-p-2}
       \limsup_{j\to\infty} E_{\epsilon_j}(\sigma)\dd\sigma<\infty
\end{equation}
for every sequence~$\epsilon_j\downarrow0$, with bound independent of the sequence.
\end{lemma}

\begin{proof}
\emph{Step 1: Comparison at the midpoint}. Test the minimum at~$s$ with~$\bar\pi$. To compare the resulting upper bound for~$D_\sigma(s)$ with the neighboring minima, write
\[
 F_{s\pm\epsilon}(z,\pi_\pm)-F_{s\pm\epsilon}(\xi,\pi_\pm)
 =w(s\pm\epsilon,z)-w(s\pm\epsilon,\xi)-(z-\xi)\cdot\pi_\pm\,.
\]
Sum over the two signs and subtract twice the corresponding identity at~$(s,\bar\pi)$. The linear terms cancel since~$\pi_++\pi_-=2\bar\pi$. As~$F_s(\xi,\bar\pi)=0$, we obtain
\begin{align*}
 \Delta_\epsilon^2 D_\sigma(s)
 \ge \int q_\sigma(z)\big[&
 \Delta_\epsilon^2 w(s,z)-\Delta_\epsilon^2 w(s,\xi)\\
 &+F_{s+\epsilon}(\xi,\pi_+)+F_{s-\epsilon}(\xi,\pi_-)\big]\dd z\,.
\end{align*}
The second difference in~$w(s,\xi)$ is taken with~$\xi$ fixed. Put
\begin{gather*}
 A_\epsilon(s,z)=-\frac{\Delta_\epsilon^2w(s,z)}{\epsilon^2},\\
 \nu_\epsilon(s)=(z\mapsto\xi)_\#(q_\sigma\dd z),\qquad
 d\mu_\epsilon=\eta(s)\dd\nu_\epsilon(s)\dd s\,.
\end{gather*}

\pagebreak[2]
Multiplying by~$\eta/\epsilon^2$ and moving the second difference onto~$\eta$ gives
\[
 0\le E_\epsilon(\sigma)+\int A_\epsilon\dd\mu_\epsilon
 \le\int\eta q_\sigma A_\epsilon\dd z\dd s
   +\int_I D_\sigma\frac{\Delta_\epsilon^2\eta}{\epsilon^2}\dd s\,.
\]
Indeed, by Lemma~\ref{lem:mixed}, $\partial_s w=-t$ and~$t$ is locally absolutely continuous with~$\partial_s t=a_0$ for almost every fixed~$z$. Thus
\[
 A_\epsilon(s,z)=\int_{-1}^1(1-|r|)a_0(s+\epsilon r,z)\dd r\ge0
 \quad\text{a.e.}
\]

\smallskip
\noindent\emph{Step 2: Passage to the limit}.
Write~$d\mu_0=\eta(s)\dd\nu(s)\dd s$ with~$\nu(s)$ as in~\eqref{eq:nu}. By Lemma~\ref{lem:dual}, for each~$s\in\supp\eta$ both~$\pi_\pm$ converge in~$q_\sigma\dd z$-measure to~$\Pi_s^\sigma$. Continuity of~$D_\pi v$ gives~$\nu_\epsilon(s)\rightharpoonup\nu(s)$. The mass is independent of~$s,\epsilon$, so integration in~$s$ gives~$\mu_\epsilon\rightharpoonup\mu_0$.

By Lemma~\ref{lem:dual} and~\eqref{eq:slices}, we may work on~$I\times(\overline Z\cap\overline B_R)$ for a fixed~$R$ containing all source points and all values of~$\xi$ in these integrals. The corresponding~$x,y$ are bounded by superlinear growth and Lemma~\ref{lem:compact}. Hence~$a_0,c$ are integrable there by~\eqref{eq:change}. The target density bounds for~$\bar\pi$ and~$\Pi_s^\sigma$, together with part~(1) of Lemma~\ref{lem:slicemeasure}, give
\[
 \mu_\epsilon,\mu_0\le\omega,\qquad
 d\omega=\eta(s)c(s,z)\dd z\dd s\,.
\]
The averages~$A_\epsilon$ converge to~$a_0$ almost everywhere and in~$L^1(\dd z\dd s)$ on~$\supp\eta\times(Z\cap B_R)$. Thus the right-hand side of the integrated comparison tends to
\[
 \int\eta q_\sigma a_0\dd z\dd s+\int_I\eta''D_\sigma\dd s<\infty\,.
\]

Fix~$L>0$ and write~$b_\epsilon=\min\{A_\epsilon,L\}$, $b=\min\{a_0,L\}$. For every continuous~$\varphi$ on this compact region,
\begin{align*}
 \left|\int b_\epsilon\dd\mu_\epsilon-\int b\dd\mu_0\right|
 &\le\|b_\epsilon-b\|_{L^1(\omega)}+2\|b-\varphi\|_{L^1(\omega)}\\
 &\quad+\left|\int\varphi\dd\mu_\epsilon-\int\varphi\dd\mu_0\right|\,.
\end{align*}
The first and last terms tend to zero by dominated convergence and weak convergence. Approximate~$b$ in~$L^1(\omega)$ and then let~$L\to\infty$. Monotone convergence gives
\[
 \int a_0\dd\mu_0\le\liminf_{\epsilon\downarrow0}\int A_\epsilon\dd\mu_\epsilon<\infty\,,
\]
where finiteness follows from the integrated comparison and~$E_\epsilon\ge0$. Subtracting this term and using~\eqref{eq:nu} yields
\begin{equation*}
 \limsup_{\epsilon\downarrow0} E_\epsilon(\sigma)
 \le \int_{G_\sigma}\eta a_0(q_\sigma-c)\dd s\dd z+\int\eta''D_\sigma\,.
\end{equation*}
Finally,
\[
 a_0(q_\sigma-c)
 \le\mathcal T_{q_\sigma}(a_0,c)+q_\sigma(q_\sigma-c)\,.
\]
Lemma~\ref{lem:cut} controls the integral of the last term together with the term involving~$\eta''$. We obtain~\eqref{eq:trunc} for the measurable upper limit along any given sequence, with~$d\mu=\eta\dd s\dd z$ on a fixed bounded region containing all~$G_\sigma$. These sets increase by Lemma~\ref{lem:dual}, so Lemma~\ref{lem:ode} gives~\eqref{eq:intgap}.
\end{proof}

\subsection{Variation of the slice density}

It remains to estimate the contribution of sections on which the density~$c$ varies with~$s$ after normalization. We first restrict the integral in~\eqref{eq:gapenergy} to each section. We then use a test function in the definition of~$\partial_s c$ to bound the restricted integral from below.

Write~$\mathcal X(s,z)=(t(s,z),z)$ and recall~$\xi,\zeta_\pm$ from~\eqref{eq:midpoints}. For~$x\in E_k$ and~$h=h_k$ as in~\eqref{eq:centers}, let~$E_\epsilon^{x,h}(\sigma)$ denote the integral in~\eqref{eq:gapenergy} restricted to those~$(s,z)$ for which at least one of the three points
\begin{equation}\label{eq:three}
 \mathcal X(s,\xi),\qquad \mathcal X(s+\epsilon,\zeta_+),\qquad \mathcal X(s-\epsilon,\zeta_-)
\end{equation}
belongs to~\eqref{eq:cores}, with~$R,\delta$ to be chosen. For fixed~$\rho,\eta,\sigma,\epsilon$, the three points depend on~$(s,z)$ and are independent of the choice of section. Thus Lemma~\ref{lem:overlap} gives
\begin{equation}\label{eq:sumE}
 \sum_{k\ge1}\sum_{x\in E_k} E_\epsilon^{x,h_k}(\sigma)\le C_{R,\delta}E_\epsilon(\sigma)\,.
\end{equation}

Write~$m=m_e(x,h)$ and use the coordinates in~\eqref{eq:aff}. The Fenchel gap~\eqref{eq:gap} is multiplied by~$h$ on returning from normalized coordinates. By Lemma~\ref{lem:mixedscale}, the ratio of the transverse Jacobians is~$(V_h/\ell)/(V_h/R_h)=m$. Dividing both marginals by~$V_h/R_h$ preserves the target density bound and gives the normalized source density
\begin{equation}\label{eq:qprime}
 \widetilde q(\tilde z)=m\sigma\rho(z_0+A_\perp\tilde z)\,.
\end{equation}
The affine changes of variables preserve the constraint in~\eqref{eq:slicemin} and multiply the cost by a constant, so they carry minimizers to minimizers. Formula~\eqref{eq:dual} gives the transformed potentials~$k/h,H/h$. The target shear in~\eqref{eq:aff} is affine in~$s$, so the transformed midpoint is the midpoint of the transformed targets. Differentiating the normalized dual potential in~$\tilde\pi$ gives
\[
 \tilde\xi=A_\perp^{-1}(\xi-z_0),\qquad
 \tilde\zeta_\pm=A_\perp^{-1}(\zeta_\pm-z_0)\,.
\]
Thus each of the three points in~\eqref{eq:three} transforms by~$x'\mapsto A^{-1}(x'-x)$. With~$\tilde\epsilon=\epsilon/R_h$ and~$\tilde\sigma=m\sigma$, one has
\[
 q_\sigma\dd z\dd s=V_h\widetilde q\dd\tilde z\dd\tilde s,\qquad
 \frac{h}{\epsilon^2}=\frac{1}{m\tilde\epsilon^2}\,.
\]
Let~$\widetilde E_{\tilde\epsilon}^{\,\mathrm{loc}}(\tilde\sigma)$ be the integral in~\eqref{eq:gapenergy} in the normalized coordinates, with source density~\eqref{eq:qprime} and cutoff~$\eta(s_0+R_h\tilde s)$. We integrate where at least one of the three normalized points in~\eqref{eq:three} lies in~$U_{R,\delta}(\widetilde X)$. The preceding identities give
\begin{equation}\label{eq:gapscale}
 E_\epsilon^{x,h}(\sigma)=\frac{V_h}{m}\,
     \widetilde E_{\tilde\epsilon}^{\,\mathrm{loc}}(\tilde\sigma)\,.
\end{equation}

Combining~\eqref{eq:gapscale} with the change of threshold gives
\[
 \sigma^{-p-2}E_\epsilon^{x,h}(\sigma)\dd\sigma
 = V_hm^p\,\tilde\sigma^{-p-2}
     \widetilde E_{\tilde\epsilon}^{\,\mathrm{loc}}(\tilde\sigma)\dd\tilde\sigma\,.
\]
Consider~$(\mathcal P,e)\in\cF_0\times\mathbb S^{n-1}$ satisfying~\eqref{eq:cylinder}. By~\eqref{eq:rec}, $B'e'=0$ and~$a'\cdot e'=0$. In the next lemma neighborhoods are relative to the set defined by~\eqref{eq:cylinder}.

\begin{lemma}\label{lem:detect}
Suppose~$\partial_s c\ne0$ in~$\R\times Z$ and fix~$b_1>0$. There are a neighborhood~$\mathcal V$ of~$(\mathcal P,e)$, a compact product~$Q_1\subset\R\times Z$ and constants~$R,\delta,K,c_1>0$ with the following property. If the normalized transport problem and direction belong to~$\mathcal V$ and
\[
 \rho(z_0+A_\perp\tilde z)\ge b_1,\qquad
 \eta(s_0+R_h\tilde s)\ge b_1\qquad ((\tilde s,\tilde z)\in Q_1)\,,
\]
then
\begin{equation}\label{eq:detect}
 \liminf_{\tilde\epsilon\downarrow0}
 \widetilde E_{\tilde\epsilon}^{\,\mathrm{loc}}(\tilde\sigma)
 \ge c_1\qquad(K\le\tilde\sigma\le 2K)
\end{equation}
whenever~$0<\tilde\sigma/m<\sigma_*$, where~$\sigma_*$ is as in Lemma~\ref{lem:capenergy} for the original cutoffs.
\end{lemma}

\begin{proof}
We choose a test function~$\varphi$ for which~$\int c\,\partial_s\varphi$ is nonzero. Once~$k>0$ on a neighborhood of~$\supp\varphi$, \eqref{eq:nu} expresses the difference between two slice integrals in terms of the minimizing maps. We estimate this difference by the two Fenchel gaps.

Work in the normalized coordinates, omitting tildes. Choose~$\varphi\in C_c^\infty(\R\times Z)$ and~$d_1>0$ such that
\begin{equation}\label{eq:test}
 \left|\int c\,\partial_s\varphi\dd z\dd s\right|\ge 2d_1>0\,.
\end{equation}
Choose local orthonormal frames depending continuously on the direction~$e$ and having~$e$ as first vector. By part~(2) of Lemma~\ref{lem:slicemeasure}, \eqref{eq:test} holds with~$d_1$ in place of~$2d_1$ throughout a neighborhood~$\mathcal V$ of~$(\mathcal P,e)$. Choose compact products~$Q_0,Q_1$ such that
\[
 \supp\varphi\subset\intt Q_0,\qquad
 Q_0\subset\intt Q_1,\qquad Q_1\subset\R\times Z\,.
\]
After shrinking~$\mathcal V$, we have~$Q_1\subset\cD$ throughout~$\mathcal V$. By local uniform convergence of~$t$ and Lemma~\ref{lem:compact}, for some common~$R,\delta>0$,
\[
 \mathcal X(Q_1)\subset U_{R,\delta},\qquad
 \{(s,D_z w(s,z)):(s,z)\in Q_1\}\subset Y_0
\]
where~$Y_0$ is compact in the interior of every target in the neighborhood.

\smallskip
\noindent\emph{Step 1: Positivity of~$k$ on~$Q_0$}.
Write~$q'$ for the density in~\eqref{eq:qprime} and use the convex potential~$\psi$ in~\eqref{eq:positivity} in these coordinates. Choose~$r>0$ so that~$\{s\}\times\overline B_{2r}(z)\subset Q_1$ whenever~$(s,z)\in Q_0$. If~$k(z)=0$ on this slice, then~$\psi\le w_s^0$ with equality at~$z$. Every supporting plane of~$\psi$ there supports~$w_s^0$, so
\[
 w_s^0(z)+D_z w(s,z)\cdot(z'-z)\le\psi(z')\le w_s^0(z')
 \qquad(z'\in B_{2r}(z))\,.
\]
The two bounds give~$\operatorname{osc}_{B_{2r}(z)}\psi\le C$. Testing the supporting planes at distance~$r$ in the direction of their slopes yields~$\partial\psi(B_r(z))\subset\overline B_{C/r}$.

The transformed plan still has target density at most one and is supported on the subgradient of~$\psi$. The measure inequality in Lemma~\ref{lem:dual} therefore gives
\[
 b_1K |B_r|\le\int_{B_r(z)}q'\dd z'
 \le|\partial\psi(B_r(z))|\le |B_{C/r}|\,.
\]
Taking~$K$ larger than~$|B_{C/r}|/(b_1|B_r|)$ proves~$k>0$ on~$Q_0$, so~$k>0$ at~$(s\pm\epsilon,z)$ for~$(s,z)\in\supp\varphi$ and sufficiently small~$\epsilon$.

\smallskip
\noindent\emph{Step 2: Comparison of the two slices}.
By~\eqref{eq:nu} and the positivity just proved, for both signs and almost every~$s$,
\begin{equation*}
 \int \varphi(s,z)c(s\pm\epsilon,z)\dd z
 =\int q'(z)\varphi(s,\zeta_\pm)\dd z\,.
\end{equation*}
Subtract and integrate in~$s$. A change of variables gives
\begin{align*}
 &\int q'(z)\frac{\varphi(s,\zeta_+)-\varphi(s,\zeta_-)}{2\epsilon}\dd z\dd s\\
 &\qquad=-\int c(s,z)\frac{\varphi(s+\epsilon,z)-\varphi(s-\epsilon,z)}{2\epsilon}\dd z\dd s
 \longrightarrow-\int c\,\partial_s\varphi\dd z\dd s\,.
\end{align*}
Insert~$\varphi(s,\xi)$ between the two test values. If~$\varphi(s,\zeta_\pm)-\varphi(s,\xi)\ne0$, then~$(s\pm\epsilon,\zeta_\pm)\in Q_0$ or~$(s,\xi)\in Q_0$. Hence at least one of the points in~\eqref{eq:three} lies in~$U_{R,\delta}$ and the corresponding gap occurs in the restricted integral.

\smallskip
\noindent\emph{Step 3: Control by the Fenchel gap}.
Fix a sign and write~$s'=s\pm\epsilon$, $\pi=\pi_\pm$, $\zeta=\zeta_\pm$ and~$F=F_{s'}(\xi,\pi)$. Suppose~$\varphi(s,\zeta)\ne\varphi(s,\xi)$. If one of~$\xi,\zeta$ lies outside the projection of~$Q_1$ onto~$Z$, the other belongs to the projection of~$\supp\varphi$. Hence~$|\xi-\zeta|$ is bounded below by a positive constant. Since
\[
 F=w_{\mathcal X(s',\zeta)}\big(\mathcal X(s',\xi)\big)\,,
\]
we have~$F\ge c_2>0$. Indeed, if~$F$ is small, \eqref{eq:quasi} puts both points in the closure of a section of height~$CF$ centered at the bounded point. Then~\eqref{eq:shrink} gives~$|\xi-\zeta|\le C'F^\theta$, contradicting separation for sufficiently small~$F$. Thus $|\varphi(s,\zeta)-\varphi(s,\xi)|\le CF$. In the other case~$(s',\pi)\in Y_0$.

In the latter case take an orthonormal basis~$e_i$ of the transverse space and write~$\xi_i,\zeta_i$ for the corresponding components. For sufficiently small~$a_1>0$, the Fenchel inequalities at~$\pi\pm a_1 e_i$ give
\begin{equation}\label{eq:fencheltest}
 a_1|\xi_i-\zeta_i|\le F+
 v(s',\pi+a_1 e_i)+v(s',\pi-a_1 e_i)-2v(s',\pi)\,.
\end{equation}
Indeed, the two remainders after subtracting the tangent plane of~$v(s',\cdot)$ at~$\pi$ are nonnegative, so either is bounded by their sum. Denote that sum by~$\delta_{a_1,i}^2v(s',\pi)$. Take~$\chi\ge0$ smooth, equal to one on~$Y_0$ and compactly supported in the common target interior. The density bound on~$\pi_\pm$ and~$ds'=ds$ give
\begin{align*}
 &\int q'(z)\mathbf 1_{Y_0}(s',\pi_\pm)
      \delta_{a_1,i}^2v(s',\pi_\pm)\dd z\dd s\\
 &\qquad\le\int_Y\chi\,\delta_{a_1,i}^2v\dd y
 =\int_Y v\,\delta_{a_1,i}^2\chi\dd y\le C a_1^2\,.
\end{align*}
All translates of~$\supp\chi$ used here lie in a common compact subset of the target interior. Thus the bound is independent of the mass of~$q'$.

Sum~\eqref{eq:fencheltest} over~$i$ and use the Lipschitz bound for~$\varphi$. Wherever~$\varphi(s,\zeta)\ne\varphi(s,\xi)$, we have~$\eta(s)\ge b_1$ and the corresponding gap occurs in the restricted integral by Step~2. Thus its integral against~$q'\dd z\dd s$ on this set is at most~$b_1^{-1}\epsilon^2 E_\epsilon^{\,\mathrm{loc}}(\sigma)$. Combining the two cases and dividing by~$2\epsilon$, we bound the absolute value of the integral of the difference quotient in Step~2 by
\begin{equation*}
 C\left(\frac{\epsilon}{a_1} E_\epsilon^{\,\mathrm{loc}}(\sigma)
          +\frac{a_1}{\epsilon}\right)\,.
\end{equation*}
Choose~$\tau>0$ with~$C\tau<d_1/2$ and put~$a_1=\tau\epsilon$. Taking the lower limit gives
\[
 d_1\le\frac{C}{\tau}\liminf_{\epsilon\downarrow0}E_\epsilon^{\,\mathrm{loc}}(\sigma)+C\tau\,.
\]
This proves~\eqref{eq:detect} with~$c_1=\tau d_1/(2C)$.
\end{proof}

\begin{proof}[Proof of Proposition~\ref{prop:cylinder}]
\emph{Step 1: Choice of the cutoffs}. Fix~$\mathcal P$ and~$e$ as in the proposition. For each~$x=(t_0,z_0)\in\partial X$ with~$\varrho(0,x)\le L$, write~$Du(x)=(s_0,\pi_0)$. Choose~$\rho$ as in~\eqref{eq:rho} positive near~$z_0$ and~$\eta$ as in Lemma~\ref{lem:cut} positive near~$s_0$. By compactness of this part of~$\partial X$, we can choose finitely many such cutoffs and constants~$b_1,r>0$ so that at each~$x$ one choice satisfies
\[
 \eta(s),\rho(z)\ge b_1>0\quad
 \text{if } |s-s_0|+|z-z_0|\le r\,.
\]

\smallskip
\noindent\emph{Step 2: Reduction to~\eqref{eq:restricted}}. By Lemma~\ref{lem:compact}, the set of~$(\mathcal P,e)\in\cF_0\times\mathbb S^{n-1}$ satisfying~\eqref{eq:cylinder} is compact. If~$\partial_s c=0$, Lemma~\ref{lem:constantdensity} gives~\eqref{eq:series}, so~$(\mathcal P,e)\in\mathcal U_{N_0}$ for some~$N_0$ by Definition~\ref{def:good}. If~$\partial_s c\ne0$, apply Lemma~\ref{lem:detect} with~$b_1$ from Step~1. The sets~$\mathcal U_{N_0}$ are open and increasing. A finite subcover therefore gives an integer~$N_0$ and finitely many neighborhoods~$\mathcal V$ from Lemma~\ref{lem:detect} covering the complement of~$\mathcal U_{N_0}$ in this compact set.

Consider any~$(x,h)$ occurring in~\eqref{eq:restricted}. By~\eqref{eq:rec}, $(\mathcal P_{x,h},e_{x,h})$ satisfies~\eqref{eq:cylinder}. Choose one of the neighborhoods~$\mathcal V$ containing it and cutoffs~$\rho,\eta$ as in Step~1 for~$x$. We may increase~$R$ and decrease~$\delta$ in~\eqref{eq:detect} to use the same~$R,\delta$ for all the neighborhoods, since the integrand is nonnegative.

On the corresponding compact set~$Q_1$, \eqref{eq:aff} and~\eqref{eq:shrink} give
\[
 |s-s_0|+|z-z_0|\le C(R_h+\|A_\perp\|)\le Ch^\theta\,.
\]
Thus the original cutoffs give the lower bounds required in Lemma~\ref{lem:detect} when~$h$ is small. By~\eqref{eq:one} and the bound~$M\le Ch^{-1}$, the first finitely many heights contribute a bounded sum. Write~$m=m_e(x,h)$. For each fixed~$D>0$, \eqref{eq:one} also bounds the sum over~$m\le D$, as in Lemma~\ref{lem:scalarsum}. Since there are only finitely many choices of~$K$ and~$\sigma_*$, we may assume~$2K/m<\sigma_*$.

\smallskip
\noindent\emph{Step 3: Summation}. Fix a finite collection~$\mathcal I$ of the remaining~$(x,h)$ with the same cutoffs~$\rho,\eta$, and a sequence~$\epsilon_j\downarrow0$. For each~$(x,h)\in\mathcal I$, $\epsilon_j/R_h\to0$. Equations~\eqref{eq:gapscale} and~\eqref{eq:detect} give
\begin{equation*}
 \int_{K/m}^{2K/m}\sigma^{-p-2}
     \liminf_{j\to\infty}E_{\epsilon_j}^{x,h}(\sigma)\dd\sigma
 \ge c\, V_h m^p\,,
\end{equation*}
where we may take~$c$ to be the minimum of~$c_1\int_K^{2K}\tau^{-p-2}\dd\tau$ over the finitely many neighborhoods~$\mathcal V$. Extending the intervals of integration to~$(0,\sigma_*)$ and using~\eqref{eq:sumE}, we obtain
\begin{align*}
 c\sum_{\mathcal I} V_hm^p
 &\le\int_0^{\sigma_*}\sigma^{-p-2}
      \liminf_{j\to\infty}\sum_{\mathcal I}E_{\epsilon_j}^{x,h}(\sigma)\dd\sigma\\
 &\le C_{R,\delta}\int_0^{\sigma_*}\sigma^{-p-2}
       \limsup_{j\to\infty}E_{\epsilon_j}(\sigma)\dd\sigma\le C
\end{align*}
by Lemma~\ref{lem:capenergy}. The bound is independent of~$\mathcal I$ and the sets~$E_k$. Summing over the finitely many choices of~$\rho,\eta$ proves~\eqref{eq:restricted}. Lemma~\ref{lem:tree} gives~\eqref{eq:series}, hence~$W_j(\mathcal P,e)<1/2$ for some~$j$.
\end{proof}

\section{Completion of the boundary estimate}\label{sec:end}

Fix~$\mathcal P\in\cF$ and a unit vector~$e$. At centers with~$m_e<1$, \eqref{eq:one} already bounds the sum over all heights. For the remaining centers in~\eqref{eq:centers}, we show in the proof of Theorem~\ref{thm:main} that any limit of~$(\mathcal P_{x,h},e_{x,h})$ as~$h\to0$ belongs to~$\cF_0\times\mathbb S^{n-1}$ and that the limiting direction lies in the kernel of the limiting source matrix. We therefore begin with~$\mathcal P\in\cF_0$ and~$e\in\ker B$.

The next lemma determines which direction transverse to~$\partial X$ we can use in~$\ker B$.

\begin{lemma}\label{lem:classify}
Let~$\mathcal P\in\cF_0$ and use the notation of~\eqref{eq:model}. Either~$Bb=\Gamma a=0$ and~$a\cdot b>0$, or both~$Bb$ and~$\Gamma a$ are nonzero.
\end{lemma}

\begin{proof}
Suppose~$\Gamma a=0$. Since~$B\Gamma=0$, inequality~\eqref{eq:normal} reduces to
\[
 (a-Bx)\cdot b\ge0\qquad\text{for all }x\in\partial X\,.
\]
If~$a\notin\operatorname{range}B$, take~$\xi\in\ker B$ with~$a\cdot\xi=1$. For every~$z\in\operatorname{range}B$ the point
\[
 x=z+\big(\tfrac12 z^tBz-a\cdot z\big)\xi
\]
lies on~$\partial X$. Thus~$z\cdot Bb\le a\cdot b$ for all such~$z$. Taking~$z=tBb$ and letting~$t\to\infty$ yields~$Bb=0$.

If~$a\in\operatorname{range}B$, choose~$z_0\in\operatorname{range}B$ with~$Bz_0=a$. For~$0\ne z\in\operatorname{range}B$, put
\[
 t=\left(\frac{z_0^tBz_0}{z^tBz}\right)^{1/2},\qquad
 x_\pm=z_0\pm tz\,.
\]
Then~$2a\cdot x_\pm-x_\pm^tBx_\pm=z_0^tBz_0-t^2z^tBz=0$, so
\[
 0\le(a-Bx_\pm)\cdot b=\mp t z\cdot Bb\,.
\]
Again~$Bb=0$. Interchanging the domains proves the converse.

When both vectors vanish, \eqref{eq:normal} gives~$a\cdot b\ge0$. In case of equality we would have
\[
 a\cdot(tb)=\tfrac12(tb)^tB(tb)=0\qquad(t\in\R)\,.
\]
This contradicts the observation after Lemma~\ref{lem:compact}.
\end{proof}

Recall from Definition~\ref{def:good} that~$W_k(\mathcal P,e)$ is the supremum of the sum over~$E_k$ at height~$h_k$. The bound below may depend on the transport problem and the direction.

\begin{proposition}\label{prop:ker}
For every~$\mathcal P\in\cF_0$ and every unit vector~$e\in\ker B$,
\[
 \sum_{k=1}^\infty W_k(\mathcal P,e)<\infty\,.
\]
\end{proposition}

\begin{proof}
We first apply Corollary~\ref{cor:compact} to~$\cS$ and to the set in~$\cF_0\times\mathbb S^{n-1}$ defined by~\eqref{eq:cylinder}. Both sets are compact, as shown in the proofs of Propositions~\ref{prop:trans} and~\ref{prop:cylinder}. Equation~\eqref{eq:rec} shows that normalization preserves both sets. The inequality~$W_j<1/2$ for some~$j$ follows from part~(1) of Proposition~\ref{prop:trans} and Proposition~\ref{prop:cylinder}, respectively. Thus~\eqref{eq:series} holds on both sets.

For a unit vector~$e=\sum_{i=1}^d\alpha_i e_i$ with~$|e_i|=1$, we have
\[
 m_e^p=h^p\left|\sum_{i=1}^d\alpha_i A^{-1}e_i\right|^{2p}
 \le d^{2p-1}\sum_{i=1}^d|\alpha_i|^{2p}m_{e_i}^p\,.
\]
Summing over~$E_k$ and taking the supremum gives
\[
 W_k(\mathcal P,e)\le d^{2p-1}\sum_{i=1}^d|\alpha_i|^{2p}W_k(\mathcal P,e_i)\,.
\]
Thus it suffices to prove~\eqref{eq:series} for a basis of~$\ker B$. Proposition~\ref{prop:cylinder} covers~$\ker B\cap a^\perp$. If this subspace is proper, we need just one more unit vector~$e_0\in\ker B$ with~$a\cdot e_0>0$.

\smallskip
\noindent\emph{Step 1: A half-space target}.
If~$\Gamma=0$, Lemma~\ref{lem:classify} gives~$Bb=0$ and~$a\cdot b>0$. Write
\begin{equation*}
 e=\frac{a\cdot e}{a\cdot b}\,b+e_T,\qquad a\cdot e_T=0,\quad Be_T=0\,.
\end{equation*}
By Definition~\ref{def:transverse}, $(\mathcal P,b)\in\cS$, so part~(1) of Proposition~\ref{prop:trans} applies to~$b$. If~$e_T\ne0$, Proposition~\ref{prop:cylinder} applies to~$e_T/|e_T|$. The preceding inequality gives~\eqref{eq:series} for~$e$.

\smallskip
\noindent\emph{Step 2: The case~$Bb=\Gamma a=0$}.
Suppose~$Bb=\Gamma a=0$ and~$\Gamma\ne0$. By~\eqref{eq:rec}, $B'b'=\Gamma'a'=0$ and~$B'e'=0$. In~$\cF_0\times\mathbb S^{n-1}$ consider the compact set
\[
 \{(\mathcal P,e):Be=0,\ \text{either }a\cdot e=0\text{ or }\Gamma=0\}\,.
\]
By Proposition~\ref{prop:cylinder} and Step~1, every point of this set belongs to some~$\mathcal U_N$. Since the open sets~$\mathcal U_N$ are increasing, one of them contains the entire compact set. On the compact complement of~$\mathcal U_N$ in~$\{(\mathcal P,e):Be=0\}$ both~$|a\cdot e|$ and~$\|\Gamma\|$ are bounded away from zero. Thus for each center in~\eqref{eq:restricted} we have
\begin{equation}\label{eq:away}
 |a'\cdot e'|\ge c,\qquad \|\Gamma'\|\ge c\,.
\end{equation}
For the fixed~$\mathcal P$ and the normalization at~$x_0,h$ with~$y_0=Du(x_0)$, \eqref{eq:rec} gives
\begin{align*}
 \kappa\kappa^*
 &\ge\kappa\kappa^*\,a'\cdot b'
 =h(a-Bx_0)\cdot(b-\Gamma y_0)=h(a\cdot b)\,,\\
 c\kappa^*&\le\kappa^*\|\Gamma'\|=\|J^t\Gamma J\|
 \le\|\Gamma\|\|J\|^2=\|\Gamma\|hM\,.
\end{align*}
Since~$a\cdot b>0$ by Lemma~\ref{lem:classify}, $\kappa\ge c_0/M$ for some~$c_0>0$ depending on~$\mathcal P$. As~$Be=0$ and~$Ae'=\ell e$,
\begin{equation*}
 |a'\cdot e'|=\frac{\ell}{\kappa}|a\cdot e|\,.
\end{equation*}
It follows from~\eqref{eq:away} that~$\ell\ge c\kappa\ge c'/M$. Consequently,
\[
 m_e=h/\ell^2\le C hM^2\le C h^{2\theta}M
\]
by~\eqref{eq:shrink}. Choose~$1<q<p$ with~$p-q<2\theta p$. By part~(1) of Lemma~\ref{lem:critical}, \eqref{eq:decay} holds at~$q$ with some~$\epsilon_q>0$. At~$h=h_k$ this gives
\[
 \sum_{\substack{x\in E_k\\(\mathcal P_{x,h},e_{x,h})\notin\mathcal U_N}} V_hm_e^p
 \le C h^{2\theta p}\sum_x V_h M^q M^{p-q}
 \le C_q h^{2\theta p-(p-q)+\epsilon_q}
\]
since~$M\le Ch^{-1}$. The exponent is positive. Summing over~$k$ gives~\eqref{eq:restricted}, so part~(2) of Lemma~\ref{lem:tree} gives~\eqref{eq:series}.

\smallskip
\noindent\emph{Step 3: The case~$Bb\ne0$ and~$\Gamma a\ne0$}.
Put~$e_0=\Gamma a/|\Gamma a|$. Since~$Be_0=0$ and~$a\cdot e_0>0$, every vector in~$\ker B$ is a linear combination of~$e_0$ and a vector in~$\ker B\cap a^\perp$. It remains to treat~$e_0$.

By Definition~\ref{def:transverse} and~\eqref{eq:rec}, $(\mathcal P,e_0)\in\cE_0$ and~$(\mathcal P_{x,h},(e_0)_{x,h})\in\cE_0$ at each boundary center. Lemma~\ref{lem:classify} and continuity of~$\Gamma a/|\Gamma a|$ where~$\Gamma a\ne0$ give
\[
 \overline{\cE_0}\setminus\cE_0
 =\overline{\cE_0}\cap\{Bb=\Gamma a=0\}\,.
\]
Since~$Be=0$ persists in the limit, Steps~1 and~2 give~\eqref{eq:series} on this compact set. As above it is contained in~$\mathcal U_N$ for some~$N$. Hence~$\cK=\overline{\cE_0}\setminus\mathcal U_N$ is a compact subset of~$\cE_0$. For the direction~$e_0$ every term in~\eqref{eq:restricted} occurs in~\eqref{eq:transsum} for this~$\cK$. Thus part~(2) of Proposition~\ref{prop:trans} and part~(2) of Lemma~\ref{lem:tree} give~\eqref{eq:series} for~$e_0$.
\end{proof}

\begin{proof}[Proof of Theorem~\ref{thm:main}]
\emph{Step 1: Limits of the normalized directions}. Suppose~\eqref{eq:decay} fails at~$p_*$. By Lemma~\ref{lem:critical} there are~$\mathcal P=(X,Y,u,v,r)\in\cF$ and~$e\in\mathbb S^{n-1}$ such that, at~$p$ given by~\eqref{eq:p},
\[
 W_k(\mathcal P,e)\ge\tfrac12\qquad(k\ge1)\,.
\]
By Proposition~\ref{prop:ker} and the openness in Lemma~\ref{lem:tree}, there is an~$N$ such that
\[
 \{(\mathcal P',e')\in\cF_0\times\mathbb S^{n-1}:B'e'=0\}\subset\mathcal U_N\,,
\]
where~$B'$ is the source matrix of~$\mathcal P'$. Indeed, the set on the left is compact, and the increasing open sets~$\mathcal U_N$ of Definition~\ref{def:good} cover it.

We claim that for all sufficiently small~$h$ and every~$x\in\partial X$ with~$\varrho(0,x)\le L$,
\[
 m_e(x,h)\ge1\quad\Longrightarrow\quad(\mathcal P_{x,h},e_{x,h})\in\mathcal U_N\,.
\]
Otherwise, take a sequence of such centers~$x_i$ and heights~$h_i\downarrow0$ for which the implication fails. By compactness we may assume the normalized transport problems and directions converge. Since~$rh_i\to0$, the limit belongs to~$\cF_0\times\mathbb S^{n-1}$.

Let~$F$ be the inward defining function of~$X$. On the compact boundary portion in question~$|DF|\ge c>0$ and~$\|D^2F\|\le C$. Suppress~$i$ and use~$Ae'=\ell e$, $|A^tDF(x)|\ge |DF(x)|/\|A^{-1}\|$ and~$m_e\ge1$ to obtain
\begin{equation*}
 \frac{|(Ae')^t D^2F(x)(Ae')|}{|A^t DF(x)|}
 \le C\ell^2\|A^{-1}\|
 = C\frac{\sqrt{hM}}{m_e}\le C h^\theta\,.
\end{equation*}
Write~$B_\infty,e_\infty$ for the limiting source matrix and direction. By local~$C^2$ convergence of the defining functions,
\[
 |B_\infty^{1/2}e_\infty|^2=e_\infty^tB_\infty e_\infty=0\,.
\]
Hence~$B_\infty e_\infty=0$, contradicting that the limit lies in the closed complement of~$\mathcal U_N$.

\smallskip
\noindent\emph{Step 2: Decay at the endpoint}. By Step~1, except at finitely many initial heights, every term in~\eqref{eq:restricted} has~$m_e<1$. Writing~$h=h_k$ in the inner sums, we obtain from~\eqref{eq:one}
\[
 \sum_{k\ge1}\sum_{\substack{x\in E_k\\m_e<1}}V_hm_e^p
 \le\sum_{k\ge1}\sum_x V_h M\le C\sum_{k\ge1}\beta^{k\omega}<\infty\,.
\]
The first finitely many sums are bounded by~\eqref{eq:one} and~$M\le Ch^{-1}$. This proves~\eqref{eq:restricted}. Part~(2) of Lemma~\ref{lem:tree} gives~\eqref{eq:series}, contradicting~$W_k(\mathcal P,e)\ge1/2$ for all~$k$. Thus~\eqref{eq:decay} holds at~$p_*$, and Lemma~\ref{lem:whitney} gives~\eqref{eq:main} for smooth data.

\begin{samepage}
For general densities, part~(1) of Lemma~\ref{lem:reduction} and Lemma~\ref{lem:smooth} give smooth potentials~$u_j$ converging uniformly to~$u$ on~$\Omega$. The bound~\eqref{eq:main} is uniform in~$j$ and passes to~$u$ by the argument at~\eqref{eq:weak}. For every~$1\le p<p_*$,
\[
 \int_\Omega\|D^2u\|^p\dd x
 \le |\Omega|+Cp\int_1^\infty \tau^{p-p_*-1}\dd\tau<\infty\,.
\]
Since~$Du$ is bounded, $u\in W^{2,p}(\Omega)$.\qedhere
\end{samepage}
\end{proof}

\smallskip
\noindent{\bf AI disclosure}. The AI tool ChatGPT (OpenAI) was used in the preparation of this manuscript.
The author has reviewed all AI-assisted content and takes full responsibility for the final manuscript.


\begin{thebibliography}{99}
\setlength{\itemsep}{4pt}

\bibitem{AGS}
L.~Ambrosio, N.~Gigli and G.~Savar\'e,
\emph{Gradient Flows in Metric Spaces and in the Space of Probability Measures},
Lectures in Mathematics ETH Z\"urich, Birkh\"auser, Basel, 2005.

\bibitem{AP}
S.~Artstein-Avidan and E.~Putterman,
\emph{Some new positions of maximal volume of convex bodies},
La Matematica \textbf{1} (2022), 765--808.

\bibitem{B}
Y.~Brenier,
\emph{Polar factorization and monotone rearrangement of vector-valued functions},
Comm. Pure Appl. Math. \textbf{44} (1991), 375--417.

\bibitem{C90}
L.~A.~Caffarelli,
\emph{Interior $W^{2,p}$ estimates for solutions of the Monge--Amp\`ere equation},
Ann. of Math. (2) \textbf{131} (1990), 135--150.

\bibitem{CM}
L.~Caffarelli and R.~J.~McCann,
\emph{Free boundaries in optimal transport and Monge--Amp\`ere obstacle problems},
Ann. of Math. (2) \textbf{171} (2010), 673--730.

\bibitem{CGM}
J.~Candau-Tilh, M.~Goldman and B.~Merlet,
\emph{An exterior optimal transport problem},
Calc. Var. Partial Differential Equations \textbf{64} (2025), Paper No.~45.

\bibitem{CF}
S.~Chen and A.~Figalli,
\emph{Partial $W^{2,p}$ regularity for optimal transport maps},
J. Funct. Anal. \textbf{272} (2017), 4588--4605.

\bibitem{CLiW}
S.~Chen, Y.~Li and X.~Wang,
\emph{Global $W^{2,p}$ regularity in optimal transport},
\href{https://arxiv.org/abs/2607.24666v2}{arXiv:2607.24666v2}.

\bibitem{CLW}
S.~Chen, J.~Liu and X.-J.~Wang,
\emph{Global regularity for the Monge--Amp\`ere equation with natural boundary condition},
Ann. of Math. (2) \textbf{194} (2021), 745--793.

\bibitem{CT}
T.~C.~Collins and F.~Tong,
\emph{Boundary regularity of optimal transport maps on convex domains},
\href{https://arxiv.org/abs/2507.05395v2}{arXiv:2507.05395v2}.

\bibitem{DF}
G.~De Philippis and A.~Figalli,
\emph{$W^{2,1}$ regularity for solutions of the Monge--Amp\`ere equation},
Invent. Math. \textbf{192} (2013), 55--69.

\bibitem{DF14}
G.~De Philippis and A.~Figalli,
\emph{The Monge--Amp\`ere equation and its link to optimal transportation},
Bull. Amer. Math. Soc. (N.S.) \textbf{51} (2014), 527--580.

\bibitem{DFS}
G.~De Philippis, A.~Figalli and O.~Savin,
\emph{A note on interior $W^{2,1+\varepsilon}$ estimates for the Monge--Amp\`ere equation},
Math. Ann. \textbf{357} (2013), 11--22.

\bibitem{FP}
A.~Figalli,
\emph{The optimal partial transport problem},
Arch. Ration. Mech. Anal. \textbf{195} (2010), 533--560.

\bibitem{F}
A.~Figalli,
\emph{The Monge--Amp\`ere Equation and Its Applications},
Zurich Lectures in Advanced Mathematics, European Mathematical Society, Z\"urich, 2017.

\bibitem{JS}
Y.~Jhaveri and O.~Savin,
\emph{On the regularity of optimal transports between degenerate densities},
Arch. Ration. Mech. Anal. \textbf{245} (2022), 819--861.

\bibitem{LL}
J.~Liu and J.~Lu,
\emph{Sharp interior $W^{2,p}$ estimates for the Monge--Amp\`ere equation},
\href{https://arxiv.org/abs/2612.21887}{arXiv:2612.21887}.

\bibitem{LYYZ}
X.~Lu, J.~Yan, B.~Yu and Y.~Zhou,
\emph{Sharp Hessian integrability for the planar Monge--Amp\`ere equation},
\href{https://arxiv.org/abs/2610.21956}{arXiv:2610.21956}.

\bibitem{Sa}
F.~Santambrogio,
\emph{Optimal Transport for Applied Mathematicians. Calculus of Variations, PDEs, and Modeling},
Progress in Nonlinear Differential Equations and Their Applications, vol.~87, Birkh\"auser, Cham, 2015.

\bibitem{S}
O.~Savin,
\emph{Global $W^{2,p}$ estimates for the Monge--Amp\`ere equation},
Proc. Amer. Math. Soc. \textbf{141} (2013), 3573--3578.

\bibitem{SY}
O.~Savin and H.~Yu,
\emph{Global $W^{2,1+\varepsilon}$ estimates for Monge--Amp\`ere equation with natural boundary condition},
J. Math. Pures Appl. (9) \textbf{137} (2020), 275--289.

\bibitem{SY2}
O.~Savin and H.~Yu,
\emph{Regularity of optimal transport between planar convex domains},
Duke Math. J. \textbf{169} (2020), 1305--1327.

\bibitem{Sch}
T.~Schmidt,
\emph{$W^{2,1+\varepsilon}$ estimates for the Monge--Amp\`ere equation},
Adv. Math. \textbf{240} (2013), 672--689.

\bibitem{U}
J.~Urbas,
\emph{On the second boundary value problem for equations of Monge--Amp\`ere type},
J. Reine Angew. Math. \textbf{487} (1997), 115--124.

\bibitem{V03}
C.~Villani,
\emph{Topics in Optimal Transportation},
Graduate Studies in Mathematics, vol.~58, American Mathematical Society, Providence, RI, 2003.

\bibitem{V}
C.~Villani,
\emph{Optimal Transport. Old and New},
Grundlehren der mathematischen Wissenschaften, vol.~338, Springer, Berlin, 2009.

\bibitem{W}
X.-J.~Wang,
\emph{Some counterexamples to the regularity of Monge--Amp\`ere equations},
Proc. Amer. Math. Soc. \textbf{123} (1995), 841--845.

\bibitem{Y}
Y.~Yuan,
\emph{A monotonicity approach to Pogorelov's Hessian estimates for Monge--Amp\`ere equation},
Math. Eng. \textbf{5} (2023), Paper No.~037.

\end{thebibliography}
\end{document}